\documentclass[reqno,english]{amsart}
\usepackage{amsfonts,amsmath,amssymb,amsthm,latexsym,verbatim,amscd,mathrsfs}
\usepackage{color,array,bm,booktabs}
\usepackage[english]{babel}
\usepackage[colorlinks=true]{hyperref}
\hypersetup{
  pdftitle={Minimizers for Gamow\textquoteright s Liquid Drop Model with Fractional Perimeter},
  pdfauthor={Kaixin Deng and Senping Luo}
}

\let\oldbibliography\thebibliography
\renewcommand{\thebibliography}[1]{%
\oldbibliography{#1}%
\setlength{\itemsep}{0pt}%
}

\numberwithin{equation}{section}
\newtheorem{lemma}{Lemma}[section]
\newtheorem{proposition}{Proposition}[section]
\newtheorem{remark}{Remark}[section]
\newtheorem{theorem}{Theorem}[section]

\allowdisplaybreaks[2]
\begin{document}

\title[Gamow's liquid drop model with fractional perimeter]{\bfseries
Minimizers for Gamow's Liquid Drop Model with Fractional Perimeter}
\author{Kaixin Deng}
\author{Senping Luo}

\address[K.~Deng]{School of Mathematics and Statistics, Jiangxi Normal University, Nanchang, 330022, China}
\address[S.~Luo]{School of Mathematics and Statistics, Jiangxi Normal University, Nanchang, 330022, China}

\email[K.~Deng]{Dengkaixin1999@163.com}
\email[S.~Luo]{luosp1989@163.com}

\subjclass[2020]{49Q10, 49Q20, 35R11}
\keywords{Fractional perimeter, Coulomb energy, Gamow liquid drop model, critical volume}

\begin{abstract}
We study Gamow's liquid drop model with fractional perimeter
in dimension three. At fixed volume $|E|=V$ we minimize
\[
 \mathcal F_s(E)=
 \frac{1-s}{\pi}\iint_{E\times E^c}\frac{dx\,dy}{|x-y|^{3+s}}
 +\frac12\iint_{E\times E}\frac{dx\,dy}{|x-y|},
 \qquad E\subset\mathbb R^3,\quad 0<s<1 .
\]
We prove that there exists a critical volume
\[
 V_*(s)=\frac{4\pi}{3}
 \left[\frac{15(2^{s/3}-1)}
 {2^s\pi s(3-s)(1-2^{-2/3})}\right]^{3/(2+s)} .
\]
For $0<V\le V_*(s)$ the ball is the unique minimizer up to
translation. For $V>V_*(s)$ no minimizer exists. This answers
Question~2 of Novaga and Onoue \cite[Section~3]{NOsurvey}
for Coulomb repulsion in dimension three.
As $s\uparrow1$, the critical volume converges to the value
in the classical theorem of Chodosh and Gianocca
\cite[Theorem~1.1]{CG},
\[
 \lim_{s\uparrow1}V_*(s)=5\,\frac{2-2^{2/3}}{2^{2/3}-1}.
\]

In dimension three we also obtain the constant $93/s_0$ in
the quantitative isoperimetric inequality for $0<s_0\le s<1$.
In every dimension $n\ge2$ we determine the leading coefficient
in the $1/s_0$ growth conjectured by Figalli, Fusco, Maggi,
Millot and Morini \cite[Remark~1.2]{FFMMM}. We express it in
terms of the isoperimetric deficit at order zero.
\end{abstract}
\maketitle

\section{Introduction}

In Gamow's classical liquid drop model \cite{Gamow}, surface tension
holds a charged drop together and Coulomb repulsion tends to split it.
In three dimensions the classical energy is
\[
 \mathcal F_1(E)=P(E)+D_1(E),\qquad
 D_1(E)=\frac12\iint_{E\times E}\frac{dx\,dy}{|x-y|},
 \qquad |E|=V>0 .
\]
We identify sets up to translations and changes on null sets.
We use the perimeter in the sense of De Giorgi,
\[
 P(E)=\sup_{\substack{X\in C_c^1(\mathbb R^3;\mathbb R^3)\\
                        |X(x)|\le1\ \text{for all }x}}
                  \int_E\operatorname{div}X\,dx .
\]
We write $E^c=\mathbb R^3\setminus E$ and use
\[
 B_r(x)=\{y:|x-y|<r\},\qquad B=B_1(0),\qquad
 \omega=|B|=4\pi/3,\qquad B[V]=(V/\omega)^{1/3}B .
\]

Among sets of fixed volume, the ball minimizes the perimeter
and maximizes the Coulomb energy. If we divide the volume
equally between two balls and let their separation tend to
infinity, these two terms are multiplied by $2^{1/3}$ and $2^{-2/3}$, respectively. Since
$D_1(B[V])/P(B[V])=V/5$, the two energies agree at
\[
 V_*(1)=5\,\frac{2^{1/3}-1}{1-2^{-2/3}}
       =5\,\frac{2-2^{2/3}}{2^{2/3}-1}
       \approx 3.5120719196 .
\]
Kn\"upfer and Muratov \cite{KM} proved that the ball is the unique
minimizer for sufficiently small volumes. They also proved
nonexistence for sufficiently large volumes, as did Lu and
Otto \cite[Theorem~2]{LO}. Chodosh and Gianocca
\cite[Theorem~1.1]{CG} settled the question for all volumes.
The ball is the unique minimizer for $0<V\le V_*(1)$.
For $V>V_*(1)$ no minimizer exists.

We keep the Coulomb interaction. For $0<s<1$ we replace $P$
by the normalized fractional perimeter
\begin{equation}\label{functional}
 S_s(E)=\frac{1-s}{\pi}\iint_{E\times E^c}
       \frac{dx\,dy}{|x-y|^{3+s}} .
\end{equation}
We minimize $\mathcal F_s(E)=S_s(E)+D_1(E)$ at volume $V$.
The surface energy of a ball now scales as $V^{1-s/3}$.
Splitting it into two equal balls at infinite separation
multiplies this term by $2^{s/3}$. The Coulomb factor stays the same.
Thus the two configurations have equal energy precisely when
\[
 (2^{s/3}-1)S_s(B[V])=(1-2^{-2/3})D_1(B[V]).
\]
This equation determines a unique volume $V_*(s)$. Above this
volume the ball can lower its energy by splitting. It remains
to show that the ball minimizes up to this volume and that no
other shape minimizes above it.

The following theorem answers Question~2 of Novaga and Onoue
\cite[Section~3]{NOsurvey} for Coulomb repulsion in dimension three.

\begin{theorem}[Fractional liquid drops]\label{main}
Let $0<s<1$ and $V>0$. For measurable sets $E\subset\mathbb R^3$
with $|E|=V$, consider the energy
\[
 \mathcal F_s(E)=\frac{1-s}{\pi}
 \iint_{E\times E^c}\frac{dx\,dy}{|x-y|^{3+s}}
 +\frac12\iint_{E\times E}\frac{dx\,dy}{|x-y|}.
\]
Here $E^c=\mathbb R^3\setminus E$. We identify sets up to
translations and changes on null sets. Set
\begin{equation}\label{critical}
 V_*(s)=\frac{4\pi}{3}
 \left[\frac{15(2^{s/3}-1)}
 {2^s\pi s(3-s)(1-2^{-2/3})}\right]^{3/(2+s)}.
\end{equation}
\begin{enumerate}
\item[\textup{(i)}] For $0<V\le V_*(s)$ the ball is the unique
minimizer of $\mathcal F_s$ at volume $V$.
\item[\textup{(ii)}] For $V>V_*(s)$ no minimizer exists.
\end{enumerate}
\end{theorem}

\begin{remark}[The limit as $s\uparrow1$]\label{gamow:classical}
We write $S_1(E)=P(E)$. Bourgain, Brezis and Mironescu
\cite{BBM} proved a limit formula for Sobolev functions.
D\'avila \cite{Davila} extended it to functions of bounded
variation. For sets of finite volume and perimeter it gives
\[
 \lim_{s\uparrow1}S_s(E)=P(E),\qquad
 \lim_{s\uparrow1}\mathcal F_s(E)=\mathcal F_1(E).
\]
The factor $1/\pi$ in \eqref{functional} cancels the angular
constant $\frac12\int_{\mathbb S^2}|\theta\cdot e_1|\,d\theta=\pi$,
where $\mathbb S^2=\partial B$ and $e_1=(1,0,0)$.
By \eqref{critical},
$\lim_{s\uparrow1}V_*(s)=5(2^{1/3}-1)/(1-2^{-2/3})=V_*(1)$.
In Section~\ref{sec:two} we use the theorem of Chodosh and
Gianocca \cite[Theorem~1.1]{CG} to rule out a nonspherical
limit of minimizers as $s\uparrow1$.
\end{remark}

At the critical volume the ball is the unique minimizer,
yet a minimizing sequence may split. Indeed, the energy of
two balls of half the volume tends to the minimum as their
separation tends to infinity. In our earlier work \cite{DL}
we fixed the ordinary perimeter and varied the exponent of
the Riesz repulsion. Here we fix the Coulomb kernel and vary
the order of the perimeter.

\subsection*{The critical volume in the formulation of Novaga and Onoue}
For fractional perimeters, Figalli, Fusco, Maggi, Millot and Morini
\cite[Theorems~1.3 and 1.5]{FFMMM} proved global minimality of
balls at small volumes and determined their stability threshold.
For the Coulomb kernel, Onoue \cite{Onoue} proved nonexistence
at sufficiently large volumes. This answers the large-volume
part of Question~1 of Novaga and Onoue \cite[Section~3]{NOsurvey}
in this case. Their Question~2 asks where the transition occurs.

In Problem~(9), Novaga and Onoue \cite{NOsurvey} use the energy
$P_s+2D_1$ for the Coulomb kernel, where $P_s=\pi S_s/(1-s)$.
In these units Theorem~\ref{main} gives the critical volume
\[
 \left(\frac{\pi}{2(1-s)}\right)^{3/(2+s)}V_*(s).
\]
By scaling, replacing $S_s+D_1$ by $S_s+\lambda D_1$ multiplies
the critical volume by $\lambda^{-3/(2+s)}$. In terms of
$t=D_1(B[V])/S_s(B[V])$, the thresholds for global minimality
and local stability are, respectively,
\[
 \frac{2^{s/3}-1}{1-2^{-2/3}}
 \quad\hbox{and}\quad \frac{s(3+s)}2 .
\]
Convexity gives $2^{s/3}-1\le s(2^{1/3}-1)$. The first
threshold is therefore less than $s$, while the second exceeds
$s$. Local stability alone cannot locate the transition.

\subsection*{A quantitative isoperimetric inequality}

Let $|E|=|B|=\omega$ and dilate both sets to volume $V_*(s)$.
At this volume the ball minimizes the energy by Theorem~\ref{main}
for $0<s<1$ and by Chodosh and Gianocca \cite[Theorem~1.1]{CG}
for $s=1$. The two terms scale with powers $3-s$ and $5$.
Dividing by $S_s(B[V_*(s)])$ and using the definition of $V_*(s)$,
we obtain
\begin{equation}\label{intro:sharp}
 \frac{S_s(E)}{S_s(B)}-1
 \ge\frac{2^{s/3}-1}{1-2^{-2/3}}
          \left(1-\frac{D_1(E)}{D_1(B)}\right).
\end{equation}
Equality holds only for balls. Letting two equal balls move
infinitely far apart shows that the coefficient is sharp.
For sets of finite perimeter, Frank, Ivanisvili, Lin,
Yang, Yang, Yuan and Zhang \cite[Theorem~1.2]{FIL}
give a complementary upper bound on the fractional
isoperimetric deficit in terms of the classical deficit.

A lower bound on the Coulomb deficit in terms of the squared
asymmetry connects Theorem~\ref{main} with a question of
Figalli, Fusco, Maggi, Millot and Morini
\cite[Remark~1.2 and (1.4)]{FFMMM}. For each $0<s_0<1$
they asked for an explicit constant valid for all
$s\in[s_0,1]$ and conjectured that the best such constant grows
like $1/s_0$ as $s_0\downarrow0$.

In $\mathbb R^n$ let $B=B_1(0)$, $\omega_n=|B|$ and
$B[V]=(V/\omega_n)^{1/n}B$. For $0<|E|<\infty$ put
\[
 \mathcal A(E)=\inf_{z\in\mathbb R^n}
         \frac{|E\triangle(z+B[|E|])|}{|E|},\qquad
 P_s(E)=\iint_{E\times E^c}\frac{dx\,dy}{|x-y|^{n+s}}
 \quad(0<s<1).
\]
Here $E\triangle F=(E\setminus F)\cup(F\setminus E)$ and
$P_1=P$ is the ordinary perimeter in $\mathbb R^n$.
The best constant on $[s_0,1]$ is
\[
 C_{\rm opt}(n,s_0)=
 \sup_{\substack{s_0\le s\le1,\ |E|=\omega_n\\
                  \mathcal A(E)>0,\ P_s(E)<\infty}}
 \frac{\mathcal A(E)^2}{P_s(E)/P_s(B)-1}.
\]
Dilation leaves the ratio unchanged, so it suffices to consider sets
of volume $\omega_n$. For the
$0$-fractional perimeter of De Luca, Novaga and Ponsiglione
\cite{DNP}, put
\[
 P_0(E)=\iint_{\substack{E\times E^c\\ |x-y|<1}}
             \frac{dx\,dy}{|x-y|^n}
       -\iint_{\substack{E\times E\\ |x-y|\ge1}}
             \frac{dx\,dy}{|x-y|^n}.
\]

\begin{proposition}[Quantitative fractional isoperimetry]\label{explicit:stability}
Let $n\ge2$. In the estimates below we take $|E|=\omega_n$.
Then
\begin{equation}\label{intro:limit}
 \mathcal C_n:=\lim_{s_0\downarrow0}s_0 C_{\rm opt}(n,s_0)
 =\sup_{\substack{|E|=\omega_n\\\mathcal A(E)>0}}
 \frac{n\omega_n^2\mathcal A(E)^2}{P_0(E)-P_0(B)}
 \in(0,\infty).
\end{equation}
In dimension three,
\begin{equation}\label{intro:c3}
 5.3772566<\mathcal C_3
 \le\frac{864(1-2^{-2/3})}{5\log 2}<93 .
\end{equation}
For $n\ge2$ and $0<s<1$ we have
\begin{equation}\label{intro:general}
 \frac{P_s(E)}{P_s(B)}-1\ge
 \frac{s(1-s)}{n\,2^{n+3}}\left(1+\frac{s}{n}\right)
 \left(\frac{\omega_n}{2\omega_{n-1}}\right)^s\mathcal A(E)^2.
\end{equation}
In dimension three, for every $0<s\le1$ and $0<s_0<1$,
\begin{equation}\label{intro:stab}
 \frac{S_s(E)}{S_s(B)}-1\ge\frac{s}{93}\mathcal A(E)^2,
 \qquad
 1\le (2^{s_0/3}-1)C_{\rm opt}(3,s_0)
       \le\frac{288}5(1-2^{-2/3}).
\end{equation}
\end{proposition}

In particular, for every $0<s_0<1$ and every measurable
$E\subset\mathbb R^3$ of finite positive volume,
\[
 \mathcal A(E)^2\le\frac{93}{s_0}
 \left(\frac{S_s(E)}{S_s(B[|E|])}-1\right)
 \qquad(s_0\le s\le1).
\]
For example, taking $s_0=1/2$ gives the constant $186$
for the entire interval $[1/2,1]$.

Fusco, Millot and Morini \cite{FMM} obtained a quantitative
fractional isoperimetric inequality for each fixed order.
Cinti, Merlino and Ruffini \cite{CMR} proved a stronger form
that also controls oscillation of the boundary. Our concern
here is the dependence of the optimal constant on the lower
endpoint of the interval of orders. Carbotti
\cite[Remark~14]{Car} discusses the conjecture on this dependence.
The upper bound on the growth rate follows from the
rearrangement argument of Frank and Lieb \cite{FLflock} near
zero and the theorem of Figalli, Fusco, Maggi, Millot and
Morini \cite[Theorem~1.1]{FFMMM} away from zero. Two distant
balls give the matching lower bound. Formula \eqref{intro:limit} identifies the
leading coefficient. We prove it and \eqref{intro:general} by
projection onto balls, independently of Theorem~\ref{main}.
Three balls at the vertices of an equilateral triangle give the
lower bound in \eqref{intro:c3}.

In dimension three the projection estimate also controls the
Coulomb deficit. Inserting it in \eqref{intro:sharp} gives both
\eqref{intro:stab} and the upper bound in \eqref{intro:c3}.
In the normalization of Nicola and Riccardi
\cite[Remark~5.3]{NR}, for $0<|E|<\infty$ and $0<s<1$ this yields
\[
 P_s(E)-P_s(B[|E|])\ge
 \frac{4\pi}{93(1-s)}\,|E|^{1-s/3}\mathcal A(E)^2 .
\]
This follows from \eqref{balls}, since
$2/\omega^{1/3}<4/3$ and concavity yields
$(3-s)(2/\omega^{1/3})^s\le(3-s)(1+s/3)\le3$.

\subsection*{Outline of the proof}

Suppose a nonspherical minimizer exists at some volume.
By compactness and local stability of the ball, there is a
largest order $s$ for which this happens. By Chodosh and
Gianocca \cite{CG}, we have $s<1$.

\smallskip
\noindent\emph{Only two volumes are possible.}
In Section~\ref{sec:two} we rescale each shape $E$ to volume $\omega$.
The original volume $V$ enters only through
$t=D_1(B[V])/S_s(B[V])$. To bound $t$, fix two points $x,y$.
For each direction, consider the planes perpendicular to it
that place $x$ on the positive side and $y$ on the negative
side. Averaging the length of the interval of offsets gives
the identity
\[
 \frac1{4\pi}\int_{\mathbb S^2}\max\{(x-y)\cdot\nu,0\}\,d\nu
 =\frac{|x-y|}{4}
\]
in which the factor on the right cancels the Coulomb kernel.
Averaging the cost of a cut as in
Frank, Killip and Nam \cite{FKN} gives, for every minimizer,
\[
 t\le\frac{12s(3-s)}{5(2-s)(4-s)} .
\]
In this range three equal balls cost less than four, and each
further increase in their number raises the energy.

At every larger order, any minimizer is a ball. We compare
the energy with that of separated balls at these orders.
Keeping $t$ fixed, we let the order decrease to $s$.
After division by the surface energy of the ball, we obtain
\[
 \frac{S_s(E)}{S_s(B)}+t\frac{D_1(E)}{D_1(B)}
 \ge\min\{1+t,\ 2^{s/3}+2^{-2/3}t,\ 3^{s/3}+3^{-2/3}t\}.
\]
For fixed $E$ the left side is affine in $t$. The three lines
on the right correspond to one, two and three equal balls.
For a minimizer the two sides agree. Equality inside a linear
segment would give the same minimizing shape at two volumes.
Subtracting the first variations would then make the Coulomb
potential constant on the boundary. By Fraenkel's theorem
\cite{Fraenkel}, $E$ would be a ball. Thus a nonspherical
minimizer can occur only at one of the two corners,
\[
 t=\frac{2^{s/3}-1}{1-2^{-2/3}}
 \qquad\text{or}\qquad
 t=\frac{3^{s/3}-2^{s/3}}{2^{-2/3}-3^{-2/3}} .
\]
The first corresponds to $V_*(s)$. At the second, two equal
balls and three equal balls have the same energy.

\smallskip
\noindent\emph{Comparing the two energy terms.}
In Section~\ref{sec:stabilitytest} we count pairs of points.
For $B=B_1(0)\subset\mathbb R^n$ and $|E|=|B|$, put
\begin{equation}\label{intro:pairs}
 M(r)=\big|\{(x,y)\in B\times B:|x-y|<r\}\big|
     -\big|\{(x,y)\in E\times E:|x-y|<r\}\big|,\qquad r>0 .
\end{equation}
Both volumes are taken in $\mathbb R^{2n}$. In dimension three
the decrease in Coulomb energy and the increase in fractional
perimeter are two weighted integrals of the same function.
For $0<s<1$,
\[
 \begin{aligned}
 2\big(D_1(B)-D_1(E)\big)&=\int_0^\infty M(r)\,\frac{dr}{r^2},\\
 P_s(E)-P_s(B)&=(3+s)\int_0^\infty M(r)\,\frac{dr}{r^{4+s}}.
 \end{aligned}
\]
Rearrangement and our overlap estimate give
$0\le M(r)\le\pi(P(E)-4\pi)r^4/4$.
We move the boundary outwards and restore volume by dilation.
The second variation bounds
\[
 \int_0^\infty\left[\frac{\pi}4(P(E)-4\pi)r^4-M(r)\right]
 \frac{dr}{r^{6+s}}
\]
from above. Comparing the three integrals then bounds $P(E)$.

\smallskip
\noindent\emph{Perimeter and diameter bounds.}
Section~\ref{sec:diam} uses the cost of a cut to bound the diameter
\[
 L=\operatorname*{ess\,sup}_{(x,y)\in E\times E}|x-y|
\]
in terms of the perimeter $P(E)$. A bound on the diameter in
turn strengthens the Coulomb comparison. In Section~\ref{section:coul}
we use the kernel $\max\{1/r-c,\eta/r\}$ with $0<\eta<1-cL$.
For each pair in the drop, this kernel reduces the interaction
by $c$. As the pieces move apart, only pairs in the same piece
contribute in the limit.
We combine the capacity argument of Chodosh and Gianocca
\cite{CG} with the width estimate of Topping \cite{Top} to obtain
\[
 \frac{P(E)}{4\pi}-1\ge
 \frac{2^{1/3}-1}{1-2^{-2/3}-(5/12)\min\{0.177,1/L\}}
 \left(1-\frac{D_1(E)}{D_1(B)}\right).
\]

In Section~\ref{sec:radial} we alternate the two estimates.
A smaller diameter gives a better upper bound on the perimeter,
which in turn improves the diameter bound at the next cut.
For sets close to the ball, we first subtract the identities
for the ball and then estimate the boundary normals. The error
therefore vanishes with $P(E)-4\pi$.

At the first transition and $s\le9/10$ we reach $L<5.65$.
The Coulomb comparison and the radial estimate then give the contradiction
\[
 0.877\left(1-\frac{D_1(E)}{D_1(B)}\right)
 \le\frac{P(E)}{4\pi}-1
 <0.877\left(1-\frac{D_1(E)}{D_1(B)}\right).
\]
For $s>9/10$ the same contradiction holds with $L<6.28$ and
$0.855$ in place of $0.877$.

At the second transition the cost of a cut first forces $s>0.615$.
We then prove
\[
 \frac{P(E)}{4\pi}+1.37\,\frac{D_1(E)}{D_1(B)}<2.19 .
\]
Since $D_1(E)>3^{-2/3}D_1(B)$, this gives $P(E)/(4\pi)<1.5315$
and hence $L<8.5$. For this diameter the modified kernel gives the reverse
inequality, which excludes the second transition.

\smallskip
\noindent\emph{The isoperimetric inequality.}
In Section~\ref{sec:iso} we return to $M(r)$ in dimension $n$.
Splitting the integral at the diameter of the unit ball gives
\[
 2^s\big(P_s(E)-P_s(B)\big)\ge P_0(E)-P_0(B).
\]
This comparison lets us pass to the optimal constant at order
zero. Projection onto balls of varying radii gives a lower
bound in terms of $\mathcal A(E)^2$. In dimension three it also
gives
\[
 1-\frac{D_1(E)}{D_1(B)}\ge\frac5{288}\mathcal A(E)^2 .
\]
Substitution in
\eqref{intro:sharp} yields \eqref{intro:stab}.
In the \hyperref[app:arithmetic]{appendix} we prove the estimates
for the cuts and the radial integrals used in Sections~\ref{sec:diam}
and~\ref{sec:radial}.

\section{Reduction to two transition volumes}\label{sec:two}

Suppose a nonspherical minimizer exists. We show that there
is a largest order at which this happens. We then determine
the two possible volumes at that order.

Let $B=B_1(0)\subset\mathbb R^3$ and $\omega=|B|=4\pi/3$.
A dilation by $R$ multiplies $S_s$ by $R^{3-s}$ and $D_1$ by $R^5$.
For $|E|=\omega$ and $0<s<1$ we obtain
\begin{equation}\label{normalized}
 \frac{\mathcal F_s\big((V/\omega)^{1/3}E\big)}{S_s(B[V])}
 =\frac{S_s(E)}{S_s(B)}+t\frac{D_1(E)}{D_1(B)},\qquad
 t=\frac{D_1(B[V])}{S_s(B[V])}
   =(V/\omega)^{(2+s)/3}\frac{D_1(B)}{S_s(B)} .
\end{equation}
For each fixed shape the energy is affine in $t$. For $n\ge1$ equal balls at
infinite separation this line is $n^{s/3}+n^{-2/3}t$.
The lines for $n$ and $n+1$ meet at
\begin{equation}\label{transitions}
 t=\frac{(n+1)^{s/3}-n^{s/3}}{n^{-2/3}-(n+1)^{-2/3}} .
\end{equation}
We call this the $n$th transition. For $n=1$ it occurs at $V_*(s)$.

\begin{lemma}[\hyperlink{proof.open}{\textcolor{black}{Compactness as the order varies}}]\label{open}
The set of orders $s\in(0,1]$ for which some volume admits a
nonspherical minimizer is closed in $(0,1]$.
\end{lemma}

If this set is nonempty, its largest element is less than one
by Chodosh and Gianocca \cite{CG}.

\begin{proposition}[\hyperlink{proof.first}{\textcolor{black}{The two possible volumes}}]\label{first}
Let $s$ be the largest order admitting a nonspherical minimizer.
Assume $t>0$ satisfies
\begin{equation}\label{three:four}
 3^{s/3}+3^{-2/3}t<4^{s/3}+4^{-2/3}t .
\end{equation}
Then for every set $E$ of volume $\omega$ we have
\begin{equation}\label{three:lines}
 \frac{S_s(E)}{S_s(B)}+t\frac{D_1(E)}{D_1(B)}
 \ge \min\{1+t,\ 2^{s/3}+2^{-2/3}t,\ 3^{s/3}+3^{-2/3}t\}.
\end{equation}
Now let $E$ be a nonspherical minimizer at order $s$, rescaled
to volume $\omega$. Its parameter $t$ is given by \eqref{transitions}
with $n=1$ or $2$. Moreover,
\[
 (n+1)^{-2/3}<\frac{D_1(E)}{D_1(B)}<n^{-2/3},\qquad
 \frac{S_s(E)}{S_s(B)}
 =n^{s/3}+t\left(n^{-2/3}-\frac{D_1(E)}{D_1(B)}\right).
\]
\end{proposition}

We prove \eqref{three:lines} at larger orders and obtain
\eqref{three:four} by averaging over planar cuts. We then prove
Lemma~\ref{open} and pass to the limit in \eqref{three:lines}.

\subsection*{The three comparison lines}

For the unit ball we have
\begin{equation}\label{balls}
 S_s(B)=\frac{16\pi}{2^s s(3-s)},\qquad
 D_1(B)=\frac{16\pi^2}{15}=\frac35\omega^2.
\end{equation}
For two unit balls whose centers are $r$ apart, the intersection
consists of two spherical caps of height $1-r/2$ when $0\le r\le2$.
Dividing the volume of the intersection by $\omega$, we obtain
\[
 G_B(r)=\frac{|B\cap(B+re_1)|}{\omega}=
 \begin{cases}1-3r/4+r^3/16,&0\le r\le2,\\0,&r>2.\end{cases}
\]
For $s<1$, we use polar coordinates for the difference variable to obtain
\[
 S_s(B)=4\omega(1-s)\int_0^\infty\frac{1-G_B(r)}{r^{1+s}}\,dr,
 \qquad D_1(B)=2\pi\omega\int_0^2 r G_B(r)\,dr .
\]
These integrals give \eqref{balls}, also valid at $s=1$.
Substituting into \eqref{normalized} and taking $n=1$ in
\eqref{transitions} gives $V=V_*(s)$.

To see that the transitions occur in order, write
\begin{equation}\label{cross:average}
 t=\frac{s}{2}
 \frac{\displaystyle\int_{(n+1)^{-2/3}}^{n^{-2/3}}x^{-1-s/2}\,dx}
      {n^{-2/3}-(n+1)^{-2/3}}
 >\frac{s}{2}n^{(2+s)/3}.
\end{equation}
As $n$ increases, the interval moves to the left, so the average
of the integrand increases. Among these configurations, one ball
has the lowest energy up to the first transition, two balls from
the first to the second, and so on.

When we fix $n$ and vary the order, we write $t(s)$ for the
value in \eqref{transitions}. The substitution $x=e^{-2v}$ gives
\begin{equation}\label{tr:ratio}
 \frac{t(s)}s=
 \frac{\displaystyle\int_{(\log n)/3}^{(\log(n+1))/3} e^{sv}\,dv}
      {n^{-2/3}-(n+1)^{-2/3}} .
\end{equation}
The quotient $t(s)/s$ thus extends continuously to zero. For $0\le s\le1$ we have
\[
 \frac{\log(n(n+1))}{6}\le
 \left(\log\frac{t(s)}s\right)'\le\frac{\log(n+1)}3,\qquad
 0\le\left(\log\frac{t(s)}s\right)''
 \le\frac{\log^2(1+1/n)}{36}.
\]
The first derivative is the average of $v$ with weight
$e^{sv}$ on the interval in \eqref{tr:ratio}. The second derivative
is the weighted average of the squared distance from this mean.
Replacing the mean by the midpoint can only increase the latter
average, which is then bounded by the square of half the interval
length. The first derivative therefore increases from the midpoint
and remains below the right endpoint.

We need a lower bound on the cost of splitting a volume into
pieces. The following elementary estimate also covers the
modified Coulomb kernel in Section~\ref{section:coul}. Here we use it with $c=0$.

\begin{lemma}[Splitting the volume]\label{scalar}
Let $0<s\le1$ and suppose $t>0$ satisfies \eqref{three:four}.
Take $c=0$ if $s<1$, and $0\le5tc<2$ if $s=1$.
If $m\ge1$ is an integer, $a_1,\ldots,a_m\ge0$ and $\sum_{i=1}^m a_i=1$, then
\[
 \sum_{i=1}^m\left(a_i^{1-s/3}+t a_i^{5/3}-\frac{5tc}6a_i^2\right)
 \ge\min_{1\le j\le3}
    \left\{j^{s/3}+tj^{-2/3}-\frac{5tc}{6j}\right\}.
\]
\end{lemma}
\begin{proof}
Set $f(a)=a^{1-s/3}+ta^{5/3}-(5tc/6)a^2$ for $0\le a\le1$.
The sum attains its minimum on the compact simplex. Suppose two
positive entries of a minimizer satisfy $a<b$. Varying them to
$a+h,b-h$, we obtain
\[
 f'(a)=f'(b),\qquad f''(a)+f''(b)\ge0 .
\]
The change of variable $z=a^{2/3}$ makes the contribution of
$t a^{5/3}$ to $f'(a)$ linear. Put $\phi(z)=f'(z^{3/2})$.
Then
\[
 4z^{2+s/2}\phi''(z)
   =(1-s/3)s(2+s)-5tc\,z^{(3+s)/2}.
\]
The right side is positive and nonincreasing on $(0,1]$.
Thus $\phi''(z)$ is positive and strictly decreasing, so
$\phi'$ is strictly increasing and strictly concave.

Integrating the strict inequality between $\phi'$ and its chord gives
\[
 \frac{\phi'(a^{2/3})+\phi'(b^{2/3})}{2}
 <\frac{\phi(b^{2/3})-\phi(a^{2/3})}{b^{2/3}-a^{2/3}}=0 .
\]
The smaller derivative is negative and has the larger weight in
\[
 f''(a)+f''(b)
 =\frac23\left(a^{-1/3}\phi'(a^{2/3})+
               b^{-1/3}\phi'(b^{2/3})\right)<0 .
\]
This contradicts the second derivative condition. Hence if $j$
entries are positive, each equals $1/j$. By \eqref{three:four} and the ordering of the
crossings, $j^{s/3}+tj^{-2/3}$ increases for integers $j\ge3$.
The correction $-5tc/(6j)$ is nondecreasing as well.
\end{proof}

\subsection*{Comparison with separated balls}

We first approximate each competitor by bounded sets. For $R>0$,
submodularity and isoperimetry give
\[
 S_s(E\cap B_R)\le S_s(E)+S_s(B_R)-S_s(E\cup B_R)\le S_s(E),
 \qquad B_R=B_R(0).
\]
This also holds for $s=1$. We may therefore truncate a competitor and restore its
volume by a dilation whose factor tends to one. The interaction
is continuous under this approximation, since
\begin{equation}\label{lip}
 |D_1(E)-D_1(F)|
 \le \pi\left[\left(\frac{|E|}{\omega}\right)^{2/3}
             +\left(\frac{|F|}{\omega}\right)^{2/3}\right]|E\triangle F|.
\end{equation}
To prove this bound, write
\[
 D_1(E)-D_1(F)=\frac12\int_{\mathbb R^3}(\mathbf1_E-\mathbf1_F)(x)
 \int_{\mathbb R^3}\frac{(\mathbf1_E+\mathbf1_F)(y)}{|x-y|}\,dy\,dx.
\]
We bound the inner integral from above by replacing each set
with the ball of the same volume centered at $x$ and using
$\int_{B_R(0)}|z|^{-1}\,dz=2\pi R^2$. The same bound holds
for any kernel between zero and $1/r$.

Next we approximate a bounded competitor by smooth bounded
sets of the same volume. Let $\eta\ge0$ be smooth with compact
support and $\int_{\mathbb R^3}\eta\,dx=1$. For $h>0$ put
\[
 E_{h,t}=\left\{x\in\mathbb R^3:
 h^{-3}\int_E\eta((x-y)/h)\,dy>t\right\}
 \quad(0<t<1).
\]
Then $\int_0^1 S_s(E_{h,t})\,dt\le S_s(E)$.
For $s=1$ this follows from the coarea formula. For $s<1$ we
integrate the absolute difference of the two indicators over the levels
and use the triangle inequality for the convolution.
As $h\downarrow 0$, $E_{h,t}$ converges in measure to $E$ uniformly for $t$
in $[\epsilon,1-\epsilon]$. Select regular levels in this interval
with perimeter of order $s$ at most $S_s(E)/(1-2\epsilon)+\epsilon$,
let $\epsilon\downarrow0$ and restore the volume by dilation.

When two bounded competitors move apart, both cross interactions
tend to zero. Approximation therefore gives subadditivity of the
infimum as a function of volume.

Fix $0<s<1$ and suppose every minimizer at this order is a ball.
We prove \eqref{three:lines} for $t>0$ satisfying \eqref{three:four}.
Novaga and Onoue \cite{NO} proved that minimizers are bounded
up to null sets. By their existence theorem for generalized
minimizers, the infimum at volume $V$ is the sum of the energies
of finitely many sets whose volumes add to $V$. To apply their
theorem, we multiply our energy by $\pi/(1-s)$. The resulting
kernel $\pi/(2(1-s)|z|)$ is locally integrable, decreases with
$|z|$ and tends to zero at infinity.

Each set in this decomposition minimizes at its own volume.
Otherwise subadditivity would give a smaller total energy.
By hypothesis these sets are balls. A ball of volume $aV$
contributes $a^{1-s/3}+ta^{5/3}$ in the units of \eqref{normalized}.
Lemma~\ref{scalar} now gives \eqref{three:lines}. Each of the
three values on the right can be approached by moving the
corresponding balls apart.

\subsection*{Averaging planar cuts}
We apply the cutting argument of Frank, Killip and Nam \cite{FKN}.
Suppose $E$ minimizes $S_s+\lambda D_1$ at volume $\omega$,
where $s<1$ and $\lambda=(V/\omega)^{(2+s)/3}=tS_s(B)/D_1(B)$.
For $\nu\in\mathbb S^2$ and $l\in\mathbb R$ separate the two pieces
\[
 A=\{x\in E:x\cdot\nu>l\},\qquad C=E\setminus A,\qquad m=|C|/\omega .
\]
By minimality, the change in energy as the separation between the
pieces tends to infinity is nonnegative. At the second transition we obtain a
sharper lower bound $S_s(B)\Phi(m)$ that depends only on $m$.
For now take $\Phi(m)=0$ on $[0,1]$.

Separation removes the attraction and repulsion between the pieces.
Thus
\begin{equation}\label{cross}
 S_s(B)\Phi(m)+\lambda\iint_{A\times C}\frac{du\,dv}{|u-v|}
 \le\frac{2(1-s)}{\pi}\iint_{A\times C}\frac{du\,dv}{|u-v|^{3+s}}.
\end{equation}
For fixed $u,v\in E$, the length of the set of
offsets with $u\in A$ and $v\in C$ is $((u-v)\cdot\nu)_+$,
where $a_+=\max\{a,0\}$. For $a\in\mathbb R^3\setminus\{0\}$ and
$f\in L^1([-|a|,|a|])$, polar coordinates with axis $a$ give
\begin{equation}\label{sphere:line}
 \frac1{4\pi}\int_{\mathbb S^2} f(a\cdot\nu)\,d\nu
 =\frac1{2|a|}\int_{-|a|}^{|a|}f(t)\,dt .
\end{equation}
With $a=u-v$ and $f(t)=t_+$ the right side is $|u-v|/4$.
After integration in $l$ and $\nu$ the last term in \eqref{cross}
is finite since $2+s<3$. Thus almost every cut is admissible.
The factor $|u-v|$ cancels the Coulomb kernel. Divide by
$5\pi S_s(B)/3$ and use $D_1(B)=3\omega^2/5$. Riesz
rearrangement \cite{Riesz} then gives
\begin{equation}\label{cutT}
 \begin{aligned}
 t+\frac{3}{5\pi}\int_{\mathbb S^2}\int_{\mathbb R}\Phi(m)\,dl\,d\nu
 &\le\frac{6(1-s)}{5\pi S_s(B)}
       \iint_{E\times E}\frac{du\,dv}{|u-v|^{2+s}}\\
 &\le T_s:=\frac{12s(3-s)}{5(2-s)(4-s)} .
 \end{aligned}
\end{equation}
In the last step we replace $E$ by $B$ in the double integral.
In polar coordinates this integral equals
$4\pi\omega\int_0^2 r^{-s}G_B(r)\,dr$, so the upper bound
follows from \eqref{balls}.

To compare the third and fourth lines, we apply Jensen's
inequality to \eqref{cross:average}. For $n=3$ the midpoint
of the interval lies below $4/9$,
since $3^{-2/3}<22/45$ and $4^{-2/3}<2/5$ by cubing.
As $(2/3)^s\le1-s/3$ by convexity, we get
\[
 \frac{4^{s/3}-3^{s/3}}{3^{-2/3}-4^{-2/3}}>\frac{9s}8\left(\frac32\right)^s
 \ge\frac{27s}{8(3-s)}>\frac{16s}{5(3-s)}\ge T_s .
\]
The last step uses $(2-s)(4-s)=(3-s)^2-1\ge3(3-s)^2/4$.
Thus every minimizer satisfies \eqref{three:four} strictly.

\subsection*{Compactness as the order varies}

\noindent\emph{Restoring volume.}
The following bound on the cost of restoring volume also applies in
Section~\ref{section:coul}.
Suppose $0<s\le1$ and $E$ minimizes the energy in
\eqref{normalized} at volume $\omega$. For every measurable
$H$ of finite volume,
\begin{equation}\label{quasi}
 \frac{S_s(E)-S_s(H)}{S_s(B)}
 \le (2+7t)\frac{|E\triangle H|}{\omega}.
\end{equation}
Comparison with the ball gives $S_s(E)/S_s(B)\le1+t$. Thus
we need only consider $S_s(H)<S_s(E)$ and $|E\triangle H|<\omega/2$.
Set $m=|H|/\omega\in(1/2,3/2)$. Compare $E$ with $m^{-1/3}H$.
The change of scale costs at most
\[
 \begin{aligned}
 \frac{|S_s(m^{-1/3}H)-S_s(H)|}{S_s(B)}
 &\le(1+t)|m^{s/3-1}-1|\le 2(1+t)|m-1|,\\
 \frac{|D_1(m^{-1/3}H)-D_1(H)|}{D_1(B)}
 &\le|1-m^{5/3}|\le2|m-1|.
 \end{aligned}
\]
In the second line we use $D_1(H)\le m^{5/3}D_1(B)$ and convexity
of $m^{5/3}$, with $(3/2)^{5/3}<2$. Finally \eqref{lip} gives
\[
 \frac{|D_1(H)-D_1(E)|}{D_1(B)}
 \le\frac54(1+m^{2/3})\frac{|E\triangle H|}{\omega}
 \le3\frac{|E\triangle H|}{\omega}.
\]
Since $|m-1|\le |E\triangle H|/\omega$, the three bounds give
\eqref{quasi}.

The same proof works if we replace $1/r$ in the interaction by
a radial kernel $J$ satisfying
\[
 0\le J(r)\le1/r,\qquad
 |R^6J(Rr)-J(r)|\le |R^5-1|/r\quad(r,R>0).
\]
We keep the normalization $D_1(B)$ fixed. The second inequality
bounds the change under dilation by the same Coulomb integral.

As the order varies, a nonspherical minimizer might spread out
or converge to a ball. Connectedness and a density bound rule
out the first possibility. The gap between the splitting and
stability thresholds rules out the second.

\begin{proof}[\smash{\raisebox{2.5ex}{\hypertarget{proof.open}{}}}Proof of Lemma~\ref{open}]
Suppose $s_j\to s\in(0,1]$. For each $j$ let $E_j$ be a
nonspherical minimizer of order $s_j$ at volume $V_j$.
By \cite[Theorem~1.1]{CG} we have $s_j<1$. We rescale $E_j$
to volume $\omega$ and keep the same notation. The coefficient
of $D_1$ is now $\lambda_j=(V_j/\omega)^{(2+s_j)/3}$. By Novaga and Onoue \cite{NO},
each $E_j$ is bounded. Since
$\inf_j s_j>0$, \eqref{cutT} and \eqref{balls} bound $\lambda_j$
uniformly.

\smallskip
\noindent\emph{A common diameter bound.}
We omit the index $j$. By \eqref{quasi} and \eqref{cutT},
\[
 S_s(E)\le S_s(H)+\frac{(2+7T_s)S_s(B)}{\omega}\,|E\triangle H|.
\]
The coefficient stays bounded for $s\ge\inf_j s_j>0$ by
\eqref{balls}. Multiplication by $\pi$ gives condition (3.1)
of Figalli, Fusco, Maggi, Millot and Morini \cite{FFMMM}. By their
Lemma~3.1 the density-one representative
$\{x:\lim_{r\downarrow0}|E\cap B_r(x)|/(\omega r^3)=1\}$ is open.
Every ball centered on its boundary meets both phases in positive
volume. For a fixed small $r>0$, the same lemma and \eqref{balls}
give $|B_r(z)\cap E|\ge cr^3$ uniformly on the closed support.
Either $B_{r/2}(z)$ lies in the set or it contains a boundary
point. In the latter case we apply the density bound at that
point with radius $r/2$.

Next we show that the support
$\{x:|B_r(x)\cap E|>0\text{ for all }r>0\}$ is connected. If it
were disconnected, we could separate it into two nonempty compact
pieces at positive distance. Such a separation would split $E$ into two sets $A,C$
of positive volume. Translating $A$ by a small vector $z$ changes
only the cross term
\[
 \iint_{A\times C}\left(\frac{\lambda}{|u+z-v|}
 -\frac{2(1-s)}{\pi |u+z-v|^{3+s}}\right)\,du\,dv.
\]
The Coulomb kernel is harmonic away from its pole. Thus the
Laplacian at $z=0$ is
\[
 -\frac{2(1-s)(3+s)(2+s)}{\pi}\iint_{A\times C}
      \frac{du\,dv}{|u-v|^{5+s}}<0 ,
\]
which is impossible at a local minimum.

Project the support onto a diameter. The projection fills the
interval, so we can choose points of the support at projected
distances $0,2r,4r,\ldots$ from one end. The open balls of radius
$r$ about them are disjoint. There are at most $\omega/(cr^3)$
such balls, which bounds the diameter.

\smallskip
\noindent\emph{Passing to the limit.}
We translate each $E_j$ so that $\int_{E_j} x\,dx=0$. The uniform
diameter bound then places all the sets in a fixed ball. By \cite[Theorem~3.3 and its proof]{FFMMM}
we can take a subsequence with $\lambda_j\to\lambda\ge0$,
$E_j\to E$ in measure and $S_s(E)\le\liminf_j S_{s_j}(E_j)$.
At $s=1$ we use the lower bound of Ambrosio, De Philippis and
Martinazzi \cite{ADPM}.

For a smooth bounded $H$ we have $S_{s_j}(H)\to S_s(H)$.
At $s=1$ this is Remark~\ref{gamow:classical}. Otherwise use
dominated convergence in
\[
 S_s(H)=\frac{1-s}{2\pi}\int_{\mathbb S^2}\int_0^\infty
 \frac{|H\triangle(H+r\nu)|}{r^{1+s}}\,dr\,d\nu ,
\]
since the numerator is at most $\min\{rP(H),2|H|\}$.
Thus when $|H|=\omega$, minimality and \eqref{lip} give
\begin{align*}
 S_s(E)+\lambda D_1(E)&\le\liminf_j
   \big(S_{s_j}(E_j)+\lambda_jD_1(E_j)\big)\\
 &\le S_s(H)+\lambda D_1(H).
\end{align*}
By approximation, $E$ minimizes the energy. If $E$ is nonspherical,
then $\lambda>0$ by isoperimetry, and rescaling proves the claim.

\smallskip
\noindent\emph{Why the limit cannot be a ball.}
Suppose $E=B$. Comparison with two equal balls and convexity give
\[
 \frac{\lambda D_1(B)}{S_s(B)}\le\frac{2^{s/3}-1}{1-2^{-2/3}}
 \le s\frac{2^{1/3}-1}{1-2^{-2/3}}<\frac{3s}4\le\frac{s(3+s)}4 .
\]
Thus for all large $j$,
$\lambda_j D_1(B)/S_{s_j}(B)<s_j(3+s_j)/4$.
By \cite[Corollary~3.6]{FFMMM},
\[
 \partial E_j=\{(1+\varphi_j(\theta))\theta:\theta\in\mathbb S^2\},
 \qquad \|\varphi_j\|_{C^1(\mathbb S^2)}\longrightarrow0 .
\]
At Riesz order two the interaction in \cite{FFMMM} is $2D_1$.
By (7.21) there, $\lambda_j/2$ is below half their stability
threshold. Since $\varphi_j\not\equiv0$ and the barycenter is
fixed, their Theorem~8.1 and (8.1)--(8.2) give
\[
 S_{s_j}(E_j)+\lambda_jD_1(E_j)>S_{s_j}(B)+\lambda_jD_1(B).
\]
This contradicts minimality.
\end{proof}

\subsection*{The two possible volumes}

\begin{proof}[\smash{\raisebox{2.5ex}{\hypertarget{proof.first}{}}}Proof of Proposition~\ref{first}]
Fix $t$ satisfying \eqref{three:four}. Choose $s_j\downarrow s$
with $s<s_j<1$. For large $j$, \eqref{three:four} still holds
at order $s_j$. Every minimizer at that order is a ball.
We apply \eqref{three:lines} to a smooth bounded competitor at
order $s_j$ and let $j\to\infty$. Approximation gives the same
bound for every competitor. Separated balls approach this bound.

By \eqref{cutT}, the parameter of our minimizer lies in the
interior of this range of $t$.
As in the scaling argument of Frank and Nam \cite{FN}, its line
in \eqref{normalized} lies above the lower envelope in
\eqref{three:lines} and touches it at $t$.

We claim that this line cannot touch the envelope twice.
Otherwise $E$ minimizes $S_s+\lambda D_1$ for two distinct
values of $\lambda$. By the density estimates for \eqref{quasi}
we can take $E$ open. Every ball centered on its boundary meets
both phases in positive volume. For $X\in C_c^1(\mathbb R^3;\mathbb R^3)$ and small $|h|$, set
\[
 E_h=\{x+hX(x):x\in E\}.
\]
Both first variations along $(\omega/|E_h|)^{1/3}E_h$ vanish.
A change of variables justifies differentiation, since $|X(x)-X(y)|\le C|x-y|$ bounds
the derivative of each kernel by a multiple of that kernel.

Subtracting the two equations cancels the perimeter. Thus
the Coulomb energy alone is stationary under the volume constraint.
Its first variation has one term from the deformation and one
from the dilation. With $g(x)=\omega^{-1}\int_E|x-y|^{-1}\,dy$
and $5D_1(B)=3\omega^2$, we obtain
\[
 0=\omega\int_E\operatorname{div}(gX)\,dx
 -\frac{5D_1(E)}{3\omega}\int_E\operatorname{div}X\,dx
 =\omega\int_E\operatorname{div}\left[
       \left(g-\frac{D_1(E)}{D_1(B)}\right)X\right]dx .
\]
The kernel has a locally integrable gradient. Continuity of
translations in $L^1$ and boundedness of $E$ give $g\in C^1$.
Where $g-D_1(E)/D_1(B)$ is nonzero we can divide a test field
by this difference. There the distributional gradient of
$\mathbf1_E$ vanishes, so each ball in this open set lies in one
phase up to a null set. It follows that
$g(x)=D_1(E)/D_1(B)$ at every $x\in\partial E$.
Fraenkel's characterization \cite{Fraenkel}, stated for bounded
open sets in \cite[Theorem~1]{Reichel}, forces $E$ to be a ball.
This proves our claim.

On each straight segment of the envelope, the difference
between the minimizing line and the envelope is affine and
nonnegative. If it vanishes at an interior point, it vanishes
on the entire segment. Thus contact is possible only at a corner.
There the slope of the minimizing line must lie between the two
adjacent slopes. Equality with either slope would again give a
whole segment of contact. This proves the strict inequalities.
The identity follows by equating the energies at the corner.
\end{proof}

\section{Stability and bounds on the ordinary perimeter}\label{sec:stabilitytest}

We bound the ordinary perimeter at both transitions.
For $s\ge9/10$ the bounds suffice for the final comparison.
For smaller $s$ we sharpen them in Section~\ref{sec:radial}.

We take $|E|=\omega$. In \eqref{transitions}, $n=1$ gives the first
transition and $n=2$ the second.

\begin{lemma}[\hyperlink{proof.nearone:loss}{\textcolor{black}{Perimeter bounds at the two transitions}}]\label{nearone:loss}
Let $s$ and $E$ be as in Proposition~\ref{first}.
Then
\begin{equation}\label{nl:bound}
 P(E)<10\pi\qquad\text{if }n=1\text{ or if }n=2\text{ and }s\ge1/2.
\end{equation}
For $9/10\le s<1$ we have the sharper bounds
\begin{align}
 n=1&\quad\Longrightarrow\quad
 \frac{P(E)}{4\pi}-1<0.855\left(1-\frac{D_1(E)}{D_1(B)}\right),\label{loss:one}\\
 n=2&\quad\Longrightarrow\quad
 \frac{P(E)}{4\pi}+1.37\frac{D_1(E)}{D_1(B)}<2.19.\label{loss:two}
\end{align}
\end{lemma}

We use the second variation at any minimizer $E$ of
$S_s+\lambda D_1$ at volume $\omega$, with $0<s<1$ and $\lambda>0$.
Take the open representative of Section~\ref{sec:two}. The potential
$g(x)=\omega^{-1}\int_E|x-y|^{-1}\,dy$ is Lipschitz because
$|x-y|^{-2}$ is integrable near $x$ and bounded for $|x-y|\ge1$.

By Lemma~\ref{contacts} below, $E$ has finite perimeter.
Let $\nu$ be the outward unit normal on the reduced boundary
$\partial^*E$ and let $dA=d\mathcal H^2$. We use
\[
 d\rho=\frac{dA}{4\pi},\qquad
 \int_{\partial^*E}d\rho=\frac{P(E)}{4\pi},\qquad
 \mu=\frac{\lambda\omega}{2^{2-s}}=\frac{5t}{s(3-s)}
\]
with $t=\lambda D_1(B)/S_s(B)$ as in \eqref{normalized}.
For distinct $x,y\in\partial^*E$ set $z=y-x$ and write
\[
 N_x(y)=\nu(x)-2\frac{\nu(x)\cdot z}{|z|^2}z .
\]
This is the normal at $y$ to the oriented sphere through $x,y$
with normal $\nu(x)$ at $x$. We include the plane as a
limiting case.
Let $L=\sup_{x,y\in E}|x-y|$. To compare $\nu(y)$ with $N_x(y)$
at each distance, define a measure $Z$ on $(0,L]$ by
\begin{equation}\label{def:Z}
 \int_{(0,L]}\psi(r)\,dZ(r)
 =\iint_{(\partial^*E)^2}\psi(|x-y|)\big(1-N_x(y)\cdot\nu(y)\big)\,d\rho(x)d\rho(y)
\end{equation}
for every nonnegative measurable $\psi$ on $(0,L]$. The diagonal has product
measure zero. Taking $\psi=1$ shows that $Z((0,L])\le P(E)^2/(8\pi^2)$.
For a ball we have $Z=0$.

Let $G(r)$ be the mean fraction of overlap and $h(E,r)$ the
mean volume lost under translations of length $r$. Thus
\[
 G(r)=\frac1{4\pi\omega}\int_{\mathbb S^2}|E\cap(E+r\theta)|\,d\theta
     =1-\frac{h(E,r)}{\omega}\qquad(r\ge0).
\]
The quantity that enters the second variation is
\begin{equation}\label{Dshape}
 \begin{aligned}
 D&=2^s(1-s^2)\int_0^\infty\left(\frac{P(E)}{4\pi}+\frac43G'(r)\right)\frac{dr}{r^{2+s}}\\
 &=\frac{2^{2+s}(1-s^2)(2+s)}3\int_0^\infty
         \left(G(r)-1+\frac{3P(E)}{16\pi}r\right)\frac{dr}{r^{3+s}} .
 \end{aligned}
\end{equation}

\pagebreak[3]
\begin{samepage}
\begin{proposition}[\hyperlink{proof.normalstab}{\textcolor{black}{Stability at fixed volume}}]\label{normalstab}
Both $D$ and $\int_{(0,L]}r^{-3-s}\,dZ(r)$ are finite. We have
\begin{equation}\label{normalcoercive}
 \int_{\partial^*E}\left|\frac{S_s(E)}{S_s(B)}
       +s\mu\left(\frac{D_1(E)}{D_1(B)}-g\right)\right|^{(1+s)/s}\,d\rho\le D
\end{equation}
and
\begin{equation}\label{normalstability}
 \begin{aligned}
 D&+\int_{(0,L]}\left(\frac{2^{1+s}(1-s)}{r^{3+s}}-\frac{3\mu}{r}\right)dZ(r)
 +2(2+s)\mu\frac{P(E)}{4\pi}\int_{\partial^*E}g\,d\rho\\
 &\le 2\mu+\left(\frac{P(E)}{4\pi}\right)^2
 \left[\frac{S_s(E)}{S_s(B)}+2(1+s)\mu\frac{D_1(E)}{D_1(B)}\right].
 \end{aligned}
\end{equation}
Moreover,
\begin{equation}\label{normalM}
 \begin{aligned}
 Z((0,L])&=\left(\frac{P(E)}{4\pi}\right)^2
 -\frac{1}{4\pi^2}\iint_{E\times E}\frac{dx\,dy}{|x-y|^2},\\
 \int_{(0,L]}\frac{dZ(r)}r&=\iint_{(\partial^*E)^2}\frac{d\rho(x)d\rho(y)}{|x-y|}-1 .
 \end{aligned}
\end{equation}
\end{proposition}
\end{samepage}

We first prove Proposition~\ref{normalstab}. To deduce
Lemma~\ref{nearone:loss}, we express both energy differences
and $D-1$ in terms of $M(r)$ from \eqref{intro:pairs}.

\subsection*{Regularity away from finitely many points}

Unless stated otherwise, $E$ is a minimizer as in Proposition~\ref{normalstab}.
The singular set is
\[
 \Sigma=\{x\in\partial E:\partial E\text{ is not a }C^{1,\alpha}
 \text{ graph near }x\text{ for any }\alpha>0\}.
\]
We call points of $\partial E\setminus\Sigma$ regular.

\begin{lemma}\label{contacts}
The singular set $\Sigma$ is finite. Moreover, $P(E)<\infty$ and
$\mathcal H^2(\partial E\cap B_r(x))\le C_E r^2$ for $x\in\mathbb R^3$ and $r>0$.
\end{lemma}

\begin{proof}
If we change $E$ only inside a ball of radius $r$, the error term
in \eqref{quasi} is at most $Cr^3$, even after we remove the
normalization of the fractional perimeter. Since
$r^3\le r^{3-s+s/2}$ for $0<r\le1$, this gives almost minimality
with exponent $s/2$ in the notation of Dipierro, Savin, Valdinoci
and Villa \cite{DSVV}.

Fix $x\in\partial E$ and $r_j\downarrow0$. By
\cite[Theorem~5.3]{DSVV}, a subsequence of $(E-x)/r_j$ converges
locally in measure to a minimizing cone. Its boundary is regular
away from the vertex. Otherwise dilation of a singular point
away from the vertex would give a ray of singular points,
contrary to the dimension bound in
\cite[Theorems~1.11 and 5.4]{DSVV}.

We need a uniform area bound on annuli about $x$. The rescaled
boundaries converge locally in Hausdorff distance to the boundary
of the cone. The two-sided density estimates exclude limits of
boundary points in the interior of either limiting phase.
Conversely, each ball about a limiting boundary point eventually
meets both phases. Near a nonzero point of the limiting boundary we can
therefore enclose the rescaled boundaries in a slab of the
thickness required by \cite[Theorem~1.7]{DSVV}. The constants of almost
minimality stay bounded under these rescalings. In a smaller
ball the boundaries are regular and, by \cite[(4.3)]{DSVV},
\[
 |(v-u)\cdot\nu(u)|\le C|v-u|^{1+\alpha}
\]
for boundary points $u,v$, with $C,\alpha>0$ independent of $j$.

Take the tangent plane to the limit cone at the chosen point
to be horizontal. As $u$ tends to this point, the last inequality
and the convergence of the boundaries imply that every limit
of the normals is vertical. In a smaller ball we therefore have $|\nu(u)\cdot e_3|>3/4$ and
$C|v-u|^\alpha<1/4$. The absolute dot product of any unit secant vector
with the normal at its endpoint is then less than $1/4$, so its distance from either vertical unit vector
is at least $1/2$. Projection onto the horizontal plane is
therefore injective with uniformly Lipschitz inverse.

Cover the limiting boundary in $1\le |y|\le2$ by finitely many
such balls. On this annulus the rescaled boundaries are regular.
Projecting each graph bounds their area by $C R^2$ in each
ball of radius $R\le1$. The same conclusions hold uniformly
at all sufficiently small scales about $x$. Otherwise a sequence
of scales violating regularity or with unbounded area ratios
would have a subsequence as above.

Thus no point of $\partial E$ is an accumulation point of $\Sigma$,
so $\Sigma$ is finite by compactness. Summing over dyadic annuli
gives the area bound in balls centered at singular points.
For a ball of radius $R$ near a singular point, use this bound
if its center is within $2R$ of the point. Otherwise it meets
only a bounded number of the annuli, where the graph bounds
apply. Away from $\Sigma$ use compactness and regularity.
Finally apply the divergence theorem off small balls about the
singular points. Their total area tends to zero, so
$P(E)\le\mathcal H^2(\partial E)<\infty$.

\end{proof}

\subsection*{Spherical caps and a pointwise curvature inequality}

Here $\partial^*E=\partial E\setminus\Sigma$ up to a set of
area zero. We write $\mathbf1_E(y)=1$ for $y\in E$ and $0$
otherwise.

We use the same spherical cap estimate for curvature and overlap.
For a set $A$ of finite volume and perimeter, $x\in\mathbb R^3$ and $r>0$, put
\[
 h(A,r)=|A|-\frac1{4\pi}\int_{\mathbb S^2}|A\cap(A+r\theta)|\,d\theta,
 \qquad a(x,r)=\frac1{4\pi}\int_{\mathbb S^2}\mathbf1_A(x-r\theta)\,d\theta .
\]
Differentiating in distributions and applying Gauss--Green gives,
for almost every $r>0$,
\begin{equation}\label{cap:common}
 \begin{gathered}
 \partial_r h(A,r)
 =\int_{\partial^*A}\frac1{4\pi}\int_{\mathbb S^2}
 (\nu(x)\cdot\theta)\mathbf1_A(x-r\theta)\,d\theta\,dA_x,\\
 \left|\frac1{4\pi}\int_{\mathbb S^2}(\nu(x)\cdot\theta)
 \mathbf1_A(x-r\theta)\,d\theta\right|
 \le a(x,r)(1-a(x,r))\le\tfrac14 .
 \end{gathered}
\end{equation}
Among regions of area $4\pi a$ on the unit sphere, the
cap $\nu\cdot\theta\ge1-2a$ maximizes the integral of $\nu\cdot\theta$.
Its normalized value is $\tfrac12\int_{1-2a}^1 t\,dt=a(1-a)$
by \eqref{sphere:line}. The opposite cap gives the minimum.
In particular $h(A,r)\le rP(A)/4$. Equality in the upper bound
for the signed integral requires the maximizing cap, up to a null set.

Taking $A=E$ gives $G'(r)\ge-3P(E)/(16\pi)$ for almost every
$r>0$. This also proves the identity in \eqref{Dshape} by
Tonelli's theorem. The expression in parentheses in the second
line is the integral of $G'(t)+3P(E)/(16\pi)$ over $0\le t\le r$.
For the unit ball, substitution of $G_B$ gives $D=1$.

At a point $x$ where the boundary of $E$ is $C^2$, put
\begin{align*}
 H_s(x)&=\frac{1-s}\pi\lim_{\epsilon\downarrow0}\int_{\mathbb R^3\setminus B_\epsilon(x)}
        \frac{\mathbf1_{E^c}(y)-\mathbf1_E(y)}{|y-x|^{3+s}}\,dy,\\
 Q_s(x)&=\frac{2(1-s)}\pi\int_{\partial^* E}\frac{1-\nu(x)\cdot\nu(y)}
       {|y-x|^{3+s}}\,dA_y .
\end{align*}
On the unit sphere $H_s=2^{2-s}/s$ by dilation of \eqref{balls}.
Also $Q_s=2^{2-s}$, since $1-\nu(x)\cdot\nu(y)=|x-y|^2/2$ and the
surface area element in the distance $r=|x-y|$ is $2\pi r\,dr$.

\begin{lemma}[A sharp estimate for the normal variation]\label{sharpnormal}
Let $E$ be a bounded open set of finite perimeter, with $C^2$
boundary near $x\in\partial E$. Then
\begin{equation}\label{normalpoint}
 Q_s(x)\ge 2^{2-s}\left|\frac{s H_s(x)}{2^{2-s}}\right|^{(1+s)/s}
      +\frac{2(1-s)}\pi\int_{\partial^*E}\frac{1-N_x(y)\cdot\nu(y)}
                              {|x-y|^{3+s}}\,dA_y .
\end{equation}
Equality at even one such point holds only for a ball, up to a null set.
\end{lemma}

\begin{proof}
Let $H_x=\{y:\nu(x)\cdot(y-x)<0\}$ be the
tangent half-space. The divergence in $y$ of
$(N_x-\nu(x))|z|^{-3-s}$ is $2(1+s)(\nu(x)\cdot z)|z|^{-5-s}$.
The flux on the tangent plane is zero. Applying the divergence
theorem to $E$ and $H_x$ and subtracting gives
\begin{equation}\label{reflectflux}
 \int_{\partial^*E}\frac{(N_x(y)-\nu(x))\cdot\nu(y)}{|z|^{3+s}}\,dA_y
 =2(1+s)\int_{E\triangle H_x}\frac{|\nu(x)\cdot z|}{|z|^{5+s}}\,dy.
\end{equation}
Here $(\mathbf1_E-\mathbf1_{H_x})\nu(x)\cdot z$ equals
$\mathbf1_{E\triangle H_x}|\nu(x)\cdot z|$. To justify the subtraction,
first remove $B_r(x)$. By quadratic contact with the
tangent plane, the part of $\partial B_r(x)$ in $E\triangle H_x$
has area $O(r^3)$ and satisfies $|N_x-\nu(x)|=O(r)$.
Hence the flux error is $O(r^{1-s})$. The flux at infinity vanishes.

Now take $A=E$ in \eqref{cap:common}. At each radius $r$ the
tangent half-space occupies a hemisphere. The normalized integral
of $\nu(x)\cdot\theta$ on this hemisphere is $1/4$. Subtracting
the corresponding integral for $E$ gives at least
$1/4-a(x,r)(1-a(x,r))=(1-2a(x,r))^2/4$.
In polar coordinates \eqref{reflectflux} therefore gives
\[
 Q_s(x)-\frac{2(1-s)}\pi\int_{\partial^*E}
 \frac{1-N_x(y)\cdot\nu(y)}{|x-y|^{3+s}}\,dA_y
 \ge4(1-s^2)\int_0^\infty\frac{(1-2a(x,r))^2}{r^{2+s}}\,dr .
\]
The same fraction of the sphere enters the curvature formula
\[
 H_s(x)=4(1-s)\int_0^\infty\frac{1-2a(x,r)}{r^{1+s}}\,dr .
\]
To compare these two integrals, complete the square. For $|v|\le1$
and $k\in\mathbb R$,
\[
 v^2\ge kr v-(kr/2)^2+(|kr|/2-1)_+^2 .
\]
Use $v=1-2a(x,r)$ and integrate. For $k\ne0$, splitting at $2/|k|$ gives
\[
 4(1-s^2)\int_0^\infty
 \frac{(kr/2)^2-(|kr|/2-1)_+^2}{r^{2+s}}\,dr
 =\frac{2^{2-s}}{s}|k|^{1+s}.
\]
Thus the lower bound is $(1+s)kH_s(x)-2^{2-s}|k|^{1+s}/s$.
The maximum occurs when $k$ has the sign of $H_s(x)$ and
$|k|^s=s|H_s(x)|/2^{2-s}$. This proves \eqref{normalpoint}.

Equality requires the maximizing cap at almost every radius.
Equality in the square requires $1-2a(x,r)$ to be the projection
of $kr/2$ onto $[-1,1]$. Hence, up to null sets,
$E=\{y:\nu(x)\cdot(y-x)+k|y-x|^2/2<0\}$.
Boundedness forces $k>0$, so this is a ball.
\end{proof}

\subsection*{The second variation at fixed volume}

\begin{proof}[\smash{\raisebox{2.5ex}{\hypertarget{proof.normalstab}{}}}Proof of Proposition~\ref{normalstab}]
\emph{First variation.}
After a deformation we can restore the volume $\omega$ by
dilation. Differentiating the resulting energy shows
that $S_s+\lambda D_1-\gamma|\cdot|$ is stationary, with
\[
 \gamma=\frac{(3-s)S_s(E)+5\lambda D_1(E)}{3\omega}.
\]

We next prove that the local boundary graphs are twice
differentiable. Extend a regular chart to the subgraph $\{(x,t):t<\varphi(x)\}$
of a bounded Lipschitz function on $\mathbb R^2$. Use vertical
variations $\varphi+\epsilon\psi$ with $\psi$ smooth and supported
in a smaller chart. The extension changes the set only at a positive distance
from the support of the variation. It therefore adds a smooth
function of the ambient point to the curvature equation.
For $x,y\in\mathbb R^2$ and $r=|x-y|$, integration in the two
vertical variables gives
\[
 \int_0^\infty\frac{a\,da}
 {(r^2+(a+\varphi(y)-\varphi(x))^2)^{(3+s)/2}} .
\]
Differentiating under the variation and integrating by parts
in $a$ gives
\[
 -(\psi(y)-\psi(x))\int_{\varphi(y)-\varphi(x)}^\infty
              \frac{da}{(r^2+a^2)^{(3+s)/2}} .
\]
The absolute value is bounded by $C\min(r,1)r^{-2-s}$. Since
at least one base point lies in the support of $\psi$ whenever
the integrand is nonzero, the integral converges absolutely.
Interchanging $x$ and $y$ and averaging gives Fall's weak
formulation of the prescribed nonlocal mean curvature equation
\cite{Fall}. Its right side is Lipschitz. Up to constant factors,
it is the restriction of $\gamma-\lambda\omega g$ and a smooth
correction to the graph. Fall's regularity theorem for Lipschitz
graphs, with order $(1+s)/2$, gives $C^{2,\beta}$ regularity
for every $0<\beta<s$.

On the regular boundary, \eqref{balls} gives
\begin{equation}\label{stationary}
 H_s+\lambda\omega g=\gamma,\qquad \frac{sH_s}{2^{2-s}}=\frac{S_s(E)}{S_s(B)}
       +s\mu\left(\frac{D_1(E)}{D_1(B)}-g\right).
\end{equation}

\emph{Second variation.}
Let $\eta$ be a $C^1$ normal speed with compact support on the
regular boundary. The second variation of
$S_s+\lambda D_1-\gamma|\cdot|$ is
\begin{align*}
 &\frac{1-s}\pi\iint_{(\partial^*E)^2}\frac{(\eta(x)-\eta(y))^2}{|x-y|^{3+s}}\,dA_xdA_y
       -\int_{\partial^*E} Q_s\eta^2\,dA\\
 &\qquad +\lambda\iint_{(\partial^*E)^2}\frac{\eta(x)\eta(y)}{|x-y|}\,dA_xdA_y
       +\lambda\omega\int_{\partial^*E}\partial_\nu g\,\eta^2\,dA .
\end{align*}
To verify this formula, replace $r$ in the fractional kernel by
$(r^2+\epsilon^2)^{1/2}$. Differentiating the resulting curvature
at a moving point $x$ and applying the divergence theorem gives
\[
 \frac{2(1-s)}\pi\int_{\partial^*E}
 \frac{\eta(x)\nu(x)\cdot\nu(y)-\eta(y)}
      {(|x-y|^2+\epsilon^2)^{(3+s)/2}}\,dA_y .
\]
The first term comes from moving $x$ and the second from moving
the domain of integration. We multiply by $\eta(x)$ and average
the resulting expression with the one obtained by interchanging
$x,y$. This gives the first line of the second variation. The
same calculation for $\omega g$ gives the second line.
The terms from differentiating area and speed are multiplied
by the regularized curvature plus $\lambda\omega g-\gamma$, which
tends uniformly to zero on the support by \eqref{stationary}.
To see the uniform convergence, subtract the tangent half-space.
The contribution from distances below $r$ is then $O(r^{1-s})$
uniformly on these compact $C^2$ charts. The other terms converge because
$(\eta(x)-\eta(y))^2$ and $1-\nu(x)\cdot\nu(y)$ vanish quadratically
on the regular charts used here. In the original volume integrals
we may take a linear deformation with a $C^1$ velocity field
extending $\eta\nu$ and vanishing near $\Sigma$. The difference
of velocities at two points is $O(|x-y|)$, so both derivatives of
the smoothed kernel are bounded by $C|x-y|^{-3-s}$. This is
integrable on $E\times E^c$.

\emph{Restoring the volume.}
For a $C^1$ extension $X$ of $\eta\nu$ as above set
$E_h=\{x+hX(x):x\in E\}$ and $V(h)=|E_h|$.
Primes denote derivatives at $h=0$. By minimality, the second
derivative at zero of
\[
 (\omega/V(h))^{1-s/3} S_s(E_h)+\lambda(\omega/V(h))^{5/3}D_1(E_h)
\]
is nonnegative. The terms containing $V''$ sum to $-\gamma V''$.
For the remaining terms, use stationarity
$S_s'+\lambda D_1'=\gamma V'$. Differentiating the powers of
$\omega/V$, we obtain the following correction to the second variation
\[
 \left(\frac{V'}{3\omega}\right)^2
 \big[s(3-s)S_s+10(1+s)\lambda D_1\big]
 -2(2+s)\lambda\frac{V'}{3\omega}D_1' .
\]

Choose a smooth cutoff $0\le\eta\le1$ with Lipschitz constant
$C/r$, equal to zero within distance $r$ of $\Sigma$ and to one
at distance at least $2r$.
The support of $1-\eta$ on the boundary has area $O_E(r^2)$
by Lemma~\ref{contacts}. For each $x$ in this support, summing the area estimate over
annuli of radii $2^k r$, gives
\[
 \int_{\partial^*E}\frac{(\eta(x)-\eta(y))^2}{|x-y|^{3+s}}\,dA_y
 \le C_E\sum_{k\in\mathbb Z}
    \frac{\min\{1,2^{2k}\}}{(2^k r)^{1+s}}\le C_{E,s}r^{-1-s}.
\]
By symmetry the first double integral is $O_{E,s}(r^{1-s})$,
which tends to zero. The same area estimate ensures integrability
of the Coulomb kernel on the product of the boundary with itself.
The first variation gives, as $r\downarrow0$,
\[
 \frac{V'}{3\omega}=\int_{\partial^*E}\eta\,d\rho\to \frac{P(E)}{4\pi},\qquad
 \frac{D_1'}{4\pi\omega}=\int_{\partial^*E} g\eta\,d\rho\to\int_{\partial^*E} g\,d\rho .
\]
Also $\int_{\partial^*E}\partial_\nu g\,d\rho=-1$ by $-\Delta g=3\mathbf1_E$,
as one sees by first smoothing $g$.

\emph{A single flux identity.}
We compute both integrals in \eqref{normalM} at once.
Fix $x\in\partial^*E$ and write $y=x+r\theta$ with $r>0$ and
$\theta\in\mathbb S^2$. For $\psi$ smooth on $[0,\infty)$,
\[
 \operatorname{div}_y\big(\psi(r)N_x(y)\big)
 =-(\nu(x)\cdot\theta)\big(\psi'(r)+4\psi(r)/r\big).
\]
Apply the divergence theorem in $y\in E$ and integrate in
$x\in\partial^*E$ against $d\rho(x)$. Polar coordinates and
\eqref{cap:common}, with the direction reversed, give
\begin{equation}\label{flux:radial}
 \iint_{(\partial^*E)^2}\psi(r)N_x(y)\cdot\nu(y)\,d\rho(x)d\rho(y)
 =-\frac13\int_0^\infty (r^2\psi'+4r\psi)G'(r)\,dr .
\end{equation}
The identity extends to $\psi=1/r$. For $\psi=1$
and $\psi=1/r$ the flux across the omitted sphere
of radius $\epsilon$ is $O(\epsilon^2)$ and $O(\epsilon)$,
respectively. The area bound in Lemma~\ref{contacts} also gives
absolute convergence on the left. For $\psi=1$ the right side is
$\tfrac43\int_0^\infty G(r)\,dr=(4\pi^2)^{-1}
\iint_{E\times E}|x-y|^{-2}\,dx\,dy$ by polar integration. For $\psi=1/r$ it is $G(0)=1$.
This proves \eqref{normalM}.

Now divide the second variation and the volume correction by
$4\pi\,2^{2-s}$. By \eqref{normalM}, the sum of the two Coulomb
terms in the second variation tends to
$2\mu+3\mu\int_{(0,L]}r^{-1}\,dZ(r)$. By \eqref{balls}, the
correction tends to
\[
 \left(\frac{P(E)}{4\pi}\right)^2
 \left[\frac{S_s(E)}{S_s(B)}+2(1+s)\mu\frac{D_1(E)}{D_1(B)}\right]
 -2(2+s)\mu\frac{P(E)}{4\pi}\int_{\partial^*E} g\,d\rho .
\]
Move the curvature term to the other side and apply Fatou's
lemma as $r\downarrow0$. This gives \eqref{normalstability} with
$D+2^{1+s}(1-s)\int_{(0,L]}r^{-3-s}\,dZ(r)$ replaced by
$2^{s-2}\int_{\partial^*E}Q_s\,d\rho$.

To relate the curvature term to the overlap, subtract in
\eqref{cap:common} the integral for the tangent half-space
$H_x$ in \eqref{reflectflux}. Its normalized value is $1/4$.
Thus
\[
 G'(r)+\frac{3P(E)}{16\pi}=\frac3{4\pi}\int_{\partial^*E}\int_{\mathbb S^2}
 |\nu(x)\cdot\theta|\mathbf1_{E\triangle H_x}(x-r\theta)\,d\theta\,d\rho(x).
\]
Integrate \eqref{reflectflux} over $x\in\partial^*E$ against $d\rho(x)$ and use polar coordinates
about $x$ on its right side. By \eqref{Dshape} we get
\[
 2^{s-2}\int_{\partial^*E} Q_s\,d\rho
 =2^{1+s}(1-s)\int_{(0,L]}r^{-3-s}\,dZ(r)+D .
\]
Since both terms are nonnegative, the bound on $\int_{\partial^*E} Q_s\,d\rho$
proves that each is finite and gives \eqref{normalstability}.
Finally, integrate the pointwise estimate in Lemma~\ref{sharpnormal} over $\partial^*E$ against $d\rho$
and use \eqref{stationary} to obtain \eqref{normalcoercive}.
\end{proof}

\subsection*{The boundary potential and the loss of overlap}

To apply Proposition~\ref{normalstab} to the perimeter, we need a
lower bound on the boundary integral of $g$. We also compare
the overlap of $E$ with that of a ball of the same perimeter.

For every set of volume $\omega$ we have
\[
 |\nabla g(x)|^2\le g(x).
\]
In polar coordinates about $x$,
\begin{align*}
 2|\nabla g(x)|^2-g(x)
 &=\frac1\omega\int_{\mathbb S^2}\int_0^\infty
 \mathbf1_E(x+r\theta)(2\nabla g(x)\cdot\theta-r)\,dr\,d\theta\\
 &\le\frac2\omega\int_{\mathbb S^2}(\nabla g(x)\cdot\theta)_+^2\,d\theta
 =|\nabla g(x)|^2 .
\end{align*}
We integrated the positive part over $0<r<\infty$ and used \eqref{sphere:line}.

For a bounded set of finite perimeter, Cauchy--Schwarz now gives
\begin{equation}\label{field}
 1=\left(\int_{\partial^*E} -\partial_\nu g\,d\rho\right)^2
 \le \frac{P(E)}{4\pi}\int_{\partial^*E}|\nabla g|^2\,d\rho
 \le \frac{P(E)}{4\pi}\int_{\partial^*E} g\,d\rho .
\end{equation}
Here we used the flux formula from the proof of
Proposition~\ref{normalstab}. For smooth sets the bound is due to
Chodosh and Ruohoniemi \cite[Theorem~6]{CR}.

We include the proof of our estimate in \cite[Lemma~2.5]{DL}
because we need the exact coefficient of the cubic term.

\begin{lemma}\label{staboverlap}
Let $0<|A|<\infty$ and $P(A)=4\pi R^2$. Then
\begin{equation*}
 h(A,r)\le h(B_R,r)
 =\begin{cases}
  \pi R^2r-\pi r^3/12,&0\le r\le 2R,\\
  4\pi R^3/3,&r\ge2R .
 \end{cases}
\end{equation*}
Consequently, for $|E|=\omega$,
\[
 G_B(r)-G(r)\le\frac{3r}{16\pi}\big(P(E)-4\pi\big)\qquad (0\le r\le2).
\]
\end{lemma}
\begin{proof}
The assertion is immediate for $r=0$. For $r\ge2R$, use
$h(A,r)\le |A|\le|B_R|$ by isoperimetry. In the remaining case,
dilate by $1/r$ to reduce to $r=1$ and $P(A)\ge\pi$. We must
prove $h(A,1)-P(A)/4\le-\pi/12$.

\emph{Existence of a maximizer.}
If the bound fails, continuity allows us to average over $t$
just below $1$. Choose $\zeta\in C_c^\infty(0,1)$ with
$\zeta\ge0$ and $\int_0^1\zeta(t)\,dt=1$ so that
\[
 L(A)=\int_0^1 h(A,t)\zeta(t)\,dt-\frac{P(A)}4,
 \qquad m=\sup_{P(A)\ge\pi}L(A)>-\frac\pi{12}.
\]
All sets here have finite volume and perimeter.
The cap bound \eqref{cap:common} gives
$L(A)\le-\tfrac14 P(A)\int_0^1(1-t)\zeta(t)\,dt$.
If $P(A)\le\pi$, isoperimetry also gives
$L(A)\le |A|-P(A)/4\le-P(A)/12$.

A maximizing sequence $A_j$ has bounded perimeter and bounded
volume, with $\liminf_j |A_j|\ge m+\pi/4>\pi/6$. After translation
a subsequence converges locally in $L^1$ to a set $A$ of positive
volume. If the supremum of $|A_j\cap Q|$ over unit cubes
tended to zero, relative isoperimetry on the grid would give
$|A_j|\le CP(A_j)\sup_Q |A_j\cap Q|^{1/3}\to0$.

To prove global convergence, choose radii $R_j\to\infty$
so that $A_j\cap B_{R_j}\to A$ in $L^1$ and
$\mathcal H^2(A_j\cap\partial B_{R_j})=o(1)$.
To do this, let $k$ increase slowly enough that
$|(A_j\triangle A)\cap B_{2k}|\to0$, then use coarea on $[k,2k]$.
For the two pieces inside and outside the sphere the perimeters
sum to $P(A_j)+o(1)$. Their losses of overlap sum to at least the
original loss because the cross terms are subtracted in $h$.
Hence
\[
 m\le L(A_j\cap B_{R_j})+L(A_j\setminus B_{R_j})+o(1).
\]
If both perimeters were at most $\pi$, the right side would be
at most $-\pi/12+o(1)$. Thus one piece has perimeter above $\pi$
and contributes at most $m$. The perimeter of the other tends to
zero, and so does its volume. This must be the outer piece.
By lower semicontinuity of perimeter and continuity of $h$ in
$L^1$ we obtain $L(A)\ge m$. Since $|A|>\pi/6$, we have
$P(A)>\pi$ and $L(A)=m$.

\emph{First variation and dilation.}
For $|A\triangle F|$ small we still have $P(F)>\pi$.
The identity $2h(A,t)=(4\pi)^{-1}\int_{\mathbb S^2}
|A\triangle(A+t\theta)|\,d\theta$ and maximality give
$P(A)-P(F)\le4|A\triangle F|$.
By the density and regularity theorems for quasiminimizers
\cite{Mag}, $A$ is bounded and has $C^{1,\gamma}$ boundary.
Boundedness follows because infinitely many separated boundary
points would force infinite volume. The averaged kernel is smooth and supported away
from zero. First variation and elliptic regularity thus give a
smooth boundary with
\[
 H(x)/4=\int_0^1(1-2a(x,t))\zeta(t)\,dt
 \qquad (x\in\partial A),
\]
where $H=\operatorname{div}_{\partial A}\nu$ is positive on a sphere.

Since $h(zA,t)=z^3h(A,t/z)$, differentiating $L(zA)$ at its
maximum $z=1$ gives
\begin{align*}
 3m&=\int_0^1 t\,\partial_t h(A,t)\zeta(t)\,dt-P(A)/4\\
 &\le -\frac14\int_{\partial A}\int_0^1(1-2a(x,t))^2\zeta(t)\,dt\,dS_x
 \le-\frac1{64}\int_{\partial A}H^2\,dS\le-\frac\pi4 .
\end{align*}
We used \eqref{cap:common}, $t\le1$ and
$a(1-a)-1/4=-(1-2a)^2/4$, then Cauchy--Schwarz and the Willmore
inequality. This contradicts $m>-\pi/12$.

To verify the Willmore inequality here, fix $x_0\in\partial A$ and write
$u=(x-x_0)\cdot\nu/|x-x_0|^2$. The tangential divergence of
$(x-x_0)/|x-x_0|^2$ is $2u^2$. Integrate over $\partial A$
with a small ball about $x_0$ removed. The inner conormal flux
tends to $-2\pi$. Hence
\[
 \int_{\partial A}Hu\,dS=2\int_{\partial A}u^2\,dS+2\pi,\qquad
 \int_{\partial A}(H-4u)^2\,dS=\int_{\partial A}H^2\,dS-16\pi .
\]

Finally, take $A=E$, so $R=\sqrt{P(E)/(4\pi)}\ge1$. Subtract the loss
for $B$ from the one for $B_R$ and divide by $\omega$.
The cubic terms cancel, giving the last assertion.
\end{proof}

\subsection*{Counting pairs of points}

We compare the two terms of the energy by counting the same
pairs with different weights. We work in dimension
$n$ because we will use it again in Section~\ref{sec:iso}.
For $|E|=|B|=\omega_n$, rearrangement gives $M(r)\ge0$ in
\eqref{intro:pairs}. Since
$\int_E |B_r(x)|\,dx=\int_B |B_r(x)|\,dx=\omega_n^2r^n$, we also have
\[
 M(r)=\iint_{\substack{E\times E^c\\|x-y|<r}}dx\,dy
      -\iint_{\substack{B\times B^c\\|x-y|<r}}dx\,dy\qquad(r>0).
\]
Consequently
\begin{equation}\label{order:layer}
 a\int_0^\infty M(r)\frac{dr}{r^{1+a}}
 =\begin{cases}
 \displaystyle\iint_{B\times B}\frac{dx\,dy}{|x-y|^a}
 -\iint_{E\times E}\frac{dx\,dy}{|x-y|^a},&0<a<n,\\
 P_{a-n}(E)-P_{a-n}(B),&n\le a<n+1 .
 \end{cases}
\end{equation}
To prove this, write $|x-y|^{-a}=a\int_{|x-y|}^\infty r^{-1-a}\,dr$.
Use pairs within each set for $a<n$ and pairs across its boundary
for $a>n$. At $a=n$ split the integral at $r=1$. Use cross pairs
below one and pairs within the sets above one. The boundary terms
$-M(1)$ and $M(1)$ cancel, giving exactly the difference of the
two $0$-fractional perimeters defined in the introduction.

In dimension three we combine three cases of \eqref{order:layer}
with the estimate for the loss of overlap.

\begin{lemma}\label{transfer}
Let $0<s<1$ and let $E$ be a nonspherical minimizer rescaled to
volume $\omega$. Then
\[
 P(E)>4\pi,\qquad D_1(E)<D_1(B),\qquad S_s(E)>S_s(B).
\]
Divide the pair deficit in \eqref{intro:pairs} by $\pi^2r^4$.
The resulting function satisfies
\[
 0\le w(r)=\frac{M(r)}{\pi^2r^4}\le\frac{P(E)}{4\pi}-1
 \qquad(r>0).
\]
Its moments give
\begin{align}
 Z((0,L])&=\left(\frac{P(E)}{4\pi}\right)^2-1
               +\frac12\int_0^\infty rw(r)\,dr,\label{wj}\\
 \int_0^\infty r^2 w(r)\,dr&=\frac{32}{15}
       \left(1-\frac{D_1(E)}{D_1(B)}\right),\label{Dnew}\\
 (1-s)\int_0^\infty r^{-s}w(r)\,dr
 &=\frac{8\cdot2^{1-s}}{s(9-s^2)}
       \left(\frac{S_s(E)}{S_s(B)}-1\right).\label{mom1}
\end{align}
The remaining part of the perimeter excess satisfies
\begin{equation}\label{mom2}
 D-1=2^{s-2}(1-s^2)(2+s)(5+s)
 \int_0^\infty\left(\frac{P(E)}{4\pi}-1-w(r)\right)
 \frac{dr}{r^{2+s}} .
\end{equation}
\end{lemma}
\begin{proof}
Isoperimetry gives $P(E)>4\pi$. In polar coordinates,
\[
 M(r)=4\pi\omega\int_0^r t^2\big(G_B(t)-G(t)\big)\,dt .
\]
By Lemma~\ref{staboverlap}, $G_B(t)-G(t)\le3t(P(E)-4\pi)/(16\pi)$
for $t\le2$. This holds for $t>2$ as well since $G_B(t)=0$.
Integration gives the upper bound for $w$. If $M$ vanished
identically, the support of $E$ would have diameter at most two.
The isodiametric inequality would then force $E$ to be a ball. Hence $w$ is
positive on an interval.

Insert $M(r)=\pi^2r^4w(r)$ in \eqref{order:layer} with $a=2,1,3+s$.
Using \eqref{normalM} for both $E$ and $B$ and the values
in \eqref{balls}, we get \eqref{wj}--\eqref{mom1}. Positivity
on an interval gives both strict energy inequalities.
For \eqref{mom2} subtract the value for the ball in
\eqref{Dshape} and write $r^{-5-s}=(5+s)\int_r^\infty R^{-6-s}\,dR$.
The integrand in
\[
 \int_0^R r^2\left(\frac{3r(P(E)-4\pi)}{16\pi}-G_B(r)+G(r)\right)\,dr
 =\frac{3R^4}{16}\left(\frac{P(E)}{4\pi}-1-w(R)\right)
\]
is nonnegative, so Tonelli's theorem applies.
\end{proof}

\subsection*{Perimeter bounds at the two transitions}

\begin{proof}[\smash{\raisebox{2.5ex}{\hypertarget{proof.nearone:loss}{}}}Proof of Lemma~\ref{nearone:loss}]
We prove all three estimates by comparing the integrals in
\eqref{mom1} and \eqref{mom2}. They measure complementary parts
of the perimeter excess. The fractional perimeter determines the
first integral, and stability bounds the second. We choose the
weights so that they agree at one radius.

Each assertion has the form $P(E)/(4\pi)-1<b$ for $s\ge\sigma$,
where
\[
 (b,\sigma)=
 \begin{cases}
 (3/2,(n-1)/2)&\text{in \eqref{nl:bound}},\\
 \left(0.855\left(1-\dfrac{D_1(E)}{D_1(B)}\right),9/10\right)&\text{in \eqref{loss:one}},\\
 \left(1.19-1.37\dfrac{D_1(E)}{D_1(B)},9/10\right)&\text{in \eqref{loss:two}}.
 \end{cases}
\]
Suppose the assertion fails. Then $z=4\pi b/(P(E)-4\pi)$
lies in $(0,1]$. We keep $D_1(E)$ fixed while varying the order.
By Proposition~\ref{first},
\[
 (n+1)^{-2/3}<\frac{D_1(E)}{D_1(B)}<n^{-2/3} .
\]
To compare different orders, put
\[
 u(s)=n^{s/3}+t(s)\left(n^{-2/3}-\frac{D_1(E)}{D_1(B)}\right),
 \qquad\mu(s)=\frac{5t(s)}{s(3-s)} .
\]
At the order of the given minimizer, Proposition~\ref{first}
gives $u(s)=S_s(E)/S_s(B)$. At this order the right side
of \eqref{mom1} equals
$\xi(s)=8\cdot2^{1-s}(u(s)-1)/(s(9-s^2))$.
At $s=0$ use the limits given by \eqref{tr:ratio}.

We need two elementary bounds,
\begin{equation}\label{loss:coarse}
 \begin{aligned}
 \left(\frac{D_1(E)}{D_1(B)}+\frac35\right)b
    &>1-\frac{D_1(E)}{D_1(B)},\\
 \xi(1)+\frac25\left(1-\frac{D_1(E)}{D_1(B)}\right)(1-\sigma)^2
    &<\begin{cases}
  b/3&\sigma=0,1/2,\\
  6b/7&\sigma=9/10.
 \end{cases}
 \end{aligned}
\end{equation}
As a function of the Coulomb energy, the first difference is
concave and the second is affine since $\xi(1)=u(1)-1$.
It suffices to check the endpoints of $[0.629,1]$ for $D_1(E)/D_1(B)$
when $n=1$, and of $[0.48,0.63]$ when $n=2$. Use
$1.2599<2^{1/3}<1.26$ and $1.4422<3^{1/3}<1.4423$.
Equality at $D_1(E)=D_1(B)$ is excluded by Lemma~\ref{transfer}.

\smallskip
\noindent\emph{An upper bound from stability.}
The integral against $dZ$ in \eqref{normalstability} is bounded
below by $-K_s Z((0,L])$, where
\begin{equation}\label{rad:opt}
 K_s=\max_{r>0}\left(\frac{3\mu}r-\frac{2^{1+s}(1-s)}{r^{3+s}}\right).
\end{equation}
Differentiation gives a unique maximizing radius with
$r^{2+s}=(3+s)2^{1+s}(1-s)/(3\mu)$.
At this radius $K_s=3(2+s)\mu/((3+s)r)$.
Apply \eqref{field} and insert \eqref{wj} in
\eqref{normalstability}. After collecting terms we get
\begin{equation}\label{loss:upper}
\begin{aligned}
D-1-\frac{K_s}2\int_0^\infty rw(r)\,dr
&\le\left(\frac{P(E)}{4\pi}\right)^2
\left[K_s+u(s)+2(1+s)\mu\frac{D_1(E)}{D_1(B)}\right]\\
&\quad-K_s-1-2(1+s)\mu.
\end{aligned}
\end{equation}

Choose $a(\sigma)=7/40$ for $n=1$ and $a(\sigma)=1/8$ for $n=2$. Put
\[
 a=a(s)=a(\sigma)\left(\frac{1-s}{1-\sigma}\right)^{3/4},\qquad
 U=U(s)=\frac{a^2}{2^{s-2}(1-s^2)(2+s)(5+s)} .
\]
Multiply \eqref{loss:upper} by $z^2U$. Since $zP(E)/(4\pi)=b+z$,
the right side becomes
\[
 U\left[b(b+2z)K_s+(b+z)^2\left(u(s)+2(1+s)\mu\frac{D_1(E)}{D_1(B)}\right)
          -z^2(1+2(1+s)\mu)\right].
\]
The expression increases with $z$. To see this, use $u(s)\ge1$
and $z\le1$ to bound the derivative of the bracket from below by
\[
 2bK_s+4(1+s)\mu\left((1+b)\frac{D_1(E)}{D_1(B)}-1\right).
\]
For $b=3/2$ use $D_1(E)/D_1(B)>0.48$. Otherwise $s\ge9/10$ and testing
at $r=1$ gives $K_s\ge3\mu-2/5>5\mu/2$.
Now apply \eqref{loss:coarse}.

\smallskip
\noindent\emph{Combining the moments.}
The scaled weight in \eqref{mom2} is $(az/r)^2r^{-s}$.
It agrees with the weight $r^{-s}$ in \eqref{mom1} at $r=az$.
Use the smaller weight on both terms and keep the excess for $w$.
For every $r>0$ this gives
\[
 \frac{a^2z^2}{r^2}\left(\frac bz-w(r)\right)+w(r)
 \ge \frac bz\min\{1,a^2z^2/r^2\}+(1-a^2z^2/r^2)_+w(r) .
\]
We integrate over $(0,\infty)$ against $r^{-s}\,dr$. The first
term on the right gives $2ba^{1-s}z^{-s}/(1-s^2)\ge 2ba^{1-s}/(1-s^2)$. We bound the right side of the scaled
\eqref{loss:upper} by its value at $z=1$. In the integral use
$-z^2\ge-1$. We obtain
\[
 F(s)+\int_0^\infty
 \left[(1-a^2z^2/r^2)_+r^{-s}-\tfrac12UK_s r\right]w(r)\,dr\le0 ,
\]
where
\[
 \begin{aligned}
 F(s)&=\frac{2ba^{1-s}/(1+s)-\xi(s)}{1-s}
 -U\left[b(2+b)K_s+(1+b)^2u(s)-1\right]\\
 &\quad-2(1+s)U\mu\left((1+b)^2\frac{D_1(E)}{D_1(B)}-1\right).
 \end{aligned}
\]

\smallskip
\noindent\emph{Reducing to the left endpoint.}
We claim that the last inequality remains true with $s$ replaced
by $\sigma$, keeping $w$, $b$ and $z$ fixed. First consider
the terms multiplied by $U$.
By \eqref{tr:ratio}, $\mu>1$ and
$(\log\mu)'\le1/(3-s)+(\log3)/3<9/10$. The maximizing
radius in \eqref{rad:opt} is therefore less than $2$.
When we differentiate the maximum, the term containing the
derivative of the radius vanishes. Thus at that radius
\[
 (\log K_s)'=\frac{3+s}{2+s}(\log\mu)'
 +\frac{1}{2+s}\left(\frac1{1-s}-\log\frac2r\right)
 <\frac{27}{20}+\frac1{2(1-s)} .
\]
Both $UK_s$ and $(1+s)U\mu$ decrease because
$-(\log U)'\ge1+\log2+1/(2(1-s))$.

As $\sqrt{D_1(E)/D_1(B)}>3/5$, \eqref{loss:coarse} gives
$b>\sqrt{D_1(B)/D_1(E)}-1$. Thus $(1+b)^2D_1(E)>D_1(B)$ and
$u(s)-(1+b)^{-2}>1-D_1(E)/D_1(B)$.
Now $u$ interpolates $n^{s/3}$ and $(n+1)^{s/3}$ with fixed
weights. For $m=1,2,3$, use $\log x\le x-1$ to get
\[
 (m^{s/3})'\le3^{1/3}(m^{1/3}-1)\le3^{1/3}(1-m^{-2/3}).
\]
It follows that $u'(s)\le3^{1/3}(1-D_1(E)/D_1(B))$, so $U((1+b)^2u(s)-1)$
decreases as well.

For the first fraction in $F$, use the tangent to $2a^{1-s}/(1+s)$
at $\sigma$ and the chord of $\xi$ from $\sigma$ to $1$.
Both functions are log-convex. For the first this follows from
convexity of $(1-s)\log(1-s)$ and $-\log(1+s)$.
For the second, interpolate between the two identities
\[
 \frac{m^{s/3}-1}{s}=\int_0^{(\log m)/3}e^{sv}\,dv,
 \qquad m=n,n+1.
\]
Apply H\"older's inequality and note that $2^{-s}/(9-s^2)$
is log-convex.
Subtracting the two bounds gives
\[
 F(s)-F(\sigma)\ge\frac{s-\sigma}{(1-s)(1-\sigma)}
 \left\{\frac{2ba(\sigma)^{1-\sigma}}{1+\sigma}
 \left[1+(1-\sigma)\left(\log(1/a(\sigma))-\frac34-\frac1{1+\sigma}\right)\right]
 -\xi(1)\right\}.
\]
The first term in braces exceeds $b/3$ for $\sigma=0,1/2$
and $6b/7$ for $\sigma=9/10$, using $\log(40/7)>1.71$
and $8^{-1/10}>4/5$. Here $\log(40/7)=2\log 2+\log(10/7)$
and $\log(10/7)\ge 6/17$ by the midpoint bound for $1/x$.
Thus \eqref{loss:coarse} gives
$F(s)-F(\sigma)\ge2(1-D_1(E)/D_1(B))(s-\sigma)/5$.

This lower bound controls the change in the integral. Since
$a\le a(\sigma)$, it suffices to consider $r^{-\sigma}>r^{-s}$,
which can occur only for $r>1$. In this range
\[
 r^{-\sigma}-r^{-s}\le(s-\sigma)r^{-\sigma}\log r
 \le\frac{(s-\sigma)r^2}{(2+\sigma)e}.
\]
Use \eqref{Dnew} and $32/(15(2+\sigma)e)<2/5$. We obtain
\begin{equation}\label{loss:lower}
 F(\sigma)+\int_0^\infty
 \left[(1-a(\sigma)^2z^2/r^2)_+r^{-\sigma}
         -\tfrac12U(\sigma)K_\sigma r\right]w(r)\,dr\le0 .
\end{equation}

\smallskip
\noindent\emph{Using the second moment.}
At large distances the negative linear term in \eqref{loss:lower}
dominates the weight. To control it we subtract $kr^2$ from the weight, then
add back the known integral $32k(1-D_1(E)/D_1(B))/15$ from \eqref{Dnew}.
To estimate the remainder we use
\begin{equation}\label{loss:derivative}
 (r^4w(r))'=\tfrac{16}3r^2(G_B(r)-G(r))
 \le\tfrac{16}3r^2 G_B(r) .
\end{equation}
Thus $r^4w$ is nonincreasing beyond $2$. We integrate by
parts starting at $h=1$ for \eqref{nl:bound}, $h=2$ for
\eqref{loss:one} and $h=4/5$ for \eqref{loss:two}. Choose $k$
so that the primitive
\[
 J(r)=\frac k r+\frac{U(\sigma)K_\sigma}{4r^2}
 -\frac{r^{-3-\sigma}}{3+\sigma}+\frac{a(\sigma)^2r^{-5-\sigma}}{5+\sigma}
\]
vanishes at $h$. Thus
\[
 kh^{2+\sigma}=\frac1{3+\sigma}-\frac{a(\sigma)^2}{(5+\sigma)h^2}
                -\frac{U(\sigma)K_\sigma h^{1+\sigma}}4 .
\]

We first check $U(\sigma)K_\sigma<1/5$.
By \eqref{tr:ratio} and the arithmetic--geometric mean inequality,
$\mu(\sigma)\le5t(1)/(3-\sigma)\le5\sqrt{n(n+1)}/(2(3-\sigma))<n+1$.
For $\sigma=0,1/2,9/10$ we have
$2^{3+2\sigma}(3+\sigma)(1-\sigma)>3(n+1)$.
Thus the maximizing radius in \eqref{rad:opt} exceeds $1/2$, and
\[
 U(\sigma)K_\sigma<
 \frac{48a(\sigma)^2(n+1)}{(3+\sigma)2^{1+\sigma}(1-\sigma)(1+\sigma)(5+\sigma)}
 <\frac15 .
\]
Since $4/5\le h\le2$ and $a(\sigma)\le7/40$, this gives $0<k<2/3$.

After subtracting $kr^2$ from the weight in \eqref{loss:lower}
and multiplying by $r^\sigma$, we obtain, for $r\ge z/5$,
\[
 1-\frac{a(\sigma)^2z^2}{r^2}-\tfrac12U(\sigma)K_\sigma r^{1+\sigma}
 -kr^{2+\sigma}.
\]
It decreases with $z$. At $z=1$ it equals $r^{4+\sigma}J'(r)$
for $r\ge1/5$. This function is strictly concave, positive at
$1/5$ and tends to $-\infty$. Its last zero lies beyond $h$,
since $J(h)=J(\infty)=0$. Thus $J'\ge0$ on $[1/5,h]$ and
$J\ge0$ on $[h,\infty)$. For $z/5\le r\le1/5$, the displayed
expression is at least its value at $z=1$, $r=1/5$.
On $(0,z/5)$ the loss is at most
\[
 \frac bz\int_0^{z/5}(r/10+2r^2/3)\,dr
 \le b\left(\frac1{500}+\frac{2}{1125}\right)<\frac b{250},
\]
since $z\le1$.

Integrating $J'r^4w$ on $[h,\infty)$ by parts and using
\eqref{loss:derivative}, we conclude from \eqref{loss:lower} that
\begin{equation}\label{loss:polynomial}
 F(\sigma)-b/250+\frac{32k}{15}\left(1-\frac{D_1(E)}{D_1(B)}\right)
       -\frac{16}3\int_h^2J(r)r^2G_B(r)\,dr\le0 .
\end{equation}
To evaluate the integral, insert $G_B=1-3r/4+r^3/16$ and use
$\int_h^2r^m\,dr=(2^{m+1}-h^{m+1})/(m+1)$, with $\log(2/h)$
for $m=-1$.

\smallskip
\noindent\emph{One polynomial test for all four cases.}
The left side of \eqref{loss:polynomial} has degree at most three
in $D_1(E)/D_1(B)$, since $b$, $u(\sigma)$ and $\xi(\sigma)$
are affine in this ratio. Write
\[
 \frac{D_1(E)}{D_1(B)}
 =\begin{cases}
 (0.629+x)/(1+x)&n=1,\\
 (0.48+0.63x)/(1+x)&n=2,
 \end{cases}
 \qquad x\ge0 .
\]
Multiply the left side of \eqref{loss:polynomial} by $(1+x)^3$.
In all four cases every coefficient exceeds $1/1500$, with
one exception. For $n=1$ and $\sigma=9/10$ the cubic coefficient
is zero, since $b=0$, $u(\sigma)=1$ and $h=2$ at $D_1(E)=D_1(B)$.

To check these bounds, multiply each affine factor by $1+x$.
Its constant and linear coefficients are its values at the left
and right endpoints, respectively. Supply a factor $1+x$ for
each missing degree and multiply out. At $\sigma=0$ use
\[
 \xi(0)=\frac{16\log2}{27(1-2^{-2/3})}
          \left(1-\frac{D_1(E)}{D_1(B)}\right).
\]
Only rational powers and $\log2$ enter these comparisons.
Enclose each root between consecutive multiples of $10^{-12}$
by raising both endpoints to its integer degree, and use
$0.693147180559<\log2<0.693147180560$ from
the \hyperref[app:arithmetic]{appendix}. Thus the polynomial is positive
for every $x\ge0$, contradicting \eqref{loss:polynomial}.
\end{proof}

\section{Diameter bounds from planar cuts}\label{sec:diam}

A small perimeter alone does not exclude a long, thin end.
For a minimizer, the cost of a planar cut gives a lower bound
on the average area of nearby sections. We use this bound to
control the diameter in terms of the perimeter.

Let $s$ and $E$ be as in Proposition~\ref{first}, with $|E|=\omega$.
Let $n=1$ or $2$ denote the transition in \eqref{transitions}.
We use the diameter of the closed support of $E$,
\[
 L=\max\{|x-y|: x,y\in\operatorname{supp}(\mathbf1_E\,dx)\}.
\]

\begin{lemma}[\hyperlink{proof.trlow}{\textcolor{black}{The order at the second transition}}]\label{trlow}
If $n=2$, then $s>0.615$.
\end{lemma}

\begin{lemma}[\hyperlink{proof.nearone:diameter}{\textcolor{black}{Diameter bounds}}]\label{nearone:diameter}
For each pair $(P_*,L_0)$ below, the bound $P(E)/(4\pi)\le P_*$
implies $L<L_0$.

\smallskip
\noindent\textup{(i)} For $n=1$ and $0<s<1$ take
\[
 (P_*,L_0)=(1.65,11),\quad(1.467,8.5),\quad(1.36,7),\quad
 (1.28,6.28),\quad(1.21,5.65).
\]
For $0.9\le s<1$ we can also take $(P_*,L_0)=(1.317,6.28)$.

\smallskip
\noindent\textup{(ii)} For $n=2$ take
\[
 (P_*,L_0)=(1.606,9)\quad (0.615\le s\le0.9),\qquad
 (1.5315,8.5)\quad (0.615\le s<1).
\]
\end{lemma}

Both proofs use the cost of separating two pieces of the drop.
For Lemma~\ref{trlow} we average this cost over all directions.
For Lemma~\ref{nearone:diameter} we keep one direction fixed.

\subsection*{The cost of separating two pieces}

For $n=1$ or $2$ let $t=t(s)$ be the value in \eqref{transitions}.
For a volume fraction $0\le u\le1$ put
\[
 f_s(u)=\min_{1\le k\le n}
 \{k^{s/3}u^{1-s/3}+tk^{-2/3}u^{5/3}\},\qquad
 \Phi_s(u)=f_s(u)+f_s(1-u)-f_s(1).
\]
For the order $s$ in Proposition~\ref{first}, $f_s(u)$ is the
infimum at volume fraction $u$ in the units of \eqref{normalized}.
Indeed, the rescaled parameter satisfies $tu^{(2+s)/3}\le t$.
The ordering of the crossings in Section~\ref{sec:two} then shows
that we need at most $n$ balls in \eqref{three:lines}. Thus $\Phi_s$ is the least cost of a cut
with the given volumes. Lemma~\ref{scalar} applied to the two
groups of balls gives $\Phi_s\ge0$ for all $0<s<1$.

\begin{lemma}\label{mono}
At either transition $\Phi_s(u)/t(s)$ is nondecreasing in
$0<s<1$ for every $0\le u\le1$. At the second transition,
the minimum defining $f_s(u)$ occurs at $k=1$ for $u\le1/2$
and at $k=2$ for $u\ge2/3$.
\end{lemma}
\begin{proof}
For $u>0$ the energy per unit volume of $k$ equal balls is
\[
 (k/u)^{s/3}+t\,(k/u)^{-2/3}.
\]
Differentiation shows that this function of $k/u$ first decreases
and then increases. At the second transition its values at $2$ and
$3$ agree. The function is smaller between these points and
larger outside this interval. If $u\le1/2$, then $1/u\ge2$ and $2/u\ge4$.
Either $1/u$ lies in $[2,3]$ or both arguments lie on the
increasing branch. In either case one ball has lower energy.
If $u\ge2/3$, then $1/u<2$ and $2/u\in[2,3]$, so two balls have lower energy.

To compare different orders, we assume $0<u\le1/2$ by
symmetry. At the endpoints $0,1$ the cost vanishes. We take one
ball for the smaller piece and $k$ equal balls for the larger
piece, where $1\le k\le n$. Put $x=s/3$,
\[
 \ell=\log(1+1/n),\qquad
 H(x)=u(nu)^{-x}+(1-u)\left(\frac{n(1-u)}{k}\right)^{-x}.
\]
By \eqref{transitions}, the excess divided by $t$ is
\[
 u^{5/3}+k^{-2/3}(1-u)^{5/3}-n^{-2/3}
 +\big(n^{-2/3}-(n+1)^{-2/3}\big)
       \frac{H(x)-1}{e^{\ell x}-1}.
\]
We prove monotonicity for each $1\le k\le n$. Taking the minimum
over $k$ then preserves monotonicity.

For $k=n$ we have $H(x)=u(nu)^{-x}+(1-u)^{1-x}$. Since $H(0)=1$,
our quotient is a secant slope of $H$ as a function of $e^{\ell x}$.
Convexity in this variable suffices. Equivalently, we show that
$e^{-\ell x}H'(x)$ is nondecreasing. Since $nu\le1$, this last
function is a sum of exponentials with nonnegative coefficients
and hence is convex. It remains to check that its derivative at
zero is nonnegative, namely $H''(0)-\ell H'(0)\ge0$.

The left side vanishes at $u=0$ by continuity, and at $u=1/(n+1)$
since then $H(x)=e^{\ell x}$. Its derivative in $u$ is
\[
 \log\left(\frac{nu}{1-u}\right)
 \left(2+\log\big((n+1)u(1-u)\big)\right).
\]
The second factor increases from $-\infty$ to $2-\ell>0$
on $(0,1/(n+1)]$ and stays positive up to $1/2$.
The first factor changes sign at $1/(n+1)$.
Thus $H''(0)-\ell H'(0)$ first increases, then decreases to
zero and is nondecreasing thereafter.

The only remaining case is $n=2$ and $k=1$. Here $H$ is convex and
$H(0)=H(1)=1$, so $H(x)\le1$. By convexity the two slopes
$(H(x)-1)/x$ and $(e^{\ell x}-1)/x$ are nondecreasing.
The first is nonpositive and the second is positive.
Their quotient is therefore nondecreasing.
\end{proof}

\subsection*{A restriction at the second transition}

\begin{proof}[\smash{\raisebox{2.5ex}{\hypertarget{proof.trlow}{}}}Proof of Lemma~\ref{trlow}]
Suppose $n=2$ and $s\le0.615$. Here
$t(s)=(3^{s/3}-2^{s/3})/(2^{-2/3}-3^{-2/3})$. By Proposition~\ref{first},
\[
 3^{-2/3}<\frac{D_1(E)}{D_1(B)}<2^{-2/3}<0.63.
\]
Put $\beta=(1-s)/2\in[0.1925,1/2)$.
For a fixed $\nu\in\mathbb S^2$ and $l\in\mathbb R$ set
\[
 \Sigma_l=\{x\in E:x\cdot\nu=l\},\qquad
 m(l)=\frac{|\{x\in E:x\cdot\nu<l\}|}{\omega},\qquad
 z(l)=\frac{\omega\,\mathcal H^2(\Sigma_l)}{D_1(E)}.
\]
Here $m$ is absolutely continuous and $z=\omega^2 m'/D_1(E)$ almost
everywhere. We suppress the dependence on $\nu$.
With this normalization, $z$ and $z^2$ have the same integral
over all planes. To prove this, we use the following identity
for any nonnegative radial kernel $k$,
\[
 \frac1{4\pi}\int_{\mathbb S^2}\int_{\mathbb R}
 \iint_{\Sigma_l^2}k(|x-y|)\,d\mathcal H^2_x\,d\mathcal H^2_y\,dl\,d\nu
 =\frac12\iint_{E^2}\frac{k(|x-y|)}{|x-y|}\,dx\,dy .
\]
Fix $x$ and use polar coordinates in the plane through $x$. Averaging over $\nu$ makes the angular integral
rotation invariant. Comparing $2\pi r\,dr$ with $4\pi r^2\,dr$
gives the factor $1/(2r)$. Taking $k=1$ and integrating the
section areas over $l$, we obtain
\[
 \int_{\mathbb S^2}\int_{\mathbb R}z^2\,dl\,d\nu
 =\int_{\mathbb S^2}\int_{\mathbb R}z\,dl\,d\nu
 =\frac{4\pi\omega^2}{D_1(E)}.
\]

Next take $k(r)=r^{-1-s}$. The Riesz rearrangement inequality
bounds the integral over $\Sigma_l^2$ by its value for a disk
of the same area. By scaling, the latter is proportional to
$\mathcal H^2(\Sigma_l)^{1+\beta}$. For $B$ every nonempty
section is a disk of area $\pi(1-l^2)_+$. Dividing by the corresponding integral for $B$ and using
$D_1(E)/(\pi\omega)=4D_1(E)/(5D_1(B))<0.504$, we obtain
\[
 \frac{\iint_{E\times E}|x-y|^{-2-s}\,dx\,dy}
      {\iint_{B\times B}|x-y|^{-2-s}\,dx\,dy}
 \le \frac{0.504^\beta}{\frac32\int_0^1(1-r^2)^{1+\beta}\,dr}
 \frac{D_1(E)}{4\pi\omega^2}\int_{\mathbb S^2}\int_{\mathbb R}
 z^{1+\beta}\,dl\,d\nu .
\]

We now use the full cost of the cut. By Proposition~\ref{first}
we can take $\Phi=\Phi_s$ in \eqref{cutT}. The middle term
in that inequality is $T_s$ times the ratio we just estimated.
We substitute the bound and multiply by $4\pi\omega^2/(tD_1(E))$. Since $\Phi_s\ge0$
and $D_1(E)<0.63D_1(B)$, we obtain
\begin{equation}\label{tr:cut}
 \int_{\mathbb S^2}\int_{\mathbb R}
 \left(z+\frac{4\Phi_s(m)}{0.63t}\right)\,dl\,d\nu
 \le\frac{T_s}{t}
 \frac{0.504^\beta}{\frac32\int_0^1(1-r^2)^{1+\beta}\,dr}
 \int_{\mathbb S^2}\int_{\mathbb R}z^{1+\beta}\,dl\,d\nu .
\end{equation}
This includes sections of zero area.

We bound the two factors on the right for $s\le0.615$.
The first increases with $s$, since \eqref{tr:ratio} gives
\[
 \frac{d}{ds}\log\frac{t(s)}{s}
 \le\frac{\log3}3<\frac5{12}
 \le\frac1{2-s}+\frac1{4-s}-\frac1{3-s}
 =\frac{d}{ds}\log\frac{T_s}{s}.
\]
For the second factor we use Jensen's inequality with weight
$3(1-r^2)/2$ on $[0,1]$. Since
$\frac32\int_0^1(1-r^2)\log(1-r^2)\,dr=2\log2-5/3$,
\[
 \frac{\frac32\int_0^1(1-r^2)^{1+\beta}\,dr}{0.504^\beta}
 \ge \exp\!\left(\beta\left(\log\frac5{0.63}-\frac53\right)\right)
 >\exp(0.4047\beta).
\]
The integral follows by writing $\log(1-r^2)=\log(1-r)+\log(1+r)$.
For the last inequality use
$\log(5/0.63)=3\log2-\log(1+1/125)>3\cdot0.69314-1/125$.
The cubic Taylor polynomial gives lower bounds $1.1$ at $\beta=1/4$
and $1.081$ at $\beta=0.1925$. By \eqref{transitions},
$T_s/t(s)$ is less than $1.087$ at $s=1/2$ and $1.1215$ at
$s=0.615$, using the bounds in the \hyperref[app:arithmetic]{appendix}.
Thus the factor multiplying the last integral in \eqref{tr:cut} is
less than one for $s\le1/2$ and less than $1.1215/1.081<83/80$
throughout.

Since $z$ and $z^2$ have the same integral, the linear
correction in the tangent estimate for $z^\beta$ contributes
nothing after multiplication by the normalized section area
and integration. We estimate the remainder as follows. For $0<\beta<1$ and $z\ge0$,
\[
 z^{1+\beta}\le z+\beta z(z-1)
        -\beta(1-\beta)(3z/4-1)_+ .
\]
For $z\le1$, the tangent at one gives the bound. For $z\ge1$, Taylor's
formula gives
\begin{align*}
 \frac{z+\beta z(z-1)-z^{1+\beta}}{\beta(1-\beta)}
 &=z\int_1^z (z-t)t^{\beta-2}\,dt\\
 &\ge z(z-1-\log z)\\
 &\ge (z-1)(z-\sqrt z)
 =\frac34z-1+\left(z-1-\frac{\sqrt z}2\right)^2 .
\end{align*}
Here $\log z\le\sqrt z-1/\sqrt z$ by differentiation.
The left side is also nonnegative. This proves the bound.

Since $\int_{\mathbb S^2}\int_{\mathbb R}z(z-1)\,dl\,d\nu=0$
and $\Phi_s\ge0$, \eqref{tr:cut} excludes $s\le1/2$.
For $1/2<s\le0.615$, Lemma~\ref{mono} gives
\[
 \frac{\Phi_s(a)}{t(s)}\ge\frac{\Phi_{1/2}(a)}{t(1/2)}
 \qquad(0\le a\le1).
\]
We shall use the bounds
\begin{equation}\label{cut:chord}
 0\le\frac{\Phi_{1/2}(a)}{t(1/2)}\le\frac1{40}\quad(0\le a\le1),
 \qquad \int_0^1\frac{\Phi_{1/2}(a)}{t(1/2)}\,da>\frac{0.63}{80} .
\end{equation}
In \eqref{tr:cut} we use $\Phi_{1/2}(m)/t(1/2)$ on the left and $83/80$ on the
right, then multiply by $0.63/4$.
Since $(0.63/4)(83/80)\beta(1-\beta)>1/40$, we obtain
\[
 \begin{aligned}
 \frac34\int_{\mathbb S^2}\int_{\mathbb R}
  z\,\frac{\Phi_{1/2}(m)}{t(1/2)}\,dl\,d\nu
 &\le\int_{\mathbb S^2}\int_{\mathbb R}
 \left(\frac{\Phi_{1/2}(m)}{t(1/2)}+\frac{(3z/4-1)_+}{40}\right)\,dl\,d\nu\\
 &<\frac34\,\frac{0.63}{80}\,\frac{4\pi\omega^2}{D_1(E)}.
 \end{aligned}
\]
For each $\nu$ we substitute $a=m(l)$, using $z=\omega^2 m'/D_1(E)$.
Cancelling the common factor $3\pi\omega^2/D_1(E)$ gives $\int_0^1\frac{\Phi_{1/2}(a)}{t(1/2)}\,da<0.63/80$, contrary to \eqref{cut:chord}.

To prove \eqref{cut:chord}, set $f(a)=a^{5/6}/t(1/2)+a^{5/3}$.
The minimum of $f(a)$ and $2f(a/2)$ switches from the first
function to the second at
\[
 b=\left(\frac{2^{1/6}-1}{(1-2^{-2/3})t(1/2)}\right)^{6/5}.
\]
Direct integration gives
\begin{align*}
 \int_0^1\frac{\Phi_{1/2}(a)}{t(1/2)}\,da
 &=2\int_0^b f(a)\,da+4\int_b^1 f(a/2)\,da-2f(1/2)\\
 &=\frac{2^{1/6}}{11t(1/2)}-\frac{2^{-2/3}}4
   -\frac{15}{44}(1-2^{-2/3})b^{8/3}>0.63/80 .
\end{align*}
Indeed $2^{1/6}/t(1/2)>2.13422$, $0.62996<2^{-2/3}<0.629961$
and $b^{8/3}<0.62925^{16/5}<0.22711$.
These comparisons follow by raising positive endpoints to integer powers.

By symmetry take $0<a\le1/2$. Since
$f'''(a)=\frac5{216}a^{-13/6}(7/t(1/2)-16a^{5/6})>0$,
Taylor's formula gives
\[
 \frac{\Phi_{1/2}(a)}{t(1/2)}\le f(a)+2f((1-a)/2)-2f(1/2)
 \le G(a):=f(a)-af'(1/2)+\tfrac14a^2f''(1/2).
\]
We use the following form of Taylor's formula here and in the
appendix. If $H$ has a continuous second derivative and $d,u$
belong to its interval of definition, then
\begin{equation}\label{tangent:rule}
 \frac{H(u)-H(d)-(u-d)H'(d)}{(u-d)^2}
 =\int_0^1(1-v)H''(d+v(u-d))\,dv .
\end{equation}
At $u=d$ we take the continuous extension of the quotient.
If $H''$ increases, so does the quotient. Hence a tangent that
lies above the graph at the right endpoint lies above it on the
whole interval. Similarly, a tangent that lies below the graph at
the left endpoint lies below it throughout. We may pass to a finite
endpoint by continuity.

Here $G'''=f'''>0$. We have $G'(1/18)>0$ and
\[
 G(1/2)<0.019<G(1/18)+\tfrac49G'(1/18)<0.024 .
\]
Thus $G$ lies below this increasing tangent, whose maximum is
less than $1/40$. This proves \eqref{cut:chord}.
\end{proof}

\subsection*{The area near a cut}
Choose coordinates so that the endpoints of a diameter are
$0$ and $Le_1$.
For a plane at height $h\in\mathbb R$ set
\[
 m(h)=\frac{|\{x\in E:x_1<h\}|}{\omega},\qquad
 v(h)=\frac{\mathcal H^2(\{x\in E:x_1=h\})}{\omega}=m'(h)
 \quad\text{a.e.}
\]
We have $v=0$ off $[0,L]$, $\int_0^L v(h)\,dh=1$ and
$0<m(h)<1$ on $(0,L)$.

Separating the two pieces costs at least $\Phi_s(m(h))$.
By \eqref{balls} and \eqref{normalized},
\[
 \Phi_s(m(h))\le\frac1{\omega^2}
 \iint_{\substack{x,y\in E\\x_1<h<y_1}}
 \left(\frac{2^{s+1}s(3-s)(1-s)}{9|x-y|^{3+s}}
       -\frac{5t(s)}{3|x-y|}\right)dx\,dy .
\]
We retain part of the repulsion even for pairs at opposite ends
of the diameter. Suppose $L\ge L_0$, where $L_0$ is the proposed
upper bound. We choose a lower bound $l_0$ for $L_0$ and two
constants $R,c$ by setting
\[
 (l_0,R,c)=
 \begin{cases}
 (5.65,7/8,0.979),&n=1,\\
 (8.5,0.53,0.998),&n=2 .
 \end{cases}
\]
The radius we need satisfies
\begin{equation}\label{dir:radii}
 R_s=\left(\frac{2^{s+1}s(3-s)(1-s)}
 {15t(s)(1-R/l_0)}\right)^{1/(2+s)}\le R,\qquad
 (1-R/l_0)(R_s/l_0)^{2+s}\le1-c .
\end{equation}
We first check both bounds at the lower endpoint,
$\sigma=0$ for $n=1$ and $\sigma=0.615$ for $n=2$.
At zero we use \eqref{tr:ratio}. In both cases $R_\sigma>1/2$.
By \eqref{tr:ratio},
\[
 \frac{d}{ds}\big((2+s)\log R_s\big)
 =\log 2-\frac1{3-s}-\frac1{1-s}-\frac{d}{ds}\log\frac{t(s)}s
 \le \frac56\log 2-\frac43<-\log2 .
\]
This derivative decreases and at $\sigma$ is less than
$\log R_\sigma$. Thus the slope of the line from $(-2,0)$
to the graph of $(2+s)\log R_s$ decreases. This slope is
$\log R_s$, proving both bounds in \eqref{dir:radii}.

Divide the kernel above by $5t(s)/3$. At distance $0<r\le L$
we have
\[
 \frac{(1-R/l_0)(R_s/r)^{2+s}-1}{r}
 \le\frac{1-R/l_0}{r}\left((R_s/r)^{2+s}-1\right)_+-\frac cL .
\]
For $r\le R$, use $R/(l_0r)\ge1/L$. On $[R,L]$ the left side
has no interior maximum. We have just checked the endpoint $R$,
and the bound at $L$ follows from \eqref{dir:radii}.

To bound the positive part, enlarge one piece to the half-space
containing it. For a point at distance $l$ on the other side of
the plane, the sphere of radius $r\ge l$ centered at this point
meets the half-space in a cap of area $2\pi r^2(1-l/r)$.
Either piece can be enlarged, so
\begin{equation}\label{dir:cap}
 \Phi_s(m(h))+\frac{5ct(s)}{3L} m(h)(1-m(h))
 \le\min_{\pm}\int_0^{R_s} k(l)v(h\pm l)\,dl ,
\end{equation}
where the weight at distance $l$ from the plane is
\[
 k(l)=\frac{2^s s(3-s)(1-s)}3\int_l^{R_s}
 \left(1-\frac lr\right)\left(\frac1{r^{1+s}}-\frac{r}{R_s^{2+s}}\right)dr
 \qquad(0<l<R_s).
\]
Since $v$ is bounded and $k$ is integrable, both averages are
continuous in $h$. The bound therefore holds at every height.
Interchanging the integrals gives
\[
 \beta_s=\int_0^{R_s}k(l)\,dl
 =\frac{2^s s(3-s)(2+s)}{18}R_s^{1-s},\qquad
 \frac1{\beta_s}\int_0^{R_s}l k(l)\,dl
 =\frac{R_s(1-s)}{4(2-s)} .
\]
Use the smaller of the two section averages. Rescale the length
to $L_0$ and the areas by $L/L_0$. For $h\in\mathbb R$ and
$0\le u\le1$ put
\[
 w(h)=\frac1{\beta_s}\min_{\pm}\int_0^{R_s}k(l)v(h\pm l)\,dl,
 \qquad F(u)=\frac{\Phi_s(u)+5ct(s)u(1-u)/(3L_0)}{\beta_s}.
\]
Since $\Phi_s\ge0$ and $L\ge L_0$, \eqref{dir:cap} gives
\begin{equation}\label{nearone:convolution}
 \frac L{L_0}w(h)\ge F(m(h))\qquad(0\le h\le L).
\end{equation}

\subsection*{From section areas to perimeter}
We estimate the length along the diameter on which sections
have large area. At level $b^2$ we count a section in full if
its rescaled average area reaches $b^2$. Below this level we
count it in proportion to its rescaled average area. Two levels
suffice.

\begin{lemma}[Width and perimeter]\label{dir:area}
The largest section satisfies
\[
 \frac{4\pi}{\sqrt3\,P(E)}\le x:=\sqrt{\|v\|_\infty}
 \le\sqrt{\frac{3P(E)}{8\pi}} .
\]
Take $0<z<y\le x$. For $b=z,y$ let $H(b)$ be a lower bound
on the width at level $b^2$,
\begin{equation}\label{dir:width}
 0\le H(b)\le\frac{L_0}L\int_0^L
       \min\left\{\frac{Lw(h)}{L_0b^2},1\right\}\,dh .
\end{equation}
Take $0\le\sigma\le s$ for $n=1$ or $0.615\le\sigma\le s$ for $n=2$.
Then
\begin{equation}\label{dir:clip}
 \frac{P(E)}{\omega}\sqrt{1+a^2}\ge
 \sqrt3\left(\frac{1+xyH(y)}{x+y}
 +\frac{zy}{z+y}\big(H(z)-H(y)\big)\right)+\sqrt{C^2+4a^2x^4}.
\end{equation}
Here $a$ accounts for the distance over which we average,
and $C$ for the variation in area between consecutive levels,
\begin{align*}
 a&=\frac{\sqrt3\,R_\sigma(1-\sigma)}{8(2-\sigma)}
                   \left(\frac1z-\frac1{x+y}\right),\\
 C&=\sum_{(b,b')\in\{(0,z),(z,y),(y,x)\}}
 (b'-b)^2\left(\frac43+\left(2\pi-\frac{16}3\right)\frac{bb'}{(b+b')^2}\right).
\end{align*}
\end{lemma}
\begin{proof}
Project the vector measure
$(\sqrt{1-\nu_1^2},-\nu_1)d\mathcal H^2/\omega$ on the reduced
boundary onto the diameter line, where $\nu_1=\nu\cdot e_1$.
Integration by parts gives $Dv$ as its second component.
By the coarea formula and planar isoperimetry, the density of
the first component satisfies
\[
 \frac1{\omega}P_{\mathbb R^2}(\{(x_2,x_3):(h,x_2,x_3)\in E\})
 \ge\frac{2\sqrt{\pi\omega v(h)}}{\omega}=\sqrt{3v(h)} .
\]
Projection does not increase total variation. Thus
\[
 \big|(\sqrt{3v}\,dh,Dv)\big|(\mathbb R)\le P(E)/\omega .
\]
In particular $2x^2\le|Dv|(\mathbb R)\le P(E)/\omega$ since $v$ rises from
zero and returns to zero. Also $\sqrt3/x\le\int_{\mathbb R}\sqrt{3v}\,dh\le P(E)/\omega$,
by $v\le x^2$ and $\int_{\mathbb R}v\,dh=1$. These prove the bounds on $x$.

If the profile increases to its maximum and then decreases,
$w\le v$. In general, the excess is controlled by the total
variation beyond that required to reach the maximum and return
to zero,
\[
 \int_{\mathbb R}(w-v)_+\,dh\le \frac{R_\sigma(1-\sigma)}{4(2-\sigma)}\big(|Dv|(\mathbb R)/2-x^2\big).
\]
Take a continuity point $h_0$ of the one-dimensional $BV$
representative of $v$. For $h<h_0$, use the minus sign in $w$.
The negative variation on $[h-l,h]$ bounds $(v(h-l)-v(h))_+$.
Each point is counted for a length at most $l$. For $h>h_0$
use the plus sign and the positive variation on $[h,h+l]$.
The negative variation to the left and the positive variation
to the right sum to $|Dv|(\mathbb R)/2-v(h_0)$. Integrating
first in $h$ and then in $l$ multiplies this sum by at most
\[
 \frac{1}{\beta_s}\int_0^{R_s}l k(l)\,dl
 =\frac{R_s(1-s)}{4(2-s)}\le\frac{R_\sigma(1-\sigma)}{4(2-\sigma)}
\]
by the monotonicity proved after \eqref{dir:radii}.
The estimate follows by choosing continuity points with $v(h_0)\to x^2$.

The integrand in \eqref{dir:width}, including the prefactor,
is $\min\{w/b^2,L_0/L\}$. Since $L_0/L\le1$, we obtain
\begin{equation}\label{nearone:width}
 \int_0^L\min\{v(h)/b^2,1\}\,dh\ge H(b)-
 \frac{R_\sigma(1-\sigma)}{4b^2(2-\sigma)}
 \big(|Dv|(\mathbb R)/2-x^2\big),\quad b=z,y .
\end{equation}

Interpolate $\sqrt u$ linearly at $0,z^2,y^2,x^2$. On $[0,x^2]$
the interpolant is
\[
 A(u)=\frac{u+xy\min\{u/y^2,1\}}{x+y}
 +\frac{zy}{z+y}\big(\min\{u/z^2,1\}-\min\{u/y^2,1\}\big).
\]
Both truncations have nonnegative coefficients since $x\ge y$.
Thus \eqref{nearone:width} and $\int_{\mathbb R}v(h)\,dh=1$ give
\[
 \sqrt3\int_{\mathbb R} A(v)\,dh+a\big(|Dv|(\mathbb R)-2x^2\big)
 \ge\sqrt3\left(\frac{1+xyH(y)}{x+y}
 +\frac{zy}{z+y}\big(H(z)-H(y)\big)\right).
\]
The coefficient of the error comes from the difference $1/z-1/(x+y)$ between the first and last slopes.

Set $B(u)=\sqrt{1-A(u)^2/u}$ for $0<u\le x^2$ and $B(0)=1$.
For smooth $v$ the Cauchy--Schwarz inequality gives
\[
 \sqrt{1+a^2}\sqrt{3v+(v')^2}
 \ge \sqrt3 A(v)+\sqrt{a^2+B(v)^2}\,|v'|.
\]
Separate $a|v'|$ and apply the coarea formula to the remainder. Each level
between zero and the maximum is crossed at least twice. This gives
\begin{equation}\label{nearone:clip}
 \frac{P(E)}{\omega}\sqrt{1+a^2}\ge\sqrt3\int_{\mathbb R}A(v)\,dh+
 a\big(|Dv|(\mathbb R)-2x^2\big)+2\int_0^{x^2}\sqrt{a^2+B(u)^2}\,du .
\end{equation}
For general $v$ we apply the pointwise inequality to smooth
mollifications of $v$. Their maxima tend to $x^2$ by Lebesgue
differentiation. Their total variations converge by lower
semicontinuity, since convolution cannot increase total variation. Convolution of
$(\sqrt{3v}\,dh,Dv)$ also contracts its norm. Taking the square
root before or after mollifying $3v$ gives the same $L^1$ limit
by bounded support and dominated convergence.

We estimate the last integral by slicing the region under $B$.
On each interval $[b^2,(b')^2]$ of interpolation we have
$A(u)=(u+bb')/(b+b')$. Hence for $u>0$ and $0\le t\le1$,
\[
 B(u)>t\quad\Longleftrightarrow\quad
 (u+bb')^2<(b+b')^2(1-t^2)u .
\]
Put $\delta =(b'-b)/(b'+b)$. The interval between the two roots has
length $(b'+b)^2\sqrt{(1-t^2)(\delta ^2-t^2)}$ for $0\le t<\delta $.
For $t\ge \delta $ the slice is empty. Integrating these lengths
and setting $t=\delta r$ gives
\[
 2\int_{b^2}^{(b')^2}B(u)\,du
 =2(b'-b)^2\int_0^1\sqrt{1-r^2}\sqrt{1-\delta ^2r^2}\,dr .
\]
The factor multiplying $(b'-b)^2$ is concave in $\delta ^2$. It equals
$\pi/2$ at zero and $4/3$ at one. Its chord and
$1-\delta ^2=4bb'/(b'+b)^2$ give
\[
 2\int_{b^2}^{(b')^2}B(u)\,du
 \ge(b'-b)^2\left(\frac43+
      \left(2\pi-\frac{16}3\right)\frac{bb'}{(b'+b)^2}\right).
\]
Thus $2\int_0^{x^2}B(u)\,du\ge C$. Applying the triangle inequality
to the integral of $(B(u),a)$ bounds the last term of
\eqref{nearone:clip} below by $\sqrt{C^2+4a^2x^4}$.
Together the two estimates give \eqref{dir:clip}.
\end{proof}

\subsection*{Diameter bounds at the two transitions}

\begin{proof}[\smash{\raisebox{2.5ex}{\hypertarget{proof.nearone:diameter}{}}}Proof of Lemma~\ref{nearone:diameter}]
Suppose $P(E)/(4\pi)\le P_*$ and $L\ge L_0$. At both transitions we derive
lower bounds $H(z),H(y)$ in \eqref{dir:width} with $0<z<y<0.31$.
Since $x\ge4\pi/(\sqrt3\,P(E))>0.34$, we can use \eqref{dir:clip}.

\smallskip
\noindent\emph{First transition.}
We start with $L_0=11$ and decrease $L_0$ in the order shown.
Near each end compare the volume fraction with
\[
 \psi(h)=\kappa h^3(1-h/4)^3\quad(0\le h\le1.65),
 \qquad (\kappa,\lambda)=
 \begin{cases}
 (1/20,0)&(L_0\ge8.5),\\
 (1/12,2/17)&(L_0\le7).
 \end{cases}
\]
When $L_0\le7$ we already know $L<8.5$.
Thus $\lambda\le1/L$ throughout. For $v>0$ put
$E_s(v)=(v^s-1)/s$. For $0<u\le1/12$ we have
\begin{equation}\label{dir:G}
 \frac{\Phi_s(u)+\tfrac53ct(s)\lambda u(1-u)}{su}
 \ge E_s(u^{-1/3})+\frac13+
 \frac{t(s)}s\left(u^{2/3}-\frac53(1-c\lambda)\right).
\end{equation}
We replace $f_s(1-u)+\tfrac53ct(s)\lambda u(1-u)$ by its tangent
at zero. The tangent gives a lower bound since \eqref{tr:ratio} yields
\[
 \frac{f_s''(1-u)}s\ge\frac{10\log2}{27(1-2^{-2/3})}
             -\frac13(12/11)^{4/3}>\frac3{10}>
 \frac{20}{51}t(1)\ge \frac{10ct(s)\lambda}{3s}.
\]

By Lemma~\ref{num:diam:barrier}, the section average satisfies
the strict reverse inequality for $0<h\le1.65$,
\begin{equation}\label{dir:barrier}
 \frac{1}{s\psi(h)}\int_0^{\min(h,R_s)} k(l)\psi'(h-l)\,dl
 < E_s(\psi(h)^{-1/3})+\frac13+
 \frac{t(s)}s\left(\psi(h)^{2/3}-\frac53(1-c\lambda)\right).
\end{equation}
This strict inequality implies
\begin{equation}\label{dir:ends}
 m(h)\ge\psi(h),\qquad 1-m(L-h)\ge\psi(h)\qquad (0\le h\le1.65).
\end{equation}
Extend $\psi$ by zero to the left. Shift it a small distance
$\epsilon>0$ to the right, so $m(\epsilon)>\psi(0)$. At a first
contact $h=\epsilon+r$, $0<r\le1.65$, we would have
\[
 m(h)-m(h-l)\le\psi(r)-\psi(r-l)\qquad(l>0).
\]
Integrate against $-k'(l)\,dl\ge0$ on $(0,R_s)$. Since
$k(R_s)=0$, interchanging the integrals gives
\[
 \int_0^{R_s} k(l)m'(h-l)\,dl
 \le\int_0^{\min(r,R_s)} k(l)\psi'(r-l)\,dl .
\]
Since $m(h)=\psi(r)\in(0,1/12]$, this contradicts \eqref{dir:cap},
\eqref{dir:G} and \eqref{dir:barrier}. Let $\epsilon\downarrow0$
to obtain the first inequality. Reversing the axis gives the
second inequality in \eqref{dir:ends}.

We now use these volume bounds in \eqref{nearone:convolution}.
For $n=1$, $F$ is concave in $u(1-u)$, or equivalently in
$(1-2u)^2$. To see this, observe that the coefficient of
$(1-2u)^{2k}$ in $\Phi_s$
is
\[
 2^{s/3}\binom{1-s/3}{2k}
       +t(s)2^{-2/3}\binom{5/3}{2k}<0 \qquad(k\ge2).
\]
For $k=2$ this follows from
\[
 -\frac{\binom{1-s/3}{4}}{\binom{5/3}{4}}
 =\frac{27s}{40}(1-s^2/9)(2+s/3)>s>t(s)
\]
by \eqref{tr:ratio}. The recurrence for binomial coefficients shows that the
ratio of the magnitude of the negative term to the positive
term increases with the index.

Choose $y$ as in Lemma~\ref{num:diam:first}, so that
$F(1/2)\ge y^2$ and $F(\psi(1.65))\ge y^2$.
Within a distance $h\le1.65$ of either end, both volume fractions
are at least $\psi(h)$ by \eqref{dir:ends}. Concavity and symmetry
give $F(m(h))\ge\min\{F(\psi(h)),y^2\}$ at the left end, and the
same bound at the right end. Between the two ends $F(m(h))\ge y^2$.

Thus only the ends can reduce the width in \eqref{dir:width}.
By \eqref{nearone:convolution} and $L_0/L\le1$, it suffices to take
\begin{equation}\label{dir:sum1}
 H(b)\le L_0-2\int_0^{1.65}
 \left(1-\frac{F(\psi(h))}{b^2}\right)_+dh,\qquad b=z,y .
\end{equation}
The integrand is convex as a function of $\psi(h)(1-\psi(h))$.
Its chords therefore give upper bounds.
By Lemma~\ref{num:diam:first}, substituting the resulting widths
in \eqref{dir:clip} gives $P(E)/(4\pi)>P_*$.

\smallskip
\noindent\emph{Second transition.}
Here we integrate with respect to the volume fraction.
Take a nondecreasing $J\le F$ on $[0,1/2]$, positive on $(0,1/2]$.
For $0<m(h)\le1/2$ and $b=z,y$, \eqref{nearone:convolution} gives
\[
 \left(\frac{L_0}L-\frac{w(h)}{b^2}\right)_+
 \le w(h)\left(\frac{1}{J(m(h))}-\frac1{b^2}\right)_+ .
\]
Use the left average to bound $w$ from above. The section
$v(h-l)$ contributes only if $m(h-l)>0$, up to null sets.
Since $m(h-l)\le m(h)$, we can increase the last factor by replacing
$m(h)$ by $m(h-l)$. After translating by $l$, we integrate the kernel, which has
total mass one, and use $m'=v$. The integral of the left side
over these heights is at most
\[
 \int_{\{h\in(0,L):\,0<m(h)\le1/2\}}
 v(h)\left(\frac{1}{J(m(h))}-\frac1{b^2}\right)_+dh
 =\int_0^{1/2}\left(\frac1{J(u)}-\frac1{b^2}\right)_+du .
\]
Reflection gives the same estimate for the remaining heights.
Thus \eqref{dir:width} holds if
\begin{equation}\label{dir:sum2}
 H(b)\le L_0-2\int_0^{1/2}
 \left(\frac1{J(u)}-\frac1{b^2}\right)_+du,\qquad b=z,y .
\end{equation}
Lemma~\ref{num:diam:second} now gives $P(E)/(4\pi)>1.606$ for $L_0=9$
and $s\le0.9$, and $P(E)/(4\pi)>1.5315$ for $L_0=8.5$ and $s\ge0.9$.

For $s<0.9$ the first estimate implies the second.
When we decrease $L_0$ from $9$ to $8.5$, $F$ can only increase by
\eqref{nearone:convolution}. Keep $J$, $z$ and $y$ fixed.
Both width bounds in \eqref{dir:sum2} decrease by $1/2$, so their
difference is unchanged. The lower bound on $P(E)/(4\pi)$ in
\eqref{dir:clip} drops by
\[
 \frac{xy}{2\sqrt3(x+y)\sqrt{1+a^2}}
 \le \frac{1.516\cdot0.31}{2\sqrt3(1.516+0.31)}<0.0745,
\]
since $x\le\sqrt{3P(E)/(8\pi)}<1.516$ if $P(E)/(4\pi)\le1.5315$.
The bound for $L_0=9$ holds for every $x\ge y$, so
$P(E)/(4\pi)>1.606-0.0745=1.5315$, a contradiction.
\end{proof}

\section{A Coulomb comparison for sets of bounded diameter}\label{section:coul}

We now derive a lower bound on the perimeter. Following the second author
and Shi \cite{LS}, we subtract a constant from the Coulomb
kernel up to the diameter. This reduces the interaction of
every pair in the drop. When the pieces move far apart,
only pairs in the same piece contribute to the reduction.

Here $t$ is a free parameter. For $E\subset\mathbb R^3$ of volume $\omega$ set
\[
 L=\operatorname*{ess\,sup}_{(x,y)\in E\times E}|x-y|.
\]

\pagebreak[3]
\begin{samepage}
\begin{proposition}[\hyperlink{proof.cutoff}{\textcolor{black}{Coulomb comparison}}]\label{cutoff}
Suppose $0<cL\le1$ and either
\[
 0<c\le0.177,\quad 0<t\le0.88,\qquad\text{or}\qquad
 0<c\le2/17,\quad 0<t\le1.37 .
\]
Then
\begin{equation}\label{clcutmain}
 \frac{P(E)}{4\pi}+t\frac{D_1(E)}{D_1(B)}\ge\min_{1\le j\le3}\left\{j^{1/3}+tj^{-2/3}+
                      \frac{5tc}6(1-1/j)\right\}.
\end{equation}
In particular,
\begin{equation}\label{Jfirst}
 \frac{P(E)-4\pi}{4\pi}\ge\frac{2^{1/3}-1}
 {1-2^{-2/3}-(5/12)\min\{0.177,1/L\}}\left(1-\frac{D_1(E)}{D_1(B)}\right).
\end{equation}
For $L\le5.65$, $6.28$ and $7$, respectively, this coefficient
exceeds $0.877$, $0.855$ and $0.830$. At the second transition
we will use
\begin{equation}\label{second:opposite}
 L\le8.5\quad\Longrightarrow\quad \frac{P(E)}{4\pi}+1.37\frac{D_1(E)}{D_1(B)}>2.19 .
\end{equation}
\end{proposition}
\end{samepage}

To prove Proposition~\ref{cutoff}, we apply the following
rigidity result to each member of a generalized minimizer
for the modified kernel.
For a bounded connected $C^3$ domain $F$ of volume $\omega$, let
\[
 g(x)=\frac1\omega\int_F\frac{dy}{|x-y|}\quad(x\in\mathbb R^3).
\]
Thus $g$ is the Coulomb potential of $F$ normalized to have
total charge one. On $\partial F$ let $\nu$ denote the outward
unit normal. We use
\[
 H=\operatorname{div}_{\partial F}\nu=\kappa_1+\kappa_2,\qquad
 d\rho=\frac{dA}{4\pi},\qquad \int_{\partial F}d\rho=\frac{P(F)}{4\pi} .
\]
The principal curvatures $\kappa_1,\kappa_2$ both equal one
on the unit sphere.

\begin{lemma}[\hyperlink{proof.rigidCoul}{\textcolor{black}{Coulomb rigidity}}]\label{rigidCoul}
Let $0<v\le4.4$. Suppose that
\begin{equation}\label{webassume}
 \begin{aligned}
 H+vg&=A=\frac{P(F)}{2\pi}+v\frac{D_1(F)}{D_1(B)}
                         &&\text{on }\partial F,\\
 \frac{P(F)}{4\pi}+\frac v5\frac{D_1(F)}{D_1(B)}
 &\le 1+\frac v5 .
 \end{aligned}
\end{equation}
Then $F$ is a ball.
\end{lemma}

\subsection*{Capacity and width}

We first give the estimates on capacity and width used in the
proof of Lemma~\ref{rigidCoul}.
Fill the bounded cavities of $F$ to obtain the compact set
\[
 K=\overline F\ \cup\!
 \bigcup_{\substack{G\ \mathrm{bounded\ component}\\
                    \mathrm{of}\ \mathbb R^3\setminus\overline F}} G .
\]
Its boundary is connected. The capacitary potential $U$ solves
\[
 \Delta U=0\quad\text{in }\mathbb R^3\setminus K,\qquad
 U=1\quad\text{on }K,\qquad \lim_{|x|\to\infty}U(x)=0.
\]
The surface density and capacity are
\[
 \sigma(x)=
 \begin{cases}
 -\displaystyle\lim_{t\downarrow0}\nabla U(x+t\nu(x))\cdot\nu(x),
                    & x\in\partial K,\\
 0,&x\in\partial F\setminus\partial K ,
 \end{cases}
 \qquad C=\int_{\partial F}\sigma\,d\rho .
\]
We use
\begin{equation}\label{webCG}
 \int_{\partial F} g\sigma\,d\rho=1,\qquad
 \int_{\partial F} H\sigma\,d\rho\ge 4\int_{\partial F}\sigma^2\,d\rho-2\ge2 .
\end{equation}
Averaging the single-layer representation
$1=U(x)=\int_{\partial F}|x-y|^{-1}\sigma(y)\,d\rho(y)$ over $x\in F$
gives the identity. The two inequalities are geometric estimates
of Chodosh and Gianocca
\cite[Lemmas~2.1, 2.3 and proof of Proposition~2.4]{CG}.
Neither inequality requires the stationarity equation.

The next estimate controls both the perimeter and the diameter.
For $v>0$, Cauchy--Schwarz and \eqref{webCG} give
\begin{equation}\label{JB}
 \left(\int_{\partial F} (H+vg)_+^2\,d\rho\right)^{1/2}
 \ge\frac{\int_{\partial F}(H+vg)\sigma\,d\rho}{(\int_{\partial F}\sigma^2\,d\rho)^{1/2}}
 \ge\min_{z\ge1}\left(4z+\frac{v-2}{z}\right)
 =\begin{cases}v+2,&v\le6,\\4\sqrt{v-2},&v>6.\end{cases}
\end{equation}
For the second inequality use $z=(\int_{\partial F}\sigma^2\,d\rho)^{1/2}\ge1$
before minimizing. In particular, if $H+vg\le A$ on $\partial F$,
then $AC\ge v+2$ and the left side is at most $A\sqrt{P(F)/(4\pi)}$.

The support function and half the mean width are
\[
 h(\nu)=\sup_{x\in F}x\cdot\nu\quad(\nu\in\mathbb S^2),\qquad
 w=\frac1{8\pi}\int_{\mathbb S^2}\big(h(\nu)+h(-\nu)\big)\,d\nu
   =\frac1{4\pi}\int_{\mathbb S^2}h(\nu)\,d\nu .
\]
We use
\begin{equation}\label{webTop}
 \tfrac12\operatorname{diam}F\le 2w\le\int_{\partial F} H_+\,d\rho .
\end{equation}
For the first inequality, project a diameter onto a line.
The projected length is at most the width in that direction,
and its average is half the diameter by \eqref{sphere:line}. The second inequality follows
from Topping's inequality \cite[Theorem~1.4]{Top} on $\partial K$.

\subsection*{Rigidity for a connected drop}

\begin{proof}[\smash{\raisebox{2.5ex}{\hypertarget{proof.rigidCoul}{}}}Proof of Lemma~\ref{rigidCoul}]
By isoperimetry it suffices to rule out $P(F)>4\pi$.
Assume this inequality holds. We first use capacity to show
that the perimeter is close to $4\pi$. To bound the mean width,
we test the potential against a function of the distance to the
boundary. Adding a multiple of $-|x|^2/2$ to the test function
introduces the second moment.

\smallskip
\noindent\emph{The boundary density.}
Equations \eqref{webassume} and \eqref{JB} give
\[
 \left(v+2-3\frac{P(F)-4\pi}{4\pi}\right)
 \sqrt{\frac{P(F)}{4\pi}}\ge A\sqrt{\frac{P(F)}{4\pi}}\ge v+2 .
\]
Subtract $v+2$ and divide by $\sqrt{P(F)/(4\pi)}-1$. We obtain
\[
 3\sqrt{\frac{P(F)}{4\pi}}\left(1+\sqrt{\frac{P(F)}{4\pi}}\right)
 \le v+2 .
\]
Thus $4<v\le4.4$ and $1<P(F)/(4\pi)<1.09$.

The potential of the unit ball equals one on the unit sphere.
For $F$ put $e=v+2-A$.
The preceding bounds and \eqref{webCG} give
\begin{align*}
 2-H&=v(g-1)+e,\qquad
 \int_{\partial F}\sigma(g-1)\,d\rho=1-C,\\
 3\frac{P(F)-4\pi}{4\pi}&\le e\le
 (v+2)\left(1-\sqrt{\frac{4\pi}{P(F)}}\right)
 \le3.2\frac{P(F)-4\pi}{4\pi}.
\end{align*}
Rearrangement gives $0\le g\le3/2$, hence $H\ge-0.2-e$.
Also $AC\ge v+2$, so $C-1\ge e/A\ge(15/32)(P(F)/(4\pi)-1)$.

In the square $(\sigma-a)^2$ we choose
$a=1-\tfrac38(P(F)/(4\pi)-1)$ so that $A-8a\le v-6$.
Expanding and applying \eqref{webCG} gives
\begin{align}
 4\int_{\partial F}(\sigma-a)^2\,d\rho
 &\le (A-8a)C-v+2+4a^2\frac{P(F)}{4\pi}\notag\\
 &\le\frac{P(F)-4\pi}{4\pi}
 -2.38\left(\frac{P(F)-4\pi}{4\pi}\right)^2-1.6(C-1).
 \label{cltrade}
\end{align}
The last inequality uses $3-9P(F)/(64\pi)>2.38$ and $6-v\ge1.6$.

\smallskip
\noindent\emph{An upper bound from the exterior.}
The equation $-\Delta g=3\mathbf1_F$ gives
\[
 \frac{1}{4\pi}\int_{\mathbb R^3}|\nabla g|^2\,dx
 =\frac{6D_1(F)}{5D_1(B)} .
\]
To bound the Dirichlet integral inside $F$ from above, we
first estimate it outside $K$ from below. In this region,
\[
 |\nabla g|^2=U^2|\nabla(g/U)|^2+\nabla U\cdot\nabla(g^2/U) .
\]
We discard the nonnegative first term and integrate the second
by parts. The boundary integral is $4\pi\int_{\partial F}\sigma g^2\,d\rho$,
and the volume integral vanishes since $\Delta U=0$ outside $K$. The term at infinity vanishes because
$U\sim C/|x|$ and $g\sim1/|x|$. Since $g^2=2g-1+(g-1)^2$,
\begin{equation}\label{webout}
 \frac1{4\pi}\int_F|\nabla g|^2\,dx
 \le\frac{6D_1(F)}{5D_1(B)}-1+(C-1)-\int_{\partial F}\sigma(g-1)^2\,d\rho .
\end{equation}

\smallskip
\noindent\emph{A lower bound from the interior.}
Let $r(x)=\operatorname{dist}(x,\partial F)$ for $x\in F$.
The volume constraint gives $0<r\le1$. Put $\varphi=r-r^2/2$.
On the unit ball both $\nabla\varphi$ and $\nabla g$ equal $-x$.
This suggests comparing the three fields in a single square.
For any choice of origin and $0\le t\le1$,
\begin{align*}
 0&\le\frac1{4\pi}\int_F
 |\nabla g-(1-t)\nabla\varphi+tx|^2\,dx\\
 &=\frac1{4\pi}\int_F\big(|\nabla g|^2+t^2|x|^2\big)\,dx-\frac{2tD_1(F)}{5D_1(B)}\\
 &\quad+\frac{(1-t)^2}{4\pi}\int_F\big(4(1-r)^2-3\big)\,dx .
\end{align*}
Here we used $|\nabla\varphi|^2-6\varphi=4(1-r)^2-3$ almost
everywhere. Interchanging $x,y$ in the Coulomb integral and using
the zero boundary values of $\varphi$ in integration by parts
give
\[
 \int_F x\cdot\nabla g\,dx=-\frac12\int_F g\,dx,\qquad
 \int_F\nabla g\cdot\nabla\varphi\,dx
 =-\int_F x\cdot\nabla\varphi\,dx=3\int_F\varphi\,dx .
\]

Along each inward normal, the Jacobian up to the first cut
point satisfies
\[
 0\le (1-u\kappa_1)(1-u\kappa_2)
     =(1-uH/2)^2-\tfrac14u^2(\kappa_1-\kappa_2)^2\le (1-uH/2)^2 .
\]
Extending the upper bound to
$u=1$ gives
\begin{align*}
 \frac1{4\pi}\int_F\big(4(1-r)^2-3\big)\,dx
 &\le 4\int_{\partial F}\int_0^1(1-u)^2(1-uH/2)^2\,du\,d\rho-1\\
 &=-1+\frac{3P(F)}{10\pi}-\frac15\int_{\partial F}H\,d\rho
                  +\frac1{30}\int_{\partial F}(H-2)^2\,d\rho .
\end{align*}
To use \eqref{webTop}, write $H=H_+-H_-$. Since
$H\ge-0.2-e>-2$ and $u/(2+u)^2$ increases on $[0,2]$,
\[
 H_-\le\frac{0.2+e}{(2.2+e)^2}(H-2)^2 .
\]
Consequently the total coefficient of
$\int_{\partial F}(H-2)^2\,d\rho$ in the square is at most
\[
 k=\frac{(1-t)^2}{4.4^2}
 \left(0.85+\frac98\frac{P(F)-4\pi}{4\pi}\right).
\]
To see this, observe that for $0\le x\le0.09$,
\[
 4.4^2\left(\frac1{30}+\frac{0.2+3.2x}{5(2.2+3.2x)^2}\right)
 \le0.85+\frac98 x .
\]
The left side is concave. Its value at $0.09$ is below $0.951$
and its slope there exceeds $9/8$, so the tangent gives the bound.
Apply it with $x=P(F)/(4\pi)-1$ and use $e\le3.2x$.
In particular $a-kv^2>0$.

Using $\int_{\partial F}\sigma(g-1)\,d\rho=1-C$ we obtain
\begin{align*}
 &k\int_{\partial F}(H-2)^2\,d\rho-\int_{\partial F}\sigma(g-1)^2\,d\rho\\
 &=ke\left(\frac{P(F)}{4\pi}e-\frac{2v}a(C-1)\right)\\
 &\quad-\int_{\partial F}\left[(a-kv^2)(g-1)^2+
      (\sigma-a)(g-1)\left(g-1+\frac{2kve}a\right)\right]d\rho\\
 &\le\frac1{4(a-kv^2)}\int_{\partial F}(\sigma-a)^2\,d\rho .
\end{align*}
The term outside the integral is nonpositive since $C-1\ge e/A$ and
$2v/(aA)\ge 2v/(v+2)>P(F)/(4\pi)$. For the integral, $k<0.05$, $e<0.288$
and $a>0.96$ give $0\le2kve/a<0.14$. Thus
$|g-1+2kve/a|\le1$ and we can complete the square in $|g-1|$.

We insert this estimate and \eqref{webout} into the interior test.
By \eqref{webassume}, we can replace $v(1-D_1(F)/D_1(B))$ by its
lower bound $5(P(F)/(4\pi)-1)$. The constant terms cancel, giving
\begin{equation}\label{clenergy}
 \begin{aligned}
 0\le{}&\left(1.2(1-t)^2-\frac{6-2t}{4.4}\right)
    \frac{P(F)-4\pi}{4\pi}-0.4(1-t)^2(w-1)\\
 &+t^2\left(\frac1{4\pi}\int_F|x|^2\,dx-\frac15\right)
  +C-1+\frac{\int_{\partial F}(\sigma-a)^2\,d\rho}{4(a-kv^2)} .
 \end{aligned}
\end{equation}

\smallskip
\noindent\emph{The mean width.}
At $t=0$ the sum in the second line is at most $\tfrac58(P(F)/(4\pi)-1)$.
To verify this scalar inequality, take $0<x<0.09$ and
$15x/32\le C-1\le 5x/8$. Then
\[
 (24x-0.8)(5x/8-C+1)
 \le (24-0.8/0.09)x\cdot5x/32<2.38x^2 .
\]
Rearranging gives
\[
 x-2.38x^2-1.6(C-1)\le2.4(1-10x)(5x/8-C+1).
\]
At $x=P(F)/(4\pi)-1$ the bounds on $C$ follow from the
estimate $C-1\ge e/A$ and \eqref{cltrade}. Since
$16(a-kv^2)\ge2.4(1-10x)$, \eqref{cltrade} proves the claim.
Thus
\[
 0.4(w-1)\le(1.2-6/4.4+5/8)\frac{P(F)-4\pi}{4\pi},
 \qquad w<1+1.16\frac{P(F)-4\pi}{4\pi}.
\]

\smallskip
\noindent\emph{Bounding the second moment by the mean width.}
We choose the Steiner point
$\frac3{4\pi}\int_{\mathbb S^2}h(\nu)\nu\,d\nu$ as the origin.
Then $\int_{\mathbb S^2}h(\nu)\nu\,d\nu=0$ and $h\ge0$.
For almost every $\nu$ the supporting point is
$h(\nu)\nu+\nabla_{\mathbb S^2}h(\nu)$. By integration by parts,
the average of these points is the Steiner point. It therefore
lies in the closed convex hull.

The surface area of the convex hull satisfies
\begin{align*}
 \frac{P(\operatorname{conv}F)}{4\pi}
 &=\frac1{4\pi}\int_{\mathbb S^2}
      \left(h^2-\tfrac12|\nabla_{\mathbb S^2}h|^2\right)d\nu\\
 &\le w^2-\frac1{2\pi}\int_{\mathbb S^2}(h-w)^2\,d\nu .
\end{align*}
To prove the identity, project the convex hull onto a plane.
The support function of the projection is the restriction of
$h$ to the corresponding great circle. The projected area is
$\tfrac12\int_0^{2\pi}(h^2-(h')^2)\,dt$. For a smooth strictly
convex projection with positive curvature this follows from the
plane area formula, since the radius of curvature at normal angle
$t$ is $h+h''$. For the general case, we smooth by convolution on the circle,
add a small positive constant and pass to the limit in $H^1$.
By Cauchy's projection formula the average projected area is
one quarter of the surface area. At almost every $\nu$ the average
of $(h')^2$ over tangent directions equals
$|\nabla_{\mathbb S^2}h|^2/2$. Integrating gives the identity.
For the inequality, $h-w$ is orthogonal to constants and to
the spherical harmonics of degree one. We can therefore use
the next eigenvalue $6$ of $-\Delta_{\mathbb S^2}$.

The function $x\mapsto w/(w+\operatorname{dist}(x,\operatorname{conv}F))$
equals one on $K$ and vanishes at infinity. We use it as a
test function in the Dirichlet principle for $C$. Since $\operatorname{conv}F+r B$ has support
function $h+r$, coarea and the preceding area bound give
\begin{align}
 C&\le\int_0^\infty
 \frac{w^2}{(w+r)^4}
 \left((w+r)^2-\frac1{2\pi}\int_{\mathbb S^2}(h-w)^2\,d\nu\right)dr\notag\\
 &=w-\frac1{6\pi w}\int_{\mathbb S^2}(h-w)^2\,d\nu .\label{clvar}
\end{align}
In particular $1<C\le w$.

Fix $x\in F\setminus\{0\}$ and let $t=\nu\cdot x/|x|$.
Since $h\ge |x|t_+$ and $\int_{\mathbb S^2}ht\,d\nu=0$,
\eqref{sphere:line} gives
\[
 \frac{|x|}6\le \frac1{4\pi}\int_{\mathbb S^2}ht_+\,d\nu
 =\frac w4+\frac1{8\pi}\int_{\mathbb S^2}(h-w)(|t|-1/2)\,d\nu .
\]
Since $(4\pi)^{-1}\int_{\mathbb S^2}(|t|-1/2)^2\,d\nu=1/12$,
Cauchy--Schwarz and \eqref{clvar} give
\[
 \frac hw\le\sup_{x\in F}\frac{|x|}w
 \le\frac32+\sqrt{\frac{9(w-C)}{8w}}<\frac95 ,
\]
since $w-C\le(1.16-15/32)(P(F)/(4\pi)-1)<0.063$.

On each ray in direction $\nu$, the distance of a point of $F$
from the origin is at most $h(\nu)$. For $0\le u\le9/5$,
\[
 u^5-1-5(u-1)=(u-1)^2(u^3+2u^2+3u+4)\le22(u-1)^2 .
\]
At $u=h/w$ the linear term integrates to zero. Hence polar
integration and \eqref{clvar} give
\begin{align}
 \frac1{4\pi}\int_F |x|^2\,dx-\frac15
 &\le\frac1{20\pi}\int_{\mathbb S^2}h^5\,d\nu-\frac15\notag\\
 &\le\frac{w^5-1}5+\frac{33}5w^4(w-C).\label{clmoment}
\end{align}
Multiply \eqref{clmoment} by $9$. We claim that
\[
 9\left(\frac1{4\pi}\int_F |x|^2\,dx-\frac15\right)
 \le 9(w-1)+60(w-C)+260\left(\frac{P(F)-4\pi}{4\pi}\right)^2 .
\]
Since $1<P(F)/(4\pi)\le1.09$ and $1<w<1+1.16(P(F)/(4\pi)-1)$,
convexity gives
\[
 w^4\le1+5.5\frac{P(F)-4\pi}{4\pi},\qquad
 \frac{w^5-1}{5(w-1)}\le1+3\frac{P(F)-4\pi}{4\pi}.
\]
The error in the linear bound is at most
\[
 \begin{aligned}
 &\frac{P(F)-4\pi}{4\pi}\big[27(w-1)+330(w-C)\big]\\
 &\quad\le[27\cdot1.16+330(1.16-15/32)]
   \left(\frac{P(F)-4\pi}{4\pi}\right)^2
 <260\left(\frac{P(F)-4\pi}{4\pi}\right)^2 .
 \end{aligned}
\]

\smallskip
\noindent\emph{The second test.}
Take $t=3/16$ in \eqref{clenergy} and multiply by $256$.
After we apply the moment estimate, the terms in the width
and capacity reduce to $1.4(w-1)+196(C-1)$. To cancel the
capacity term, use
$16(a-kv^2)>5$ and $256/5<196/1.6$. By \eqref{cltrade},
\[
 \frac{256}{4(a-kv^2)}\int_{\partial F}(\sigma-a)^2\,d\rho
 \le\frac{196}{1.6}\left[
 \frac{P(F)-4\pi}{4\pi}-2.38\left(\frac{P(F)-4\pi}{4\pi}\right)^2\right]
 -196(C-1).
\]
Divide by $P(F)/(4\pi)-1>0$ and use the bound on $w$. We obtain
\[
 0\le169\cdot1.2-\frac{1440}{4.4}+1.4\cdot1.16+\frac{196}{1.6}
    +\left(260-\frac{196\cdot 2.38}{1.6}\right)
      \frac{P(F)-4\pi}{4\pi}<0 .
\]
\end{proof}

\subsection*{The modified Coulomb kernel}

\begin{proof}[\smash{\raisebox{2.5ex}{\hypertarget{proof.cutoff}{}}}Proof of Proposition~\ref{cutoff}]
Choose $0<\eta<1/1000$ with $cL<1-\eta$. Continuity in $c$
will give the endpoint $cL=1$. For $r>0$ put
\[
 J_c(r)=\max\{r^{-1}-c,\,\eta/r\},\qquad
 \mathcal Q_c(F)=\frac1{2D_1(B)}\iint_{F\times F}J_c(|x-y|)\,dx\,dy .
\]
The two terms agree at $r=(1-\eta)/c$. The second term ensures
that the kernel remains strictly positive at large distances.
We minimize $P/(4\pi)+t\mathcal Q_c$ at volume $\omega$.
The kernel is positive, decreasing and locally integrable,
and tends to zero at infinity. Novaga and Pratelli \cite[Proposition~1.2]{NP}
express the infimum as the sum of the energies of a finite
family of sets with total volume $\omega$. Each member minimizes
at its own volume by the separation argument of Section~\ref{sec:two}.

\smallskip
\noindent\emph{The equation for one member.}
Dilate a member of volume $a\omega$, $0<a\le1$, to volume $\omega$.
Since $J_c(a^{1/3}r)=a^{-1/3}J_{ca^{1/3}}(r)$, the resulting set
$F$ minimizes
\[
 \frac{P(F)}{4\pi}+\frac v5\mathcal Q_\gamma(F),
 \qquad v=5ta,\quad \gamma=ca^{1/3}.
\]
Thus $0<v\le6.85$ and $0<\gamma\le0.177$.

On either branch $|\partial_R(R^6J_\gamma(Rr))|\le5R^4/r$.
Integration between $1$ and $R$ gives the dilation bound following
\eqref{quasi}. Use that estimate with $s=1$ and $t=v/5$ to get
\[
 P(F)-P(F')\le3(2+7v/5)|F\triangle F'|\le35|F\triangle F'|.
\]
For $x\in\operatorname{supp}(\mathbf1_F\,dx)$ set $m(r)=|F\cap B_r(x)|$.
Taking $F'=F\setminus B_r(x)$, we apply the isoperimetric
inequality to the part removed. Counting the cut twice gives
\[
 4\pi(m(r)/\omega)^{2/3}\le 2m'(r)+35m(r)
\]
for almost every small $r>0$. As $m(r)\le\omega r^3$, the derivative
of $m^{1/3}$ is bounded below by a positive constant independent
of $x$ for small $r$. Hence only finitely many disjoint balls of a fixed small
radius can be centered on the support, which must therefore
be bounded. Perimeter regularity in
dimension three \cite[Part~III]{Mag} now gives a $C^{1,\alpha}$
boundary for some $0<\alpha<1$.
By compactness and the local graph representation, the open
representative has finitely many components with disjoint closures.
The representative is connected, since moving distinct components
far apart would strictly lower the interaction energy while
preserving the perimeter.

The fraction of pairs beyond the cutoff is
\[
 b=\frac{|\{(x,y)\in F\times F:\ \gamma|x-y|\ge1-\eta\}|}{\omega^2}
 \in[0,1].
\]
The first variation gives, on $\partial F$,
\begin{equation}\label{JE}
 H+\frac v\omega\int_F J_\gamma(|x-y|)\,dy
 =\frac{P(F)}{2\pi}+v\mathcal Q_\gamma(F)-\frac{v\gamma(1-b)}6 .
\end{equation}
To find the constant, differentiate the energy of $RF$ at $R=1$.
The perimeter contributes $P(F)/(2\pi)$. Since
$rJ_\gamma'(r)=-J_\gamma(r)-\gamma\mathbf1_{\{\gamma r<1-\eta\}}$
almost everywhere, the derivative of $\mathcal Q_\gamma(RF)$
equals $5\mathcal Q_\gamma(F)-5\gamma(1-b)/6$. Differentiation
under the integral is justified by a bound proportional to $1/r$.

The potential in \eqref{JE} is locally $C^{1,\beta}$ for every
$0<\beta<1$. This holds for the Newtonian potential by interior
elliptic estimates. The difference kernel has a locally bounded
gradient of locally bounded variation. By the translation estimate for functions of bounded variation,
its convolution with $\mathbf1_F$ has a locally Lipschitz gradient. Elliptic regularity
for the mean curvature equation now gives a $C^3$ boundary.

\smallskip
\noindent\emph{Bounds on the parameter and the perimeter.}
Use $J_\gamma(r)\ge1/r-\gamma$ in \eqref{JE}.
Adding $3P(F)/(4\pi)$ yields five times the energy of $F$
together with the correction from the cutoff.
Comparing $F$ with one ball and two equal balls at infinity gives
\begin{equation}\label{JA}
 \max_{\partial F}(H+vg)+\frac{3P(F)}{4\pi}\le
 \min\left\{5+v+\frac{bv\gamma}6,\
             2^{-2/3}(10+v)+\frac{(5+2b)v\gamma}{12}\right\}.
\end{equation}
Since the diameter of each ball is at most two, subtracting the
constant from the kernel lowers the energy by $v\gamma/6$ for
one ball and by $v\gamma/12$ for two balls.

We claim $v\le4.4$. If $v>4.4$, the hypotheses force
$\gamma\le2/17$. Use the second bound in \eqref{JA} and
$\max_{x\ge0}(a-3x^2)x=2a^{3/2}/9$ for $a>0$ with $x=\sqrt{P(F)/(4\pi)}$. By
\eqref{JB} we would have
\[
 \begin{cases}v+2,&v\le6,\\4\sqrt{v-2},&v>6\end{cases}
 \ \le\frac29\left[0.63(10+v)
                +\frac7{102}\,v\right]^{3/2}.
\]
The difference between the left and right sides is concave on
$[4.4,6.85]$ and exceeds $0.02$ at both endpoints, a contradiction.

Use the first bound in \eqref{JA} and $\gamma/6\le0.0295$.
By \eqref{JB},
\[
 H+vg\le A=5+(1+0.0295b)v-\frac{3P(F)}{4\pi},
 \qquad v+2\le A\sqrt{\frac{P(F)}{4\pi}} .
\]
For $x\ge4/3$ the function $(5+1.0295v-3x)\sqrt{x}$ decreases.
Its value at $4/3$ is less than $v+2$ even for $v=4.4$.
It follows that $P(F)/(4\pi)<4/3$.

\smallskip
\noindent\emph{Ruling out pairs beyond the cutoff.}
For $x\in\mathbb R^3$ put
$\epsilon=|F\setminus B_{(1-\eta)/(2\gamma)}(x)|/\omega\in[0,1]$.
Every pair beyond the cutoff has at least one point outside this
ball. Thus $b\le2\epsilon$. By rearrangement inside the ball and
concavity,
\[
 g(x)\le\tfrac32(1-\epsilon)^{2/3}+\frac{2\gamma\epsilon}{1-\eta}
 \le\tfrac32-0.64\epsilon\le 1.5-0.32b .
\]

To obtain an affine upper bound for $(A-vg)_+$, take
\[
 \theta=v\left(1-\frac{1-b}{33}\left(15\frac{P(F)}{4\pi}-14\right)\right).
\]
Then $0\le\theta\le v$ and $\theta(1.5-0.32b)\le A$.
For the second inequality it suffices to take $v=4.4$, since
$A/v$ decreases with $v$. At this endpoint the left side is concave
in $b$, equals $A$ at zero and has initial slope at most
$1.5\cdot0.8-0.32\cdot3.6<0.1298=\partial_b A$.
Thus $H_+\le(A-vg)_+\le A-\theta g$.

Integrating and applying \eqref{webTop} gives
$\theta\int_{\partial F}g\,d\rho\le A P(F)/(4\pi)-2w$.
Apply \eqref{JB} with $v+\theta/3\le4v/3<6$ and use
$g^2\le(1.5-0.32b)g$. We obtain
\begin{align*}
 (v+2+\theta/3)^2
 &\le\int_{\partial F}(A+\theta g/3)^2\,d\rho\\
 &\le\frac{P(F)}{4\pi}A^2+\frac23
 \left(A+\frac{\theta}6(1.5-0.32b)\right)
 \left(\frac{P(F)}{4\pi}A-2w\right).
\end{align*}
To show $2w<2.82$ it suffices to prove
\[
 (v+2+\theta/3)^2-\frac{P(F)}{4\pi}A^2+
 \frac23\left(2.82-\frac{P(F)}{4\pi}A\right)
 \left(A+\frac{\theta}6(1.5-0.32b)\right)>0 .
\]
The left side is concave in $v$. To see this, note that
$\theta(1.5-0.32b)\ge v$ by concavity in $b$ and the endpoint
values. The coefficient of $v^2$ is thus at most
$16/9-(1+7/9)P(F)/(4\pi)\le0$. At $v=0$ use $A\le2$ and
$A P(F)/(4\pi)\le2$.

At $v=4.4$ we check the inequality for all perimeters
$4\pi(1+x)$ with $0\le x\le1/3$. Subtract the square
\[
 (45-16x)(x-0.23+0.09b)^2
\]
from the left side. To see that the remainder is concave in $b$,
expand its second derivative and use $0\le b\le1$ to bound it
above by $-0.7+0.86x+1.3x^2<0$. At $b=0$ and $b=1$,
respectively, expansion gives the lower bounds
\[
 0.026-0.015x,\qquad 0.074-0.53x+2.54x^2 .
\]
Both are positive, the second by its negative discriminant.
This proves $2w<2.82$. Hence $\operatorname{diam}F\le4w<5.64<(1-\eta)/\gamma$.
In particular $b=0$ and the potential in \eqref{JE} equals
$g-\gamma$ on the boundary. Also
$\mathcal Q_\gamma(F)=D_1(F)/D_1(B)-5\gamma/6$.
Thus \eqref{JE} and comparison with one ball reduce to
\eqref{webassume}. Lemma~\ref{rigidCoul} shows that $F$ is a ball.

\smallskip
\noindent\emph{Returning to the original set.}
A ball of volume $a\omega$ contributes
$a^{2/3}+ta^{5/3}-5tc\,a^2/6$ to the modified energy.
We can apply Lemma~\ref{scalar} with $s=1$.
To check its hypotheses, note that $5tc<2$ and $t\le1.37<3/2$,
so \eqref{cross:average} with $n=3$ gives \eqref{three:four}.
For the original set $E$, $\mathcal Q_c(E)=D_1(E)/D_1(B)-5c/6$ since
$cL<1-\eta$. Adding $5tc/6$ to the bound in the lemma gives
\eqref{clcutmain}. Continuity covers $cL=1$.

For \eqref{Jfirst} choose
\[
 c=\min\{0.177,1/L\},\qquad
 t=\frac{2^{1/3}-1}{1-2^{-2/3}-5c/12}<0.88 .
\]
The first two terms in \eqref{clcutmain} now agree. The third term is larger since
$3^{1/3}-2^{1/3}>0.88(2^{-2/3}-3^{-2/3})$.
The three stated bounds follow by substitution, using
$1.25992<2^{1/3}<1.25993$ and $3^{1/3}>1.4422$.

Finally, if $L\le8.5$, take $c=2/17$ and $t=1.37$.
Formula \eqref{clcutmain} gives
\[
 \frac{P(E)}{4\pi}+1.37\frac{D_1(E)}{D_1(B)}\ge\min_{1\le j\le3}
 \left\{j^{1/3}\left(1+\frac{1.37}{j}\right)
       +\frac{5\cdot1.37}{51}\left(1-\frac1j\right)\right\}>2.19 .
\]
The last step uses the same bounds on the two cube roots.
\end{proof}

\section{Radial estimates and proof of Theorem~\ref{main}}\label{sec:radial}

We now complete the proof of Theorem~\ref{main}.
For $0<s<1$ the ball is the unique minimizer up to translation
when $0<V\le V_*(s)$. For $V>V_*(s)$ the infimum is not attained.

It remains to exclude the two cases in Proposition~\ref{first}.
For $9/10<s<1$ we use \eqref{loss:one} and \eqref{loss:two}.
For $0<s\le9/10$ we group pairs of points by their distance
to obtain the following estimates.

As before, $B$ is the unit ball, $|E|=|B|=4\pi/3$ and
$L=\operatorname*{ess\,sup}_{(x,y)\in E\times E}|x-y|$.
We write $n=1$ for the first transition in \eqref{transitions}
and $n=2$ for the second.

\begin{lemma}[\hyperlink{proof.mid}{\textcolor{black}{Bounds at both transitions}}]\label{mid}
Let $s$ and $E$ be as in Proposition~\ref{first}.
If $0<s\le9/10$, then
\[
 \begin{aligned}
 n=1&\quad\Longrightarrow\quad \frac{P(E)}{4\pi}<1.21,\quad L<5.65,\\
 n=2&\quad\Longrightarrow\quad \frac{P(E)}{4\pi}
 +1.37\,\frac{D_1(E)}{D_1(B)}<2.19 .
 \end{aligned}
\]
\end{lemma}

At the first transition we also need to bound the perimeter
excess in terms of the loss in Coulomb energy.

\begin{lemma}[\hyperlink{proof.sl:small}{\textcolor{black}{The first transition near the ball}}]\label{sl:small}
Let $s$ and $E$ be as in Proposition~\ref{first} at the first
transition. Suppose $0<s\le9/10$, $P(E)/(4\pi)\le1.21$
and $L\le5.65$. Then
\[
 \frac{P(E)}{4\pi}-1<0.877\left(1-\frac{D_1(E)}{D_1(B)}\right).
\]
\end{lemma}

To prove Lemma~\ref{mid}, we use a diameter bound to improve
the perimeter bound. The planar cuts of Section~\ref{sec:diam}
then give a smaller diameter. For Lemma~\ref{sl:small}, we
subtract the identities for the ball before estimating the
integrals. We then compare the two upper bounds with the lower
bounds in Proposition~\ref{cutoff}.

\subsection*{Distances and boundary normals}

Let $0<s<1$ and let $E$ minimize $S_s+\lambda D_1$ at volume
$\omega$. As before,
\[
 t=\frac{\lambda D_1(B)}{S_s(B)},\qquad \mu=\frac{5t}{s(3-s)} .
\]
On $\partial^*E$ we use $d\rho=dA/(4\pi)$. For each radius $r$
we measure how much of a sphere centered on the boundary lies in
$E$. We average over the center and compare the result with the
rate of change of the mean overlap. For almost every $r>0$ put
\[
 g_0(r)=-\frac43G'(r),\qquad
 Q(r)=\frac1{2\pi}\int_{\partial^*E}\int_{\mathbb S^2}
   \mathbf1_E(x+r\theta)\,d\theta\,d\rho(x).
\]
Here $G(r)=(4\pi\omega)^{-1}\int_{\mathbb S^2}|E\cap(E+r\theta)|\,d\theta$.
The derivative of the mean overlap can have either sign.
Both $g_0$ and $Q$ vanish for $r>L$. By \eqref{cap:common},
$Q=2\int_{\partial^*E} a(x,r)\,d\rho(x)$ and
$|g_0|\le4\int_{\partial^*E} a(x,r)(1-a(x,r))\,d\rho(x)$.
Cauchy--Schwarz and polar integration give
\begin{equation}\label{mmcap}
 |g_0(r)|\le 2Q(r)-\frac{4\pi}{P(E)}Q(r)^2,\qquad
 \int_{\partial^*E} g\,d\rho=\frac32\int_0^\infty r Q(r)\,dr .
\end{equation}
Here $g(x)=\omega^{-1}\int_E|x-y|^{-1}\,dy$.
Integrating in polar coordinates with the constant kernel $1$
and using the quadratic bound in \eqref{mmcap}, we obtain
\[
 \int_0^\infty r^2Q(r)\,dr=\frac{P(E)}{6\pi},\qquad
 0\le Q\le\frac{P(E)}{2\pi},\qquad |g_0|\le\frac{P(E)}{4\pi}.
\]

Since $g_0=-4G'/3$ and $G(0)=1$, integration by parts gives
the following moment identities,
\begin{align*}
 \int_0^\infty g_0(r)\,dr
 &=\int_0^\infty r^3g_0(r)\,dr=\frac43,\\
 \int_0^\infty r g_0(r)\,dr
 &=\frac43\int_0^\infty G(r)\,dr
 =\frac{P(E)^2}{16\pi^2}-Z((0,L]),\\
 \int_0^\infty r^2g_0(r)\,dr
 &=\frac83\int_0^\infty rG(r)\,dr
 =\frac{16}{15}\frac{D_1(E)}{D_1(B)},\\
 \int_0^\infty r^{-s}g_0(r)\,dr
 &=\frac{2^{2-s}}{(1-s)(3-s)}\frac{S_s(E)}{S_s(B)} .
\end{align*}
For the first line we use $\int_0^\infty r^2G(r)\,dr=1/3$.
The next two lines follow from \eqref{normalM} and polar
integration. For the last line we integrate $r^{-s}(1-G)'$ by parts.
The boundary term at zero vanishes since $1-G(r)=O(r)$.
Finally, by \eqref{Dshape},
\[
 D=2^s(1-s^2)\int_0^\infty r^{-2-s}
 \left(\frac{P(E)}{4\pi}-g_0(r)\right)dr .
\]

The remaining term measures how far the normals are from those
of a sphere. Recall from \eqref{def:Z} that $dZ$ counts a pair
of boundary points with weight
\[
 1-N_x(y)\cdot\nu(y)=\tfrac12|N_x(y)-\nu(y)|^2,\qquad
 N_x(y)=\nu(x)-2\frac{\nu(x)\cdot(y-x)}{|y-x|^2}(y-x).
\]
The weight vanishes for a sphere. Inserting \eqref{mmcap} and
the formula for $D$ in \eqref{normalstability} gives
\begin{equation}\label{radialbound}
\begin{aligned}
 &\int_0^\infty\left[
 \frac{1-s^2}{r^2}(2/r)^s\left(\frac{P(E)}{4\pi}-g_0(r)\right)
 +3(2+s)\mu\frac{P(E)}{4\pi}rQ(r)\right]dr\\
 &\quad+\int_{(0,L]}\left[\frac{2^{1+s}(1-s)}{r^{3+s}}-\frac{3\mu}r\right]\,dZ(r)\\
 &\qquad\le 2\mu+\frac{P(E)^2}{16\pi^2}\left(
 \frac{S_s(E)}{S_s(B)}+2(1+s)\mu\frac{D_1(E)}{D_1(B)}\right).
\end{aligned}
\end{equation}

In the first comparison we bound the coefficient of $dZ$ from
below by a constant. For sets close to a ball we retain the full
dependence of this coefficient on $r$.

\subsection*{Two estimates from the same projection}

We project onto a line in the direction $\theta$ and identify
points a distance $\ell>0$ apart. We test the projections of the
boundary and volume measures against bounded measurable real
functions $f,g$ of period $\ell$. In this calculation $g$ denotes
a test function. We take the functions to be both even or both
odd and expand the square
\[
 \frac1{2\pi \ell}\int_{\mathbb S^2}\int_0^\ell\left[
   \int_{\partial^*E} f(t-x\cdot\theta)\,d\rho(x)
   -\frac1\omega\int_E g(t-x\cdot\theta)\,dx
                         \right]^2dt\,d\theta .
\]
Integration along the line gives the even functions
$f\star f$, $g\star g$ and $f\star g$, where
\[
 (f\star g)(u)=\frac2\ell\int_0^\ell f(t)g(t+u)\,dt\qquad (u\in\mathbb R).
\]
For $r=|x-y|>0$, the average of $(f\star g)((x-y)\cdot\theta)$
over $\theta$ is $r^{-1}\int_0^r(f\star g)(t)\,dt$ by
\eqref{sphere:line}. The three radial weights are
\begin{align*}
 N_\ell(r)&=\frac1r\int_0^r (f\star f)(t)\,dt,\qquad
 H_\ell(r)=3r\int_0^r (f\star g)(t)\,dt,\\
 F_\ell(r)&=\frac{3rN_\ell(r)+r(f\star f)(r)}4
             +\frac98\int_0^r(r^2-t^2)(g\star g)(t)\,dt .
\end{align*}
The nonnegativity of the square gives
\begin{equation}\label{sl:psd}
 \int_0^\infty(F_\ell g_0-H_\ell Q)\,dr+\int_{(0,L]} N_\ell(r)\,dZ(r)\ge0 .
\end{equation}
Since $rN_\ell'=f\star f-N_\ell$ is bounded, we may use
\eqref{flux:radial} by cutting off at zero and passing to the
limit. This gives the boundary term
\[
 \iint_{(\partial^*E)^2} N_\ell(r)\,d\rho(x)d\rho(y)
 =\int_{(0,L]}N_\ell(r)\,dZ(r)
 +\frac14\int_0^L\big(3rN_\ell(r)+r(f\star f)(r)\big)g_0(r)\,dr .
\]
Polar integration about a boundary point gives the mixed term
$-\int_0^\infty H_\ell Q\,dr$, since $4\pi/\omega=3$.
The volume term is
$3\int_0^\infty rG(r)\int_0^r(g\star g)(t)\,dt\,dr$.
Substitute $G(r)=\tfrac34\int_r^\infty g_0(z)\,dz$ and
interchange the integrals to obtain the rest of $F_\ell$.

\smallskip
\noindent\emph{Projection of the volume alone.}
Take $f=0$ and $g(t)=t/\ell-\lfloor t/\ell\rfloor-1/2$.
The values at the jumps do not matter. For $r\ge0$ write
\[
 v=r/\ell-\lfloor r/\ell\rfloor\in[0,1),\qquad v(1-v)\in[0,1/4].
\]
Splitting the period at $\ell(1-v)$ gives $(g\star g)(r)=1/6-v(1-v)$.
Thus $N_\ell=H_\ell=0$. Multiplying \eqref{sl:psd} by $160/\ell^2$ gives
\begin{equation}\label{parallel:sections}
 \begin{gathered}
 \int_0^\infty W_\ell(r)g_0(r)\,dr\ge0,\\
 W_\ell(r)=r\big(30v^2(1-v)^2-1\big)
 +\ell v(1-v)(1-2v)\big(1+3v(1-v)\big).
 \end{gathered}
\end{equation}
To verify the formula, observe that $W_\ell$ and $160F_\ell/\ell^2$
both vanish at zero and have the same derivative
$60rv(1-v)(1-2v)/\ell$. A further integration gives
\[
 \int_0^r W_\ell(t)\,dt=\ell^2v^2(1-v)^2\big(1+2v(1-v)\big)
 -r\ell v(1-v)(1-2v)\big(1+3v(1-v)\big).
\]
The one-sided limits agree at each multiple of $\ell$.

\smallskip
\noindent\emph{Projection with equality on the ball.}
For the unit ball the projections of $dx/\omega$ and $d\rho$
onto a line have densities $\tfrac34(1-t^2)_+$ and
$\tfrac12\mathbf1_{\{|t|<1\}}$, respectively. This follows from
the area of a disk and \eqref{sphere:line}. We use each density
to test the other measure. For the rest of the proof we use
the following normalized periodic versions of these densities,
\[
 f(t)=\frac{3\ell}{8}\sum_{j\in\mathbb Z}(1-(t+j\ell)^2)_+-\frac12,
 \qquad
 g(t)=\frac{\ell}{4}\sum_{j\in\mathbb Z}\mathbf1_{\{|t+j\ell|<1\}}-\frac12 .
\]
The square vanishes on the ball by commutativity of convolution.

To compute the three correlations at $t\in\mathbb R$, we
unfold the integral over one period and put $u=|t+j\ell|$
in each summand. We obtain
\[
 \begin{pmatrix} (f\star f)(t)\\ (f\star g)(t)\\ (g\star g)(t)\end{pmatrix}
 =\frac{\ell}{2}\sum_{\substack{j\in\mathbb Z\\ |t+j\ell|\le2}}
 \begin{pmatrix}
  3(2-u)^3(u^2+6u+4)/160\\ (2-u)^2(u+1)/8\\ (2-u)/4
 \end{pmatrix}
 -\frac12\begin{pmatrix}1\\1\\1\end{pmatrix}.
\]
For $0\le u\le2$ the two supports overlap on
$[u-1,1]$. The three polynomials are the integrals of the
products of the densities over this interval.
Thus $rN_\ell,H_\ell,F_\ell$
are piecewise polynomials with possible breakpoints at
$j\ell$ and $j\ell\pm2$ for $j\in\mathbb Z$.

Varying the radius of the ball gives the cancellation
\begin{equation}\label{sl:cancel}
 \int_0^2 r^2(F_\ell-H_\ell/r)\,dr=0 .
\end{equation}
Keep $f,g$ and the normalizations fixed. For the ball of radius
$R$ we have $Z=0$, $g_0=(R^2-r^2/4)_+$ and $Q=(R^2-Rr/2)_+$.
Divide the left side of \eqref{sl:psd} by $R^2$ and differentiate
at the minimum $R=1$. The endpoint terms vanish, so the derivative
is half the
left side of \eqref{sl:cancel}.

\subsection*{One estimate for both transitions}

\noindent\emph{Large distances.}
Let $F,T$ be continuous on $[h,L_0]$, where $0<h\le L_0$
and $L_0\ge L$. If $L_0=\infty$ take only finite radii.
Suppose that for some $c\in\mathbb R$,
\begin{equation}\label{mid:surface}
 F(r)+T(r)/2\ge\max\{c,F(t)-T(t)/2\}
 \qquad(h\le t\le r\le L_0).
\end{equation}
Then
\[
 \int_h^\infty (Fg_0+TQ)\,dr\ \ge\ c\int_h^\infty g_0(r)\,dr .
\]
To prove the inequality we take the running maximum
\[
 H(r)=\max\left\{c,\max_{h\le t\le r}\big(F(t)-T(t)/2\big)\right\}.
\]
Then $H$ is nondecreasing and $|F-H|\le T/2$. Since $|g_0|\le2Q$,
\[
 Fg_0+TQ\ge Hg_0,\qquad
 \int_r^\infty g_0(t)\,dt=\tfrac43 G(r)\ge0 .
\]
For $h<L$ integration by parts gives
\[
 \int_h^L(H-c)g_0\,dr
 =\frac43\left((H(h)-c)G(h)+\int_{(h,L]}G(r)\,dH(r)\right)\ge0 .
\]
Since both profiles vanish beyond $L$, the integral is independent
of how we extend the weights beyond $L_0$. Reversing the interval
gives the corresponding estimate for integrals from the left
endpoint with nonincreasing weights.

\smallskip
\noindent\emph{Small distances.}
Now use the full quadratic bound in \eqref{mmcap}.
For $F\in\mathbb R$ and $T\ge0$ put
\[
 Y(F,T)=\min_{0\le v\le1}\big\{Tv-F-|F|v(2-v)\big\}
 =-F-\frac{(2|F|-T)_+^2}{4|F|}
\]
with $Y(0,T)=0$. The formula follows by completing the square in
$v$. Reflection about $1$ shows that the minimum is unchanged
if we extend the interval to $[0,2]$. For each $v\in[0,1]$ the expression is concave in $(F,T)$,
nonincreasing in $F$ and nondecreasing in $T$. These properties
pass to the minimum.

\begin{lemma}\label{rad:both}
Let $L_0\in[L,\infty]$ bound the diameter. Choose a finite
splitting radius $0<h\le L_0$, a lower bound $0<\kappa\le P(E)/(4\pi)$
and $m\in\mathbb R$. For $\psi\in\operatorname{span}\{1,r^2,r^3,r^{-s}\}$ put
\[
 F(r)=\psi(r)+K_s r-\frac{1-s^2}{r^2}(2/r)^s,\qquad
 T(r)=3(2+s)\mu\kappa r+mr^2\qquad(r>0).
\]
We may also subtract $\sum_{j=1}^k y_j W_{\ell_j}(r)$ from $F(r)$,
where $k\ge1$, $y_j\ge0$, $\ell_j>0$ and $W_{\ell_j}$ is given
by \eqref{parallel:sections}. Suppose $T\ge0$ on $[0,h]$
and \eqref{mid:surface} holds with $c=0$. Then
\begin{align}
 &2^s(1-s)h^{-1-s}
 +\int_0^h\big[F(r)+\frac{1-s^2}{r^2}(2/r)^s+Y(F(r),T(r))\big]\,dr
 \notag\\
 &\quad\le\frac{P(E)}{4\pi}\left(
 \frac{S_s(E)}{S_s(B)}+K_s+2(1+s)\mu\frac{D_1(E)}{D_1(B)}\right)
 \notag\\
 &\qquad+\frac{4\pi}{P(E)}\left(2\mu+\int_0^\infty\psi(r)g_0(r)\,dr\right)
 +\frac{2m}3 .
 \label{rad:bothbound}
\end{align}
\end{lemma}
\begin{proof}[Proof of Lemma~\ref{rad:both}]
In \eqref{radialbound} replace $P(E)/(4\pi)$ by its lower bound
$\kappa$ only in the coefficient of $rQ$. By \eqref{rad:opt}
the integral against $dZ$ is at least
\[
 -K_s Z((0,L])=K_s\int_0^\infty r g_0(r)\,dr-K_s\frac{P(E)^2}{16\pi^2} .
\]
Add the integrals of $\psi g_0$ and $mr^2Q$ over $(0,\infty)$ to both sides.
Subtracting the projection terms can only decrease the left
side, by \eqref{parallel:sections}. Multiply by $4\pi/P(E)$ and
use $\int_0^\infty r^2Q(r)\,dr=P(E)/(6\pi)$. It remains to bound
\[
 \int_0^\infty\left[\frac{1-s^2}{r^2}(2/r)^s+
 \frac{4\pi}{P(E)}(Fg_0+TQ)\right]dr
\]
from below by the left side of \eqref{rad:bothbound}.

For $0<r<h$ apply \eqref{mmcap} with $v=4\pi Q(r)/P(E)\in[0,2]$.
Then
\[
 \frac{4\pi}{P(E)}(Fg_0+TQ)\ge Tv-|F|v(2-v)\ge F+Y(F,T).
\]
The terms in $r^{-2-s}$ cancel. The remaining integral converges since
$s<1$ and $0\le Y(F,T)\le T$ when $F<0$, as happens
near zero.

For $r\ge h$ we use the comparison at large distances with $c=0$.
Only the integral
$\int_h^\infty 2^s(1-s^2)r^{-2-s}\,dr=2^s(1-s)h^{-1-s}$
remains. This proves \eqref{rad:bothbound}.
\end{proof}

We can replace $K_s$ in \eqref{rad:opt} by any upper bound,
provided we use the same bound in $F$ and on the right
of \eqref{rad:bothbound}.

\subsection*{From diameter to perimeter and back}

\begin{proof}[\smash{\raisebox{2.5ex}{\hypertarget{proof.mid}{}}}Proof of Lemma~\ref{mid}]
A smaller diameter shortens the interval on which we must
verify \eqref{mid:surface}.
For $n=2$ we know $s>0.615$ by Lemma~\ref{trlow}.
Thus \eqref{nl:bound} gives $P(E)/(4\pi)<5/2$ in both cases.
At each step we use $L\le L_0$ to prove
$P(E)/(4\pi)<P_*$. Suppose instead that $P(E)/(4\pi)\ge P_*$.
We choose the weights in Lemma~\ref{num:first:mid} or
Lemma~\ref{num:second:test} and use \eqref{app:zbound} to
bound $K_s$. These choices give $T\ge0$ up to $h$ and \eqref{mid:surface} with $c=0$
beyond $h$. Yet the left side of \eqref{rad:bothbound} exceeds
the right side. This contradicts Lemma~\ref{rad:both}.

At the first transition take $h=2$ and $\kappa=P(E)/(4\pi)$.
We apply the argument successively to the pairs $(L_0,P_*)$
\[
 (\infty,1.65),\quad(11,1.467),\quad(8.5,1.36),\quad
 (7,1.28),\quad(6.28,1.21).
\]
The first step gives $P(E)/(4\pi)<1.65$ without a diameter bound.
Lemma~\ref{nearone:diameter}(i) then gives $L<11$.
Each new perimeter bound yields the diameter estimate needed for
the next step. The final estimate is $L<5.65$. Throughout,
$D_1(E)/D_1(B)>2^{-2/3}>0.62996$. For the last two steps
\eqref{Jfirst} also gives
\[
 \frac{P(E)}{4\pi}-1\ge
 \left(1-\frac{D_1(E)}{D_1(B)}\right)
 \begin{cases}
 0.830,&L_0=7,\\
 0.855,&L_0=6.28 .
 \end{cases}
\]

At the second transition $0.48<D_1(E)/D_1(B)<0.63$ by
Proposition~\ref{first}. Take $h=3/2$ and $\kappa=P_*$.
First use $(L_0,P_*)=(\infty,1.606)$.
Then $P(E)/(4\pi)<1.606$, so $L<9$ by Lemma~\ref{nearone:diameter}(ii).
Now take $L_0=9$ and $P_*=2.19-1.37\,D_1(E)/D_1(B)$.
This gives the second assertion.
\end{proof}

\subsection*{The first transition near the ball}

For Lemma~\ref{sl:small} we first prove a pointwise inequality
for the normals. We need equality on the ball since we have no
uniform positive lower bound on $P(E)-4\pi$.
For distinct $x,y\in\partial^*E$ write $r=|x-y|$, $e=(y-x)/r$,
$v_x=-\nu(x)\cdot e$ and $v_y=\nu(y)\cdot e$. For every real $v$,
\begin{equation}\label{sl:quad}
 (1-v^2)\big(1-N_x(y)\cdot\nu(y)\big)
             +2(v_x-v)(v_y-v)\ge0 .
\end{equation}
The projections of the normals onto $e^\perp$ have
scalar product $N_x(y)\cdot\nu(y)-v_xv_y$. Cauchy--Schwarz gives
\[
 \big(N_x(y)\cdot\nu(y)-v_xv_y\big)^2+(v_x+v_y)^2
 \le (1-v_x^2)(1-v_y^2)+(v_x+v_y)^2=(1+v_xv_y)^2 .
\]
The two quantities squared on the left form a vector.
Take its scalar product with $(1-v^2,2v)$, whose length is
$1+v^2$, and apply Cauchy--Schwarz again. On the unit sphere
$N_x(y)=\nu(y)$ and $v_x=v_y=r/2$, so $v=r/2$ gives equality.

To integrate \eqref{sl:quad} we need just two flux identities.
For smooth $\psi$ of compact support in $(0,\infty)$,
\begin{equation}\label{sl:radial}
 \begin{aligned}
 \iint_{(\partial^*E)^2}\psi(r)v_xv_y\,d\rho(x)d\rho(y)
     &=\tfrac14\int_0^\infty (r^2\psi)'g_0\,dr,\\
 \iint_{(\partial^*E)^2}\psi(r)(v_x+v_y)\,d\rho(x)d\rho(y)
     &=\int_0^\infty (r^2\psi)'Q\,dr .
 \end{aligned}
\end{equation}
Apply the divergence theorem in $y\in E$ to $\psi(r)v_x e$
and $2\psi(r)e$. Since $v_x$ is constant along each ray,
the divergences are $v_x(r^2\psi)'/r^2$ and $2(r^2\psi)'/r^2$.
Integrate over $x\in\partial^*E$ against $d\rho(x)$ and use
polar coordinates as in \eqref{cap:common}. Symmetry replaces
$2v_y$ by $v_x+v_y$ in the second flux. Approximation gives
the same identities for continuous piecewise $C^1$ test functions of
compact support in $(0,\infty)$.

\begin{proof}[\smash{\raisebox{2.5ex}{\hypertarget{proof.sl:small}{}}}Proof of Lemma~\ref{sl:small}]
Suppose that $P(E)/(4\pi)-1\ge0.877(1-D_1(E)/D_1(B))$.
The isoperimetric and isodiametric inequalities give $P(E)>4\pi$
and $L\ge2$. Subtract the two
profiles of the unit ball after multiplying them by $P(E)/(4\pi)$,
\[
 a(r)=g_0(r)-\frac{P(E)}{4\pi}(1-r^2/4)_+,\qquad
 b(r)=Q(r)-\frac{P(E)}{4\pi}(1-r/2)_+ .
\]
Both vanish for $r>L$. Substitute these expressions in
\eqref{mmcap}. The constant terms cancel and we obtain
\[
 a\le rb-\frac{4\pi}{P(E)}b^2\le rb\quad(0<r<2),\qquad
 (a,b)=(g_0,Q)\quad(r\ge2).
\]
Thus for radii above $2$ we can apply \eqref{mid:surface} directly.

Subtracting the moments of the ball gives
\begin{align*}
 \int_0^L a(r)\,dr=\int_0^L r^3 a(r)\,dr
 &=\frac{4\pi-P(E)}{3\pi},\\
 \int_0^L r a(r)\,dr+Z((0,L])
 &=\frac{P(E)(P(E)-4\pi)}{16\pi^2},\\
 \int_0^L r^2a(r)\,dr
 &=\frac{16}{15}\left(\frac{D_1(E)}{D_1(B)}-\frac{P(E)}{4\pi}\right),
 \qquad \int_0^L r^2 b(r)\,dr=0,\\
 \int_0^L r^{-s}a(r)\,dr
 &=\frac{2^{2-s}}{(1-s)(3-s)}
 \left(\frac{S_s(E)}{S_s(B)}-\frac{P(E)}{4\pi}\right).
\end{align*}
At this transition
\[
 \frac{S_s(E)}{S_s(B)}-1=t\left(1-\frac{D_1(E)}{D_1(B)}\right).
\]
Substituting in \eqref{radialbound} gives
\begin{align}
 0\ge{}&\left(\frac{P(E)}{4\pi}-1\right)
 \left[2\mu+(2\mu-1)\frac{P(E)}{4\pi}\right] \notag\\
 &+\left(1-\frac{D_1(E)}{D_1(B)}\right)
 \frac{P(E)^2}{16\pi^2}\big(2(1+s)\mu-t\big)\notag\\
 &+\int_0^L\left[-\frac{1-s^2}{r^2}(2/r)^s a
                 +3(2+s)\mu\frac{P(E)}{4\pi}rb\right]\,dr\notag\\
 &+\int_{(0,L]}\left[\frac{2^{1+s}(1-s)}{r^{3+s}}-\frac{3\mu}r\right]
          \,dZ(r).\label{sl:start}
\end{align}

\smallskip
\noindent\emph{Two inequalities with equality on the ball.}
Subtract \eqref{sl:psd} with weights $y_\ell\ge0$ for
$\ell\in\{4/5,8/5,11/5\}$. Equality on the ball lets us replace
$g_0,Q$ by $a,b$. Add the preceding moments and subtract their
values from the constant term. With $E_s(v)=(v^s-1)/s$ for $v>0$
and the coefficients in Lemma~\ref{num:first:small}, the weights
of $a,b$ are $f,rh$, where
\begin{align*}
 f(r)&=-\frac{1-s^2}{r^2}(2/r)^s+zr+A_2r^2+A_3r^3+eE_s(2/r)
          -\sum_{\ell\in\{4/5,8/5,11/5\}}y_\ell F_\ell(r),\\
 h(r)&=3(2+s)\mu\frac{P(E)}{4\pi}+mr+\sum_{\ell\in\{4/5,8/5,11/5\}}y_\ell H_\ell(r)/r .
\end{align*}
For example, the term with coefficient $z$ adds $zr$ to the
coefficient of $a$ and $z$ to that of $dZ$. We therefore subtract
$zP(E)(P(E)-4\pi)/(16\pi^2)$ from the constant term. The moment
with coefficient $m$ vanishes.

Next take $v=\min\{r/2,1\}$ in \eqref{sl:quad}. Multiply by
$w(r)/r^3$ with $w\ge0$ and integrate over $(\partial^*E)^2$
against $d\rho(x)d\rho(y)$. Subtract this nonnegative integral.
The coefficients of $a$ and $b$ become
\[
 F=f-\left(\frac{1+v^2}{2r}w\right)'-\frac{v^2}{r^2}w,\qquad
 T=rh+\left(\frac{2v}{r}w\right)' .
\]
We can drop the integral against $dZ$ if its coefficient is
nonnegative. After multiplication by $r^3$ this condition reads
\begin{equation}\label{sl:mass}
 2(1-s)(2/r)^s+r^2\left(zr-3\mu-
 \sum_{\ell\in\{4/5,8/5,11/5\}}y_\ell rN_\ell(r)\right)
 -\big(1+\min\{r^2/4,1\}\big)w(r)\ge0 .
\end{equation}
The identities in \eqref{sl:radial} give the terms with $v_xv_y$ and
$v_x+v_y$. For the term $2v^2$, write
$1=(1-N_x(y)\cdot\nu(y))+N_x(y)\cdot\nu(y)$ and apply
\eqref{flux:radial} to the last summand.

We take $w$ continuous and piecewise smooth on $(0,5.65]$,
constant near zero. To justify the calculation, first cut off
below $\epsilon$ and extend the tests continuously past $L$
with compact support. Subtract $P(E)/(4\pi)$ times the identities for the
ball, where \eqref{sl:quad} is an equality. The cutoff error is
bounded by a constant times
\[
 \int_\epsilon^{2\epsilon}r^{-2}|a|\,dr+
 \frac1\epsilon\int_\epsilon^{2\epsilon}|b|\,dr .
\]
To see that both terms tend to zero, recall from \eqref{Dshape}
and \eqref{mmcap} that
\[
 \int_0^1 r^{-2-s}\left(\frac{P(E)}{4\pi}-g_0(r)\right)dr<\infty,
 \qquad
 \left(\frac{P(E)}{4\pi}-Q\right)^2
 \le\frac{P(E)}{4\pi}\left(\frac{P(E)}{4\pi}-g_0\right).
\]
Use $|a|\le P(E)/(4\pi)-g_0+P(E)r^2/(16\pi)$ in the first
term and Cauchy--Schwarz in the second. The integral against
$dZ$ converges since $\int_{(0,L]}r^{-3-s}\,dZ(r)<\infty$.

\smallskip
\noindent\emph{How to choose the weight.}
For $0<r<2$ we have $T=rh+w'$. Since $a\le rb$, we get
\[
 Fa+Tb\ge (F+T/r)a\qquad\text{whenever }T\ge0 .
\]
We estimate $F+T/r$ directly by combining the two derivatives
in its definition,
\begin{equation}\label{sl:primitive}
 r^2F+rT=r^2(f+h)+\left(\frac r2(1-r^2/4)w\right)' .
\end{equation}
Choose $w$ on $[2,5.65]$ as in Lemma~\ref{num:first:small}.
To make $F+T/r$ constant on $(1/5,2)$, integrate
\eqref{sl:primitive} backwards from $2$. This gives
\begin{equation}\label{sl:weight}
 c=f(2)+h(2)-\frac{w(2)}4,\qquad
 w(r)=\frac{8}{r(4-r^2)}\int_r^2 t^2\big(f(t)+h(t)-c\big)\,dt .
\end{equation}
The choice of $c$ ensures continuity. The limit from the left
is $4(f(2)+h(2)-c)=w(2)$. Keep $w$ constant below $1/5$.
We now have
\[
 F(r)+\frac{T(r)}r=
 \begin{cases}
 f(r)+h(r)+w(1/5)\big(1/(2r^2)-3/8\big),&0<r<1/5,\\
 c,&1/5<r<2 .
 \end{cases}
\]
For $r>2$, $F=f-w'/r$ and $T=rh+2(w/r)'$. In
particular, taking right limits gives $F(2)+T(2)/2=c$. In addition
to \eqref{sl:mass} for $0<r\le5.65$, we need
\begin{equation}\label{sl:checks}
 \begin{aligned}
 &T\ge0,\quad F+T/r\ \text{nondecreasing} &&(0<r<2),\\
 &F(r)+T(r)/2\ge\max\{c,F(t)-T(t)/2\} &&(2\le t\le r\le5.65).
 \end{aligned}
\end{equation}
We take derivatives on each open interval and allow an upward
jump in $F+T/r$ at $1/5$.

\smallskip
\noindent\emph{Comparing the two deficits.}
The second line of \eqref{sl:checks} gives \eqref{mid:surface}
on $[2,5.65]$, where $(a,b)=(g_0,Q)$. For radii below $2$
we have $Fa+Tb\ge (F+T/r)a$. Combining the two bounds gives
\[
 \int_0^L(Fa+Tb)\,dr\ge c\int_0^L a(r)\,dr
 -\int_0^2(c-F-T/r)a\,dr .
\]
Only the interval $(0,1/5)$ contributes to the last integral.
The weight $c-F-T/r$ is nonnegative and nonincreasing.
By Lemma~\ref{staboverlap},
\[
 \int_0^r a(t)\,dt\le\frac{P(E)-4\pi}{48\pi}r^3
 \qquad(0<r\le2).
\]
Integrating by parts, we bound the integral of the weighted
deficit from above by
\[
 \frac{P(E)-4\pi}{16\pi}\int_0^2(cr^2-r^2F-rT)\,dr.
\]
First truncate the weight from above. The preceding bound
on $|a|$ justifies passage to the limit since $F+T/r=O(r^{-2-s})$.
Using $\int_0^L a(r)\,dr=(4\pi-P(E))/(3\pi)$, we obtain
\begin{equation}\label{sl:residual}
 \int_0^L(Fa+Tb)\,dr
 \ge\left(\frac{P(E)}{4\pi}-1\right)
 \left(\frac14\int_0^2(r^2F+rT)\,dr-2c\right).
\end{equation}

The derivative in \eqref{sl:primitive} integrates to zero.
The projection terms cancel by \eqref{sl:cancel}. Hence
\[
 \frac14\int_0^2(r^2F+rT)\,dr
 =-\frac{1+s}2+2(2+s)\mu\frac{P(E)}{4\pi}+z+m+\frac85 A_2+\frac83 A_3
  +\frac{2e}{3(3-s)} .
\]
For the moment with coefficient $e$ we have
\[
 \int_0^L E_s(2/r)a(r)\,dr
 =\frac4s\left[
 \frac{S_s(E)/S_s(B)-P(E)/(4\pi)}{(1-s)(3-s)}
 +\frac{P(E)-4\pi}{12\pi}\right].
\]
In \eqref{sl:start} subtract the values of the added moments.
Use \eqref{sl:mass} to discard the integral against $dZ$ and
apply \eqref{sl:residual}. The transition identity above and
$t=\mu s(3-s)/5$ leave only the perimeter and Coulomb deficits,
\begin{equation}\label{sl:R}
\begin{aligned}
 0\ge{}&\left(\frac{P(E)}{4\pi}-1\right)
 \bigg[2\mu+\big(2(3+s)\mu-1\big)\frac{P(E)}{4\pi}
 -\frac{1+s}2-\left(\frac{P(E)}{4\pi}-1\right)z\\
 &\hspace{79pt}+\frac83 A_2+4A_3-2c+m+\frac{2e}{1-s}\bigg]\\
 &+\left(1-\frac{D_1(E)}{D_1(B)}\right)
 \left[\frac{\mu}5\left((2+s)(5+s)\frac{P(E)^2}{16\pi^2}
 -\frac{4e}{1-s}\right)+\frac{16}{15}A_2\right].
\end{aligned}
\end{equation}
Lemma~\ref{num:first:small} supplies weights satisfying
\eqref{sl:mass} and \eqref{sl:checks}. For these weights the right
side of \eqref{sl:R} is at least $(P(E)-4\pi)/(56\pi)>0$.
This contradicts the inequality above.
\end{proof}

\subsection*{Excluding both transitions}

\begin{proof}[Proof of Theorem~\ref{main}]
Suppose a nonspherical minimizer exists for some $0<s<1$.
By Lemma~\ref{open} and the classical theorem \cite{CG}, we may
take $s$ to be the largest such order. Rescale the minimizer $E$
to volume $\omega$. Proposition~\ref{first} leaves two cases.

\smallskip
\noindent\emph{First transition.}
We have
\[
 \frac{P(E)}{4\pi}-1<
 \left(1-\frac{D_1(E)}{D_1(B)}\right)
 \begin{cases}
 0.877,&0<s\le9/10,\\
 0.855,&9/10<s<1.
 \end{cases}
\]
In the first range Lemma~\ref{mid} gives
$P(E)/(4\pi)<1.21$ and $L<5.65$, so Lemma~\ref{sl:small} applies.
In the second range we apply \eqref{loss:one}.
Since
$D_1(E)/D_1(B)>2^{-2/3}$, we get
$P(E)/(4\pi)<1+0.855(1-2^{-2/3})<1.317$ and hence $L<6.28$
by Lemma~\ref{nearone:diameter}(i). At these diameters
\eqref{Jfirst} gives the opposite inequality in both ranges.

\smallskip
\noindent\emph{Second transition.}
For $s\le9/10$ we use Lemma~\ref{mid}. For $s>9/10$ we use
\eqref{loss:two}. Since $D_1(E)/D_1(B)>3^{-2/3}$, in both cases
\[
 \frac{P(E)}{4\pi}<2.19-1.37\,\frac{D_1(E)}{D_1(B)}
 <2.19-1.37\cdot 3^{-2/3}<1.5315.
\]
Hence $L<8.5$ by Lemma~\ref{nearone:diameter}(ii), contradicting
\eqref{second:opposite}.

\smallskip
\noindent\emph{Attainment.}
Fix $0<s<1$. We have shown that every minimizer is a ball.
If $0<V\le V_*(s)$, then $t\le(2^{s/3}-1)/(1-2^{-2/3})$.
The ball attains the lower bound $1+t$ in \eqref{three:lines}.
If $V>V_*(s)$, two sufficiently distant balls of volume $V/2$
have lower energy. Hence no minimizer exists.
\end{proof}

\section{Quantitative fractional isoperimetry}\label{sec:iso}

We prove Proposition~\ref{explicit:stability}. We first compare
the perimeter deficits at orders $s$ and zero. In dimension
three the same argument also gives a lower bound for the
Coulomb deficit.

Let $B=B_1(0)\subset\mathbb R^n$, $n\ge2$, and $|E|=\omega_n$.
Recall that $\mathcal A(E)=\inf_{z\in\mathbb R^n}|E\triangle(z+B)|/\omega_n$.
For $0<s_0<1$ let $C_{\rm opt}(n,s_0)$ be the best constant in
$\mathcal A(E)^2\le C_{\rm opt}(n,s_0)(P_s(E)/P_s(B)-1)$
for $s_0\le s\le1$.

\noindent\emph{\hyperlink{proof.iso}{\textcolor{black}{Main estimates}} of Proposition~\ref{explicit:stability}.}
For $n\ge2$ the limit is
\[
 \lim_{s_0\downarrow0}s_0 C_{\rm opt}(n,s_0)
 =\sup_{\substack{|E|=\omega_n\\ \mathcal A(E)>0}}
 \frac{n\omega_n^2\mathcal A(E)^2}{P_0(E)-P_0(B)}
 =\mathcal C_n\in(0,\infty).
\]
In dimension three we have
\[
 5.3772566<\mathcal C_3\le\frac{864(1-2^{-2/3})}{5\log2}<93,
 \qquad
 \frac{S_s(E)}{S_s(B)}-1\ge\frac{s}{93}\mathcal A(E)^2
 \quad(0<s\le1).
\]
The full estimates are given in \eqref{intro:general} and \eqref{intro:stab}.

We use the following estimates for the pair deficit $M(r)$
in \eqref{intro:pairs}. By \eqref{order:layer},
\[
 \delta_s(E):=(n+s)\int_0^\infty M(r)\frac{dr}{r^{n+s+1}}
 =\begin{cases}
 P_s(E)-P_s(B),&0\le s<1,\\
 2\big(D_1(B)-D_1(E)\big),&n=3,\ s=-2 .
 \end{cases}
\]

\begin{lemma}[\hyperlink{proof.orderlemma}{\textcolor{black}{Comparison of orders}}]\label{orderlemma}
For $0<s<1$ we have
\begin{equation}\label{mono:zero}
 2^s\delta_s(E)\ge\delta_0(E).
\end{equation}
For $0\le s<1$, and also for $n=3$ and $s=-2$, we have
\begin{equation}\label{zero:bound}
 \frac{\delta_s(E)}{\omega_n^2}\ge
 \frac{1+s/n}{2^{n+s+3}}\,\mathcal A(E)^2 .
\end{equation}
\end{lemma}

\begin{proof}[\smash{\raisebox{2.5ex}{\hypertarget{proof.orderlemma}{}}}Proof of Lemma~\ref{orderlemma}]
Since $|E|=|B|$, for $r\ge2$ we have
$M(r)=|\{(x,y)\in E\times E:|x-y|\ge r\}|$.
We split the integral at $2$ and integrate first in $r$ on the
second interval. We obtain
\[
 2^s\delta_s(E)=\int_0^2(n+s)(2/r)^s M(r)\frac{dr}{r^{n+1}}
 +2^{-n}\iint_{\substack{E\times E\\|x-y|\ge2}}
 \left[1-\left(\frac2{|x-y|}\right)^{n+s}\right]dx\,dy .
\]
Both integrands increase with $s$. This proves \eqref{mono:zero}.

\smallskip
\noindent\emph{Truncated second moments.}
The set $E$ need not have a center of mass. We therefore
truncate distances at $2L$, where $L>0$. This gives
\begin{align*}
 &\frac1{\omega_n^2}\int_0^{2L}rM(r)\,dr\\
 &=\frac1{2\omega_n^2}\left(
 \iint_{E\times E}\min\{|x-y|^2,4L^2\}\,dx\,dy
 -\iint_{B\times B}\min\{|x-y|^2,4L^2\}\,dx\,dy\right).
\end{align*}
Integrating first in $L$ and using \eqref{order:layer} gives
\begin{equation}\label{moment:truncated}
 \frac{\delta_s(E)}{\omega_n^2}
 =\frac{(n+s)(n+s+2)}{2^{n+s+2}}
   \int_0^\infty\left(\frac1{\omega_n^2}\int_0^{2L}rM(r)\,dr\right)
    \frac{dL}{L^{n+s+3}} .
\end{equation}

For each $L>0$ we translate $E$ so that its projection onto
$\overline B_L(0)$ satisfies
\[
 \int_E\Pi_L(x)\,dx=0,\qquad
 \Pi_L(x)=\frac{Lx}{\max\{L,|x|\}}\quad(x\in\mathbb R^n).
\]
To find such a translation, we minimize
\[
 z\longmapsto\int_E\int_{|x|}^{|x-z|}\min\{t,L\}\,dt\,dx
 \qquad (z\in\mathbb R^n).
\]
The inner integral is $L$-Lipschitz in $z$ and vanishes at zero.
Divided by $|z|$, it tends to $L$ for each fixed $x$ as
$|z|\to\infty$. By dominated convergence the functional grows
linearly at infinity. Hence it attains its minimum, where the
gradient $-\int_E\Pi_L(x-z)\,dx$ vanishes.

The projection satisfies $|\Pi_L(x)-\Pi_L(y)|\le\min\{|x-y|,2L\}$.
Expanding the square and using the zero mean, we obtain
\[
 \frac1{2\omega_n^2}\iint_{E\times E}|\Pi_L(x)-\Pi_L(y)|^2\,dx\,dy
 =\frac1{\omega_n}\int_E\min\{|x|^2,L^2\}\,dx .
\]
For $B$ we bound the truncated moment by the full second
moment. The center may vary with $L$, but the inequality
\[
 m:=\frac{|E\setminus B|}{\omega_n}
 =\frac{|E\triangle B|}{2\omega_n}\ge a:=\frac{\mathcal A(E)}2
\]
holds for every $L$.

\smallskip
\noindent\emph{The cost of moving mass outside the ball.}
For $L^n\ge1-a/2$ we claim that
\begin{equation}\label{shell:projection}
 \begin{aligned}
 \frac1{\omega_n^2}\int_0^{2L}rM(r)\,dr&\ge\int_0^m\left[\min\{(1+u)^{2/n},L^2\}-(1-m/2)^{2/n}\right]du\\
 &\quad +(1/2-m)_+\mathbf1_{\{L\ge1\}}
             \int_0^m\big((1+u)^{2/n}-L^2\big)_+\,du .
 \end{aligned}
\end{equation}
To prove the first line, we minimize the integral of the
nondecreasing radial weight separately inside and outside $B$.
The minimum is attained by filling the concentric ball of volume
$(1-m)\omega_n$ and the shell of volume $m\omega_n$ just
outside the unit ball.
The inner part lies within radius $L$. In the volume coordinate
$u=|x|^n$, the moment lost inside $B$ is at most
$\int_{1-m}^1u^{2/n}\,du\le m(1-m/2)^{2/n}$ by concavity.

The second line accounts for part of the decrease in the
squared distance under projection.
Take $L\ge1$, $x=re$ with $r>L$, $|e|=1$, and $y\in E\cap B$.
Then
\[
 \min\{|x-y|^2,4L^2\}-|Le-y|^2
 \ge\min\{r^2-L^2,L^2\}\left(1-\frac{|e\cdot y|}{L}\right).
\]
This follows by subtracting $|Le-y|^2$ from each entry of the
minimum and using $|y|\le L$. The average of $|e\cdot y|$ on $B$ is at most
$1/\sqrt{n+2}\le1/2$ by Cauchy--Schwarz. Thus the integral of
the last factor over $E\cap B$ is at least $\omega_n(1/2-m)_+$.
Extend the first factor by zero for $r\le L$ and fill the nearest
outer shell again. There $r^2\le(1+m)^{2/n}\le2L^2$.
Counting both orders of the pair proves \eqref{shell:projection}.

We can now replace $m$ by $a$. Both integrands are nonnegative.
For fixed $0\le u\le m$ the first increases with $m$ at a rate
of at least $1/n$. The correction can decrease only for $m<1/2$
and $L\ge1$, and then at a rate of at most
$(1+u)^{2/n}-1\le2u/n\le1/n$.

\smallskip
\noindent\emph{Integrating in the radius.}
In \eqref{moment:truncated} we restrict the integral to
$L^n\ge1-a/2$, since $M(r)\ge0$ for $r>0$.
Write the first integrand in \eqref{shell:projection}, with $m=a$,
as
\[
 \int_{-a/2}^u\frac2n(1+v)^{2/n-1}\mathbf1_{\{L^n\ge1+v\}}\,dv .
\]
For the correction use the same derivative on $0\le v\le u$
with $1\le L^n<1+v$. For fixed $v$ the interval of integration in $u$ has length
$a-v_+$. Integrate in $L$ using
$\int_b^\infty L^{-n-s-3}\,dL=b^{-n-s-2}/(n+s+2)$ for $b>0$.
This gives
\begin{equation}\label{moment:common}
 \begin{aligned}
 \frac{2^{n+s+1}\delta_s(E)}{(1+s/n)\omega_n^2}
 &\ge a\int_{-a/2}^0(1+v)^{-2-s/n}\,dv\\
 &\quad+\int_0^a(a-v)(1+v)^{-2-s/n}\,dv\\
 &\quad+(1/2-a)_+\int_0^a(a-v)
 \big[(1+v)^{2/n-1}-(1+v)^{-2-s/n}\big]\,dv .
 \end{aligned}
\end{equation}
On both intervals in \eqref{moment:common}, we use the tangent
line to $t^{2+s/n}$ at one. Taking $t=1/(1+v)$ gives
\[
 (1+v)^{-2-s/n}\ge1+(2+s/n)\left(-v+\frac{v^2}{1+v}\right).
\]
On $[-a/2,0]$ replace $1+v$ in the denominator by one.
On $[0,a]$ use $(1+v)^{2/n-1}\ge1-(2+s/n)v/2$ since
$1-2/n\le1+s/(2n)$. The weights of the two powers are
$1-(1/2-a)_+$ and $(1/2-a)_+$. Since
\[
 1-\tfrac12(1/2-a)_+\le\tfrac34+\tfrac a2,\qquad
 1-(1/2-a)_+\ge(1+a)/2,
\]
the constant terms contribute $a^2$. The remaining terms are
bounded below by $2+s/n$ times
\[
 a\int_{-a/2}^0(v^2-v)\,dv+
 \int_0^a(a-v)\left[\frac{v^2}2-\left(\frac34+\frac a2\right)v\right]dv
 =0 .
\]
This proves \eqref{zero:bound}.
\end{proof}

Christ's rearrangement theorem, in the form given by Frank and
Lieb \cite[Theorem~1]{FL}, bounds $M(r)/(\omega_n^2\mathcal A(E)^2)$
away from zero for $1/2\le r\le1$ and all sets of volume $\omega_n$
with $\mathcal A(E)>0$. Integrating over this interval in
\eqref{order:layer} gives the growth rate. See Frank and Lieb
\cite{FLflock} and Nicola and Riccardi \cite[Proposition~4.2]{NR}.
Lemma~\ref{orderlemma} gives an explicit constant.

\begin{proof}[\smash{\raisebox{2.5ex}{\hypertarget{proof.iso}{}}}Proof of Proposition~\ref{explicit:stability}]
We first estimate $P_s(B)$ for $0<s<1$. For $h\in\mathbb R^n\setminus\{0\}$
we slice $B$ along lines parallel to $h$. On each line we lose
at most a length $|h|$ when we translate the ball by $h$.
The orthogonal projection of $B$ onto the perpendicular
hyperplane has measure $\omega_{n-1}$. Thus
\[
 \omega_n\mathbf1_{\{|h|\ge2\}}\le |B\setminus(B+h)|
 \le\min\{\omega_{n-1}|h|,\omega_n\}.
\]
Integrate over $\mathbb R^n$ against $|h|^{-n-s}\,dh$, splitting the upper bound at
$|h|=\omega_n/\omega_{n-1}$. This gives
\[
 \frac{n\omega_n^2\,2^{-s}}s\le P_s(B)
 \le \frac{n\omega_n^2}{s(1-s)}
       \left(\frac{\omega_{n-1}}{\omega_n}\right)^s .
\]
In particular $sP_s(B)\to n\omega_n^2$ as $s\downarrow0$.
Dividing \eqref{zero:bound} by the upper bound for
$P_s(B)/\omega_n^2$ gives \eqref{intro:general}.

\smallskip
\noindent\emph{The limiting constant.}
Write $\mathcal C_n$ for the supremum in \eqref{intro:limit}.
A smooth bounded set other than a ball shows that
$\mathcal C_n>0$. Finiteness follows from \eqref{zero:bound}. For $s_0\le s<1$, \eqref{mono:zero} gives
\[
 s_0 P_s(B)\mathcal A(E)^2
 \le \mathcal C_n\,\frac{2^s s P_s(B)}{n\omega_n^2}\,\delta_s(E).
\]
The fraction tends to one as $s\downarrow0$. For any fixed
$0<\eta<1$, orders $s\ge\eta$ contribute at most
$s_0 C_{\rm opt}(n,\eta)$ to $s_0 C_{\rm opt}(n,s_0)$. The
contribution of these orders tends
to zero by \cite[Theorem~1.1]{FFMMM}. Taking first $s_0\downarrow0$
and then $\eta\downarrow0$ proves the upper bound for the limit.

For the lower bound take a smooth bounded set $F$ with
$|F|=\omega_n$ and $\mathcal A(F)>0$. Its pair deficit satisfies $M(r)=O(r^{n+1})$ at
zero, since translating $F$ by $h$ changes the overlap by at most
$P(F)|h|$. Also $M(r)\le\omega_n^2$. Dominated convergence in
\eqref{order:layer} gives $\delta_s(F)\to\delta_0(F)$. Taking
$s=s_0$ in the definition of $C_{\rm opt}$ yields
\[
 \liminf_{s_0\downarrow0}s_0 C_{\rm opt}(n,s_0)
 \ge\frac{n\omega_n^2\mathcal A(F)^2}{\delta_0(F)} .
\]
We may replace $F$ by any set $E$ of volume $\omega_n$ with
$\mathcal A(E)>0$ and
$P_0(E)<\infty$. By \cite[Proposition~6.2]{DNP} there are
smooth bounded sets $E_j$ converging to $E$ in measure with
$P_0(E_j)\to P_0(E)$. Dilation by
$(\omega_n/|E_j|)^{1/n}\to1$ preserves both limits, by
continuity of dilations in $L^1$ and the identity
\[
 P_0(\rho F)=\rho^n\big(P_0(F)-n\omega_n |F|\log\rho\big).
\]
For $\rho>0$ this follows by moving the cutoff in the definition of $P_0$
from $1$ to $1/\rho$ under dilation. The asymmetries also converge,
since the change in the symmetric difference with any translate
of $B$ is bounded by the $L^1$ distance of the indicators.
Taking the supremum over $E$ proves \eqref{intro:limit}.

\smallskip
\noindent\emph{Three equal balls.}
Take $n=3$, $\omega=\omega_3$ and
\[
 E=\bigcup_{j=1}^3 B_r(z_j),\qquad r=3^{-1/3},\qquad
 |z_i-z_j|=a=1.901\quad(1\le i<j\le3).
\]
We claim that
\begin{equation}\label{zero:three}
 \mathcal A(E)=2\left(\frac23-\frac{(4+a)(2-a)^2}{16}\right),
 \qquad \frac{\delta_0(E)}{\omega^2}<0.9811052 .
\end{equation}

\smallskip
\noindent\emph{The largest overlap.}
When the centers of the unit ball and a small ball are a distance
$t$ apart, the fraction of the unit ball covered by the small ball is
\[
 h(t)=\frac{|B\cap B_r(te_1)|}{\omega}\qquad(t\ge0).
\]
Slicing parallel to $e_1$ shows that $h$ is nonincreasing.
It is $1/3$ for $t\le1-r$ and zero for $t\ge\ell=1+r$.
For $1-r\le t<\ell$ the plane separating the two caps is at distance
$(1+t^2-r^2)/(2t)$ from the center of the unit ball.
Adding the two cap volumes $\pi H^2(\rho-H/3)$ for the respective
heights $H$ and radii $\rho$ gives
\[
 \frac{16h(t)}{(\ell^2-t^2)^2}
 =\frac{t+2\ell-3(1-r)^2/t}{(\ell+t)^2}.
\]
For $0.8\le t<\ell$ this ratio decreases and is less than $2/3$.
We use $0.693<r<0.694$ to bound the ratio at $t=0.8$.
On the whole interval the derivative has the sign of $-t-3\ell+3(1-r)^2(3t+\ell)/t^2<0$.

Projection of the center $z_0$ onto the triangle cannot
increase its distance from any vertex. We can therefore take
$z_0$ in the triangle and relabel the vertices so that
\[
 x=|z_0-z_1|\le y=|z_0-z_2|\le z=|z_0-z_3|.
\]
The nearest vertex is at distance $x\le a/\sqrt3<1.1$.
The region of the triangle closest to this vertex is the
quadrilateral formed by the vertex, the midpoints of the two
adjacent sides and the centroid. In particular
$y,z\ge a-x>0.8$.

Compare this center with the point at distance $x$ from $z_1$
along the edge to $z_2$. Put $d=x(a-x)-(1-r^2)$.
The cap formula gives, for $1-r\le x\le a/\sqrt3$,
\[
 16\big(h(x)+h(a-x)\big)=
 \frac{16}3+(4+a)(2-a)^2-\frac{3a}{x(a-x)}d^2 .
\]
The loss is at least $6d^2$, since $3a/[x(a-x)]\ge12/a>6$.
It vanishes for the smaller root of $x(a-x)=1-r^2$, which
lies in $(1-r,a/2)$. For $x\le1-r$ the sum is nondecreasing
and $d<0$. To prove that the largest overlap occurs on the edge, it
therefore suffices to bound the gain from moving off the edge
by $5d_+^2$ in the same units,
\begin{equation}\label{triangle:split}
 16\big(h(y)+h(z)\big)\le16h(a-x)+5d_+^2 .
\end{equation}

Assume $a-x<\ell$, since otherwise both sides vanish.
For $b,c\ge0$ with $b^2+c^2=1$ the angle at $z_1$ gives
$|b(z_2-z_1)+c(z_3-z_1)|=a\sqrt{1+bc}$. Expand the squared
distances and apply Cauchy--Schwarz to get
\[
 b(\ell^2-y^2)+c(\ell^2-z^2)
 \le (b+c)(\ell^2-a^2-x^2)+ax\sqrt{2+2(b+c)^2}.
\]
The right side is convex in $b+c\in[1,\sqrt2]$. At $1$ its
value is $\ell^2-(a-x)^2$. The excess at $\sqrt2$ is
\begin{align*}
 &(\sqrt6-2)ax-(\sqrt2-1)(a^2-\ell^2+x^2)\\
 &\qquad\le \tfrac12 x(a-x)-(\sqrt2-1)(a^2-\ell^2)
 <\tfrac12 d-\tfrac1{24}\le\tfrac32 d_+^2 .
\end{align*}
The first step uses $x\le a/\sqrt3$ and
$3/2-\sqrt2<\sqrt3(5/2-\sqrt6)$. The second uses
$0.693<r<0.694$. The last follows from $(6d_+-1)^2\ge0$.
Maximizing over $b,c$ and squaring now gives
\begin{align*}
 (\ell^2-y^2)_+^2+(\ell^2-z^2)_+^2
 &\le \big(\ell^2-(a-x)^2+\tfrac32 d_+^2\big)^2\\
 &\le \big(\ell^2-(a-x)^2\big)^2+\tfrac{15}2 d_+^2 ,
\end{align*}
since $\ell^2-(a-x)^2<9/4$ and $d<1/2$.
Multiply by $16h(a-x)/(\ell^2-(a-x)^2)^2<2/3$ and use the
decreasing ratio above. This proves \eqref{triangle:split}
and the first identity in \eqref{zero:three}.

\smallskip
\noindent\emph{The interaction.}
By scaling, the sum of the three perimeters of order zero is
$P_0(B)+\omega^2\log3$. We subtract the six ordered interactions.
We rotate each pair of balls and scale both balls to unit
radius. Writing $w$ for the difference of the two integration
variables gives
\[
 \log3-\frac{\delta_0(E)}{\omega^2}=
 \frac{6r^6}{\omega}\int_{|w|<2}\frac{G_B(|w|)}{|ae_1+rw|^3}\,dw ,
 \qquad G_B(|w|)=\frac{|B\cap(B+w)|}{\omega}.
\]
For $w=2t\theta$, $0\le t\le1$, \eqref{sphere:line} gives
\[
 \frac1{4\pi}\int_{\mathbb S^2}\frac{d\theta}{|ae_1+2rt\theta|^3}
 =\frac12\int_{-1}^1\frac{dv}{(a^2+4r^2t^2+4artv)^{3/2}}
 =\frac{1}{a(a^2-4r^2t^2)} .
\]
Use $G_B(2t)=(1-t)^2(1+t/2)$, $r^3=1/3$ and
$\log3=\int_0^1(1-t^2/4)^{-1}\,dt$. Since $2r<a$, we may
integrate two geometric series term by term,
\begin{align*}
 \frac{\delta_0(E)}{\omega^2}
 &=\int_0^1\left[\frac1{1-t^2/4}
 -\frac{16t^2(1-t)^2(1+t/2)}{a(a^2-4r^2t^2)}\right]dt\\
 &=\sum_{j=0}^\infty\left[
 \frac{1}{4^j(2j+1)}-
 \frac{48(2r/a)^{2j}}{a^3(2j+3)(2j+4)(2j+6)}\right].
\end{align*}
Every summand from $j=6$ onward is negative. At $j=6$
the second fraction exceeds the first since $(2r/a)^2>1/2$ and $a<2$.
At each step the first fraction is multiplied by less than
$1/4$ and the second by more than $\tfrac12(15/17)^3>1/4$.
Cubing gives $(2r/a)^2>0.5321265$, so we obtain
the rational bound
\[
 \frac{\delta_0(E)}{\omega^2}
 <\sum_{j=0}^{14}\left[\frac{1}{4^j(2j+1)}-
 \frac{48(0.5321265)^j}{a^3(2j+3)(2j+4)(2j+6)}\right]
 <0.9811052 .
\]
Consequently
\[
 \mathcal C_3\ge\frac{3\omega^2\mathcal A(E)^2}{\delta_0(E)}
 >\frac{12\left(2/3-(4+a)(2-a)^2/16\right)^2}{0.9811052}
 >5.3772566 .
\]

\smallskip

\noindent\emph{The uniform estimate in dimension three.}
We first give an explicit version of the Coulomb stability
inequality of Burchard and Chambers \cite[Theorem~1]{BC}.
Take $n=3$ and $s=-2$ in \eqref{zero:bound}.
Since $\delta_{-2}(E)=2(D_1(B)-D_1(E))$ and $D_1(B)=3\omega^2/5$,
\begin{equation}\label{explicit:bc}
 1-\frac{D_1(E)}{D_1(B)}
 =\frac{5\delta_{-2}(E)}{6\omega^2}
 \ge\frac{5}{288}\mathcal A(E)^2 .
\end{equation}
For $0<s\le1$, we combine \eqref{explicit:bc} and
\eqref{intro:sharp} to obtain
\[
 \frac{S_s(E)}{S_s(B)}-1
 \ge \frac{5(2^{s/3}-1)}{288(1-2^{-2/3})}\mathcal A(E)^2
 \ge \frac{5s\log2}{864(1-2^{-2/3})}\mathcal A(E)^2
 \ge\frac{s}{93}\mathcal A(E)^2 .
\]
For the last step use $2^{-2/3}>17/27$ and
$\log2=2\int_0^{1/3}(1-t^2)^{-1}dt>2\int_0^{1/3}(1+t^2)\,dt=56/81$.
The first coefficient increases with $s$, so its value at $s_0$ gives
the upper bound in \eqref{intro:stab}. Multiply the bound for
$C_{\rm opt}(3,s_0)$ by $s_0$ and let $s_0\downarrow0$ to obtain
\eqref{intro:c3}.

For the lower bound in any dimension, take
$E=B_{2^{-1/n}}(0)\cup B_{2^{-1/n}}(Re_1)$ with $R>4$.
A unit ball meets at most one component and can contain either
one, so $\mathcal A(E)=1$. As $R\to\infty$ the interaction vanishes.
Scaling gives $P_{s_0}(E)/P_{s_0}(B)\to2^{s_0/n}$, hence
$C_{\rm opt}(n,s_0)\ge(2^{s_0/n}-1)^{-1}$.
\end{proof}

\clearpage

\appendix
\section*{Appendix}
\refstepcounter{section}\label{app:arithmetic}

We prove the bounds on planar sections used in Section~\ref{sec:diam}.
We then estimate the radial integrals in Section~\ref{sec:radial}.
Let $t(s)$ be as in \eqref{transitions}. For $v>0$ put
$E_s(v)=(v^s-1)/s$ if $s>0$ and $E_0(v)=\log v$.
We use one-sided limits at the endpoints.

\smallskip
\noindent\emph{Planar cuts.}
Assume $L\ge L_0$ as in the proof of Lemma~\ref{nearone:diameter}.
Set $c=0.979$ if $n=1$ and $c=0.998$ if $n=2$.
The lower bound in \eqref{nearone:convolution} for a cut at volume fraction $u$ is
\begin{equation}\label{num:diam:F}
 F(u)=\frac{\Phi_s(u)/t(s)+5c\,u(1-u)/(3L_0)}{\beta_s/t(s)},
 \qquad \beta_s=\frac{2^s s(3-s)(2+s)}{18} R_s^{1-s}.
\end{equation}
For $n=1$ put $\psi(h)=\kappa h^3(1-h/4)^3$.
Use $(\kappa,\lambda)=(1/20,0)$ if $L_0\ge8.5$ and $(1/12,2/17)$ if $L_0\le7$.

\begin{lemma}[\hyperlink{proof.num:diam:barrier}{\textcolor{black}{Comparison near an end}}]\label{num:diam:barrier}
For $n=1$ both choices of $(\kappa,\lambda)$ satisfy
\eqref{dir:barrier} for $0<s<1$ and $0<h\le1.65$.
\end{lemma}

\begin{lemma}[\hyperlink{proof.num:diam:first}{\textcolor{black}{First transition}}]\label{num:diam:first}
For the five pairs in Lemma~\ref{nearone:diameter}\,\textup{(i)}
take $[\sigma,\sigma']=[0,1/2]$ or $[1/2,1]$.
For $(1.317,6.28)$ take $[0.9,1]$.
Let $s\in[\sigma,\sigma']$ and choose the levels in \eqref{dir:width} by
\[
 y^2=\min\left\{\frac3{32},\,\left.F(1/2)\right|_{s=\sigma'}\right\},
 \qquad z=\frac{13}{16}y .
\]
Then $0.19<y<0.31$ and $F(\psi(1.65))\ge y^2$.
With the widths obtained from four chords in \eqref{dir:sum1},
inequality \eqref{dir:clip} gives $P(E)/(4\pi)>P_*$.
\end{lemma}

\begin{lemma}[\hyperlink{proof.num:diam:second}{\textcolor{black}{Second transition}}]\label{num:diam:second}
Let $s\in[\sigma,\sigma']$ with consecutive endpoints from
\[
 0.615,\quad 0.635,\quad 0.67,\quad 0.725,\quad 0.805,\quad 0.9,\quad 1 .
\]
For the first five intervals use $(P_*,L_0)=(1.606,9)$,
and for the last use $(1.5315,8.5)$. Set
\[
 y^2=\frac{0.998}{27}\frac{t(\sigma')}{\beta_{\sigma'}},
 \qquad z=5y/8 .
\]
Then $0.25<y<0.31$. There is a nondecreasing function $J\le F$
on $[0,1/2]$, positive on $(0,1/2]$, such that the widths
in \eqref{dir:sum2} give $P(E)/(4\pi)>P_*$ in \eqref{dir:clip}.
\end{lemma}

\smallskip
\noindent\emph{Radial integrals.}
We use Proposition~\ref{first} at the given transition.
As in Lemma~\ref{rad:both}, before subtracting the projections
in \eqref{parallel:sections}, we set
\[
 F(r)=\psi(r)+K_s r-\frac{1-s^2}{r^2}(2/r)^s,\qquad
 T(r)=3(2+s)\mu\kappa r+mr^2,\qquad
 \mu=\frac{5t(s)}{s(3-s)}.
\]
In the next two lemmas use \eqref{app:zbound} for $K_s$
both in $F$ and on the right of \eqref{rad:bothbound}.

\begin{samepage}
\begin{lemma}[\hyperlink{proof.num:first:mid}{\textcolor{black}{Two projections at the first transition}}]\label{num:first:mid}
Let $0\le s\le0.9$. For each $(L_0,P_*)$ in the proof of Lemma~\ref{mid}
for $n=1$, use the Coulomb bounds there.
Take $P(E)/(4\pi)$ between $P_*$ and the preceding bound,
initially $5/2$.
Set $h=2$, $\kappa=P(E)/(4\pi)$ and subtract
$(1+3s/4)(W_{6/5}+W_{13/12})$ from $F$.

If $L_0=\infty$, take $m=0$ and
\[
 \psi(r)=-26+14r^2+30E_s(1/r).
\]
Otherwise take $m=-(16/3+4s)/L_0$ and
\[
 \begin{aligned}
 \psi(r)={}&-21.5-17s-15s^2
 +(1+3s/4)\left(14r^2-\frac{32r^3}{3L_0}\right)\\
 &+(24.5+22s-21s^2)E_s(1/r).
 \end{aligned}
\]
Then $T\ge0$ on $[0,2]$, \eqref{mid:surface} holds with $c=0$ on $[2,L_0]$
and the left side of \eqref{rad:bothbound} exceeds the right
side by more than $0.015$.
\end{lemma}
\end{samepage}

\begin{lemma}[\hyperlink{proof.num:second:test}{\textcolor{black}{Radial estimate at the second transition}}]\label{num:second:test}
Let $0.615\le s\le0.9$ and $0.48\le D_1(E)/D_1(B)\le0.63$.
Take $h=3/2$ and $m=0$.
For $L_0=\infty$ use $\kappa=1.606$, subtract $20W_{0.9}$ from $F$
and take
\[
 \psi(r)=-210+(17.65+90s)r^2+(186.025-135s)r^{-s}.
\]
For $L_0=9$ use $\kappa=2.19-1.37\,D_1(E)/D_1(B)$, subtract
$12W_{0.88}+6.5W_{1.03}$ from $F$ and take
\[
 \psi(r)=-208+(23.65+90s)r^2-6.7r^3+(183.025-135s)r^{-s}.
\]
Both choices give $T\ge0$ on $[0,h]$ and \eqref{mid:surface}
with $c=0$ on $[h,L_0]$.
For $\kappa\le P(E)/(4\pi)\le5/2$ the left side of
\eqref{rad:bothbound} exceeds the right side by more than $0.06$.
\end{lemma}

\begin{lemma}[\hyperlink{proof.num:first:small}{\textcolor{black}{Comparison with equality on the ball}}]\label{num:first:small}
At the first transition let $0<s\le0.9$ and
$1\le P(E)/(4\pi)\le1.21$. We can choose a nonnegative weight
$w$, numbers $y_\ell\ge0$ for $\ell\in\{4/5,8/5,11/5\}$ and
the other coefficients in the proof of Lemma~\ref{sl:small}
so that \eqref{sl:mass} and \eqref{sl:checks} hold. If
\[
 0\le0.877\left(1-\frac{D_1(E)}{D_1(B)}\right)
 \le\frac{P(E)}{4\pi}-1,
\]
the right side of \eqref{sl:R} is at least $(P(E)-4\pi)/(56\pi)$.
\end{lemma}

\medskip
\noindent\textbf{Proofs of the six lemmas.}
Throughout the appendix, each terminating decimal in an inequality
denotes an exact rational number. We round interval bounds outwards.
For a product we take the least and greatest products of the
endpoints. For a reciprocal we reverse the endpoints, provided
the interval excludes zero. We check bounds on roots by raising
the positive endpoints to the corresponding power.

To estimate a logarithm, we first factor out a power of two
so that the remaining factor lies in $[1,2]$. Integrating the geometric series gives, for
$0\le v\le1/3$,
\[
 0\le\log\frac{1+v}{1-v}
 -2\sum_{j=0}^{24}\frac{v^{2j+1}}{2j+1}
 \le\frac{2v^{51}}{51(1-v^2)}<10^{-24}.
\]
The endpoint gives a bound for $\log2$. For an exponential,
we halve the exponent until $|x|\le1$. Taylor's formula gives
\[
 \left|e^x-\sum_{j=0}^{28}\frac{x^j}{j!}\right|
 \le\frac{3|x|^{29}}{29!}<10^{-29}.
\]
Square the resulting interval once for each halving.

We use $3.1415926535897929<\pi<3.1415926535897936$,
which follows from the first $14$ terms of the alternating
arctangent series in $\pi=16\arctan(1/5)-4\arctan(1/239)$.

To include $s=0$ by continuity and avoid
division by small numbers, we use
\begin{equation}\label{num:continuous}
 E_s(v)=\int_0^{\log v}e^{st}\,dt
 =\sum_{j=0}^{\infty}\frac{s^j(\log v)^{j+1}}{(j+1)!},
 \qquad \frac{t(s)}s=\frac{E_s(2^{1/3})}{1-2^{-2/3}}\quad(n=1).
\end{equation}
For $|s\log v|\le1/2$, the error after $j=18$ is at most
$3|\log v|\,|s\log v|^{19}/20!$. For larger arguments use
$E_s(v^2)=2E_s(v)+sE_s(v)^2$. We enlarge each interval by the
error bound before the next operation. In Lemmas~\ref{num:diam:first} and
\ref{num:diam:second} one may round outwards to multiples
of $10^{-16}$ after each operation.

We use one polynomial comparison throughout. Let $P$ be a polynomial of
degrees at most $m,n$ in the two variables on $[a,b]\times[c,d]$.
Consider
\begin{equation}\label{app:bern}
 (1+X)^m(1+Y)^n
 P\left(\frac{a+bX}{1+X},\frac{c+dY}{1+Y}\right).
\end{equation}
For $0\le i\le m$ and $0\le j\le n$, divide the coefficient of
$X^iY^j$ by $\binom mi\binom nj$. The resulting numbers are the
Bernstein coefficients of $P$. The value of $P$ lies between
the least and greatest coefficients. To see this, take $X,Y\ge0$
and write the value of $P$ in \eqref{app:bern} as the weighted
average of these coefficients with weights
\[
 \frac{\binom mi\binom nj X^iY^j}{(1+X)^m(1+Y)^n}.
\]
The weights sum to one by the binomial theorem. The bounds extend
to the edges by continuity.
In one variable omit $Y$ and its index.

If the denominator has positive Bernstein coefficients,
the quotient is a weighted average of the ratios of the
corresponding coefficients. To obtain the weights, multiply
each original weight by the corresponding denominator coefficient
and divide by the sum of these products. Quotients with a common
denominator thus have the same weights.

In one variable, nondecreasing coefficient ratios give a
nondecreasing quotient. After the substitution in
\eqref{app:bern}, write the coefficients of the two polynomials
in $X$ as $a_i,b_i$ for $0\le i\le m$. The binomial factors
cancel in $a_i/b_i$. The numerator of the derivative is
\[
 \sum_{0\le i<j\le m}(j-i)(a_jb_i-a_ib_j)X^{i+j-1}\ge0 .
\]

\begin{proof}[\smash{\raisebox{2.5ex}{\hypertarget{proof.num:diam:barrier}{}}}Proof of Lemma~\ref{num:diam:barrier}]
It suffices to take $(\kappa,\lambda)=(1/12,2/17)$.
The factor $\kappa$ cancels on the left of \eqref{dir:barrier}.
Changing to $(1/20,0)$ increases $E_s(\psi(h)^{-1/3})$ by
at least $2^{s/3}\log(5/3)/3$, since $h(1-h/4)\le1$ and
$e^x\ge 1+x$. The other terms on the right decrease by at most
\[
 \frac{t(s)}s\left(\frac{10c}{51}+12^{-2/3}-20^{-2/3}\right)
 <0.16\cdot 2^{s/3}.
\]
Here \eqref{tr:ratio} gives $t(s)/s\le
2^{s/3}\log2/[3(1-2^{-2/3})]$.
The increase therefore dominates the decrease since $\log(5/3)/3>0.16$.

Since $\psi'\ge0$, replacing $R_s$ by $7/8$ in the cap
integral after \eqref{dir:cap} gives an upper bound.
With $w=8l/7$, the new weight for $0<w\le1$ is
\[
 \frac{2^s s(3-s)(1-s)}3(8/7)^s\left[
 \frac{w^{-s}}{s(1+s)}-\frac1s-\frac12+
       \frac{2+s}{1+s}w-\frac{w^2}2\right].
\]
For $w>1$ the weight vanishes. To obtain an upper bound valid on
the whole interval $0<l<h$, we add $(2+s)w^2/50$ inside the
brackets. The original expression in brackets
and its first two derivatives vanish at $1$, and its third
derivative is $-(2+s)w^{-3-s}$. Hence for $1\le w\le66/35$
its absolute value divided by $(2+s)w^2$ is
\[
 \frac12\int_1^w(1-x/w)^2\,\frac{dx}{x^{3+s}}
 \le\frac{(w^2-1)/2-2(w-1)+\log w}{2w^2}<\frac1{50}.
\]
The first inequality follows from $x^{-s}\le1$. The resulting
integral increases with $w$, so the last bound follows from
$\log(66/35)<0.635$ at the right endpoint.

\smallskip
\noindent\emph{Integrating the three powers.}
Put $y=h/(4-h)$ for this calculation. Substituting $l=hx$
gives $\psi(h-hx)/\psi(h)=(1-x)^3(1+yx)^3$. Thus for $a>-1$,
\begin{multline*}
 \frac{1}{\psi(h)}\int_0^h(l/h)^a\psi'(h-l)\,dl
 =-\int_0^1x^a\frac{d}{dx}\big[(1-x)^3(1+yx)^3\big]\,dx\\
 =\frac{6}{(a+1)(a+2)(a+3)}
 +6a\sum_{j=1}^3\binom3j
 \frac{y^j}{(a+j)(a+j+1)(a+j+2)(a+j+3)} .
\end{multline*}
Expand $(1+yx)^3$ and integrate the constant term directly.
For $j\ge1$ integrate by parts. The boundary term at zero
vanishes even for $a=-s$, since $j-s>0$.

We multiply \eqref{dir:barrier} by $(h/2)^s$ to remove the
factor $h^{-s}$. The terms of order $1/s$ cancel by the identities
\[
 (h/2)^s E_s(\psi(h)^{-1/3})
 =E_s\left(\frac{(3/2)^{1/3}}{1-h/4}\right)-E_s(h/2),
 \qquad
 \frac1s-\frac{1}{s(1+s)(1-s/2)}=\frac{1-s}{2(1+s)(1-s/2)} .
\]
Substituting the moments for $a=-s,1,2$, we find that the
right side minus the left side of the resulting inequality is at least
\begin{align}
 & E_s\left(\frac{(3/2)^{1/3}}{1-h/4}\right)
 +\frac{1}{(1+s)(1-s/2)}
 \left(\frac{1-s}{2}+\frac{3y+3(1-s)y^2/5}{4-s}\right)
 \notag\\
 &\quad+(8h/7)^s\Bigg\{(1-s/3)\left(\int_0^{\log(16/7)} e^{-sx}\,dx-1\right)\notag\\
 &\qquad-\frac{\frac53(1-2c/17)-\psi(h)^{2/3}}{1-2^{-2/3}}
  \int_{\log(16/7)-(\log 2)/3}^{\log(16/7)} e^{-sx}\,dx\notag\\
 &\qquad+(1-s/3)(1-s)\bigg[
 \frac12-\frac{2(2+s)h}{245(1+s)}(35+21y+7y^2+y^3)\notag\\
 &\qquad\qquad{}+\frac{8h^2}{1715}\left(1-\frac{2+s}{25}\right)
             (14+14y+6y^2+y^3)\bigg]\Bigg\}.
 \label{dir:case1}
\end{align}
For $a=-s$ we dropped the positive $y^3$ term and used
$1/(5-s)\ge1/5$. The second integral comes from
$(7/16)^st(s)/s$ by \eqref{tr:ratio}.

\smallskip
\noindent\emph{One square for the full range.}
We reduce \eqref{dir:case1} to a polynomial with rational
coefficients. By the binomial series and $\log(3/2)/3>0.135$,
\[
 E_s\left(\frac{(3/2)^{1/3}}{1-h/4}\right)
 \ge0.135+0.009s+(1+0.135s)
 \left(\frac h4+\frac{1+s}{2}(h/4)^2+\frac{(1+s)(2+s)}6(h/4)^3\right).
\]
For the first integral use the cubic Taylor lower bound for
$e^{-sx}$ on $[0,0.82667]$. For the second use the quartic
upper bound on $[0.59562,0.82668]$. Since the second integral is subtracted,
both estimates give lower bounds in \eqref{dir:case1}. In the subtracted term
use $1-2^{-2/3}>0.37003$ and
$\psi(h)^{2/3}>0.19078h^2(1-h/4)^2$.

If the resulting expression in braces is nonnegative, the claim follows.
Otherwise we need an upper bound on $(8h/7)^s$. Its fourth
derivative in $h$ is negative, so Taylor's formula at $h=7/8$ gives
\[
 (8h/7)^s\le1+s(8h/7-1)-\tfrac12s(1-s)(8h/7-1)^2
       +\tfrac16s(1-s)(2-s)(8h/7-1)^3 .
\]
Multiply the lower bound by $(1-h/4)^3(1+s)(1-s/2)(4-s)$
and subtract the nonnegative term
\[
 \frac{s(9-7s)}4\left(1-\frac{8h}{21}\right)^2
 \left(\frac{8h}7-\frac35-\frac{3s}5+\frac{3s^2}{10}\right)^2 .
\]
The remainder has degree ten in each variable on
$[0,1]\times[0,7/4]$. Its least Bernstein coefficient occurs at
$i=5$, $j=7$ and exceeds $1/200$. To check this with rational numbers,
replace each monomial $s^kh^l$ by
$(7/4)^l\binom ik\binom jl/(\binom{10}k\binom{10}l)$
for $0\le i,j\le10$, using zero if $i<k$ or $j<l$.
Since $0<h\le1.65<7/4$, this proves \eqref{dir:barrier}.
\end{proof}

\smallskip
\noindent\emph{A common estimate for Lemmas~\ref{num:diam:first}
and~\ref{num:diam:second}.}
Suppose $P(E)/(4\pi)\le P_*$ and $L\ge L_0$.
We estimate the ratio in \eqref{num:diam:F} on an interval
$\sigma\le s\le\sigma'$.
The numerator is nondecreasing in $s$ by Lemma~\ref{mono}.
For the denominator, differentiation using \eqref{dir:radii} gives
\[
 \frac{d}{ds}\log\frac{\beta_s}{t(s)}
 =\frac3{2+s}\left(\log(2/R_s)-\frac1{3-s}
             -\frac{d}{ds}\log(t(s)/s)\right)>0 .
\]
The last derivative is at most $\log(n+1)/3$ by \eqref{tr:ratio}.
The strict inequality follows from $R_s\le7/8$ for $n=1$ and
$R_s\le0.53$ for $n=2$. At $s=1$ take $\beta_1=2/3$ by continuity.

By \eqref{dir:clip} we must have $f(x)\le0$ at the largest
section area $x^2$, where
\[
 f(x)=\sqrt3\left(\frac{1+xyH(y)}{x+y}
       +\frac{zy}{z+y}\big(H(z)-H(y)\big)\right)
       +\sqrt{C^2+4a^2x^4}-3P_*\sqrt{1+a^2}.
\]
Here $a$ and $C$ are the functions of $x$ in Lemma~\ref{dir:area}.
We show that one evaluation at $x_0=0.8-0.3L_0y^2$ suffices.
In both cases $x_0>y$, $y^2H(y)<1$ and
\begin{equation}\label{diam:tangent}
 \left.\frac{C}{\sqrt{C^2+4a^2x^4}}\right|_{x=x_0}>\frac23,
 \qquad f(x_0)-\tfrac3{10} f'(x_0)^2>0 .
\end{equation}
To see why these inequalities suffice, project the vector
$(C,2ax^2)$ onto its direction at $x_0$. The scalar projection
bounds the length from below and agrees with it to first order there. Its second derivative is at least
$(2/3)(8/3)>5/3$ because $x^2a$ is convex
and $C''\ge8/3$. The latter estimate follows from
\[
 \frac{d^2}{dx^2}\left(\frac{xy(x-y)^2}{(x+y)^2}\right)
 =\frac{8y^3(2x-y)}{(x+y)^4}\ge0 .
\]
The other terms in $f$ are convex. The first fraction is
$yH(y)+(1-y^2H(y))/(x+y)$, and $(a')^2+aa''\le0$ since
$2(x+y)>3z$. Thus $\sqrt{1+a^2}$ is concave.
Completing the square now gives
\[
 f(x)\ge f(x_0)+f'(x_0)(x-x_0)+\tfrac56(x-x_0)^2
 \ge f(x_0)-\tfrac3{10}f'(x_0)^2>0 .
\]

\begin{proof}[\smash{\raisebox{2.5ex}{\hypertarget{proof.num:diam:first}{}}}Proof of Lemma~\ref{num:diam:first}]
A ball and two balls of half its volume have equal energy at
this transition, so $\Phi_s(1/2)=0$. With $c=0.979$, \eqref{num:diam:F} gives
\[
 F(1/2)=\frac{5\cdot0.979}{12L_0}\,\frac{t(s)}{\beta_s}
 \ge\left.F(1/2)\right|_{s=\sigma'}\ge y^2,\qquad
 t(s)=\frac{2^{s/3}-1}{1-2^{-2/3}} .
\]
The bound $3/32$ keeps $y$ below $0.31$. It remains to show
that the rescaled average reaches $y^2$ within a distance $1.65$
of each end.

Use the heights $0,0.32,0.58,0.84,1.65$. At a positive
height $h$, the lower bound $\psi(h)$ for the volume fraction is
$h^3(1-h/4)^3/20$ for $L_0\ge8.5$ and $h^3(1-h/4)^3/12$
for $L_0\le7$. To bound $F(\psi(h))$ from below we use a
tangent to the numerator in \eqref{num:diam:F} and a chord
of the denominator. Both are convex in $s$, as we now show.

By the calculation in Lemma~\ref{mono}, for $0<u\le1/12$
the numerator is the sum of a term independent of $s$ and
$(1-2^{-2/3})$ times the secant slope from $1$ to $2^{s/3}$ of
\[
 x\longmapsto u x^{-\log u/\log 2}+(1-u)x^{-\log(1-u)/\log 2}.
\]
The first exponent exceeds $3$ and the second lies in $(0,1)$.
Thus both third derivatives are positive. The secant slope is
convex in its right endpoint, since it is the integral of the
first derivative at $1+v(2^{s/3}-1)$ over $0\le v\le1$.
It is also increasing by Lemma~\ref{mono}. Composition with
$2^{s/3}$ preserves convexity. This applies at each of the four
positive heights because $0<\psi(h)\le1/12$.

For the denominator, differentiate the logarithmic derivative
of $\beta_s/t(s)$ above. Completing the square gives
\[
\begin{aligned}
 \frac{(2+s)^2}{3}\,
  \frac{(\beta_s/t(s))''}{\beta_s/t(s)}
 &=\frac13\left((2+s)\frac{d}{ds}\log\frac{\beta_s}{t(s)}-1\right)^2
 -\frac13\\
 &\quad+\frac1{1-s}-\frac{2+s}{(3-s)^2}
 -(2+s)\left(\log\frac{t(s)}s\right)'' .
\end{aligned}
\]
Since $2(1-s)(2+s)\le(3-s)^2$, the first two terms on the
second line contribute at least $1/(2(1-s))$. By
\eqref{tr:ratio}, the second derivative in the last term is at most
$(\log 2)^2/36<1/72$. This proves convexity.

A ratio of affine functions with positive denominator has its
minimum at an endpoint. Writing out the tangent and chord gives
\[
 F(u)\ge\min_{v\in\{\sigma,\sigma'\}}
 \frac{\Phi_\sigma(u)/t(\sigma)
 +(v-\sigma)\left.\dfrac{d}{ds}\dfrac{\Phi_s(u)}{t(s)}\right|_{s=\sigma}
 +5\cdot0.979\,u(1-u)/(3L_0)}{\beta_v/t(v)} .
\]
At $\sigma=0$ use \eqref{num:continuous} and
$\partial_s E_s(v)|_{s=0}=(\log v)^2/2$.

At height zero use $F(0)=0$. Insert the bounds at the five
heights into $(1-F(\psi(h))/b^2)_+$ for $b=z,y$.
Join consecutive values by chords in $\psi(h)(1-\psi(h))$,
as in \eqref{dir:sum1}. When we integrate the chord on $[a,a']$,
the weight of the right endpoint is
\[
 \int_a^{a'}\frac{\psi(h)(1-\psi(h))-\psi(a)(1-\psi(a))}
 {\psi(a')(1-\psi(a'))-\psi(a)(1-\psi(a))}\,dh .
\]
The two endpoint weights are rational and sum to $a'-a$. Subtracting twice
the integrated chords from $L_0$ gives $H(z),H(y)$.
For the eleven choices above, substitution gives
\[
 L_0\big(F(\psi(1.65))-y^2\big)>0.046,\quad
 0.73L_0<H(y)<H(z)<0.94L_0,\quad y^2H(y)<0.57 .
\]
Finally $x_0>0.60$, and the two quantities in \eqref{diam:tangent}
exceed $0.69$ and $1/1000$. Thus $P(E)/(4\pi)>P_*$.
\end{proof}

\begin{proof}[\smash{\raisebox{2.5ex}{\hypertarget{proof.num:diam:second}{}}}Proof of Lemma~\ref{num:diam:second}]
By \eqref{num:diam:F} and $L_0\le9$,
\[
 \frac{F(u)}{y^2}\ge
 \frac{27}{0.998}\frac{\Phi_\sigma(u)}{t(\sigma)}+5u(1-u).
\]
For $0\le u\le0.3$, one ball for the smaller piece and two for the
larger piece give the least cost by Lemma~\ref{mono}. Thus
\begin{align*}
 \Phi_\sigma(u)
 &=u^{1-\sigma/3}+2^{\sigma/3}\big((1-u)^{1-\sigma/3}-1\big)\\
 &\quad+t(\sigma)\left[u^{5/3}+2^{-2/3}\big((1-u)^{5/3}-1\big)\right].
\end{align*}

\smallskip
\noindent\emph{Cuts away from the ends.}
We claim that $F(u)\ge y^2$ on $[0.09,1/2]$.
For $0.3\le u\le1/2$ use $5u(1-u)\ge1$.
On $[0.09,0.3]$ it suffices by Lemma~\ref{mono} to show
\[
 \frac{\Phi_{0.615}(u)}{t(0.615)}
             +\frac{0.998}{27}\big(5u(1-u)-1\big)\ge0 .
\]
The tangent to the left side at $0.23$ has positive slope.
At $0.09$ its value lies between $0.0003$ and $0.0004$,
while the left side exceeds $0.0004$. By \eqref{tangent:rule},
the tangent lies below the graph throughout the interval if
the third derivative is positive. This follows from $0.615/3=0.205$ and
\begin{align*}
 u^{2.205}\Phi_{0.615}^{(3)}(u)
 &\ge0.205(1-0.205^2)
 \left[1-2^{0.205}\left(\frac{u}{1-u}\right)^{2.205}\right]\\
 &\quad-\frac{10}{27}t(0.615)\,u^{2/3+0.205}>0 .
\end{align*}
The lower bound decreases and is positive at $0.3$.

\smallskip
\noindent\emph{Cuts near an end.}
Take $0\le u\le0.09$. The terms of $\Phi_\sigma$ from the larger
piece, together with $5\cdot0.998\,t(\sigma)u(1-u)/27$, have
second derivative at least
\[
 \frac{10t(\sigma)}9(2^{-2/3}-0.998/3)
 -\frac{\sigma}3\left(1-\frac{\sigma}3\right)
 \frac{2^{\sigma/3}}{0.91^{1+\sigma/3}}>0 .
\]
To see this, divide by $\sigma$. Then $t(\sigma)/\sigma$ increases
while $(1-\sigma/3)(2/0.91)^{\sigma/3}$ decreases since
$\log(2/0.91)<1$. At $\sigma=0.615$ the bound before division
exceeds $0.0107$. Replace these terms by their tangent at zero. We obtain
$F(u)/y^2\ge G(u)$, where
\begin{align*}
 G(u)=\frac{27}{0.998\,t(\sigma)}
 \bigg[&u^{1-\sigma/3}+t(\sigma)u^{5/3}\\
 &-u\left(2^{\sigma/3}(1-\sigma/3)
 +\frac{5t(\sigma)}3(2^{-2/3}-0.998/9)\right)\bigg].
\end{align*}
Now $u^{1+\sigma/3}G''(u)$ increases with $u$. For each of the
six left endpoints, $G''(0.09)<-52$ and $G'(0.09)>0.34$.
Thus $G$ is increasing and concave. We may take
\[
 J(u)=
 \begin{cases}
 y^2\min\{G(u),1\},&0\le u\le0.09,\\
 y^2,&0.09<u\le1/2 .
 \end{cases}
\]

We need only an upper bound for the volume fraction at which
$J$ reaches $b^2$. Take
\[
 u_0=\frac{1}{27\sigma^{7/4}}\quad(b=y),\qquad
 u_0=\frac{1}{206\sigma}\quad(b=z).
\]
For the six left endpoints $u_0<0.09$ and $G(u_0)>1.003(b/y)^2$.
The integrand in \eqref{dir:sum2} vanishes for $u\ge u_0$.
Below $u_0$, monotonicity of $G$ and $b\le y$ give
\[
 \int_0^{1/2}\left(\frac1{J(u)}-\frac1{b^2}\right)_+du
 \le\frac1{y^2}\left(\int_0^{u_0}\frac{du}{G(u)}
                -\frac{u_0}{G(u_0)}\right).
\]
Put $u=u_0v^{3/\sigma}$. The last integral becomes
\[
 \int_0^{u_0}\frac{du}{G(u)}
 =\frac{3u_0^{\sigma/3}}{\sigma}
 \int_0^1\frac{(u_0v^{3/\sigma})^{1-\sigma/3}}
 {G(u_0v^{3/\sigma})}\,dv .
\]
The reciprocal of the new integrand is the sum of an affine
function of $v$ and the term $(27/0.998)u_0^{(2+\sigma)/3}v^{1+2/\sigma}$.
Replace the power by the larger of its tangents at $0$ and $7/8$,
\[
 v^{1+2/\sigma}\ge(7/8)^{2/\sigma}
       \big((1+2/\sigma)v-7/(4\sigma)\big)_+ .
\]
This gives a decreasing lower bound for the reciprocal,
affine on either side of $7/(4(2+\sigma))$. At $1$ it exceeds
$0.16\cdot27/(0.998\,t(\sigma))$. On each piece we rescale
the interval to unit length and divide by the value at its
left endpoint. We then use
\[
 \int_0^1\frac{dv}{1-av}=-\frac{\log(1-a)}a\qquad(0<a<1).
\]
Subtracting twice the resulting upper bound in \eqref{dir:sum2}
from $L_0$ gives $0.81L_0<H(y)<H(z)<0.93L_0$.
Also $y^2H(y)<0.71$ and $x_0>0.54$. The two left sides of
\eqref{diam:tangent} exceed $0.90$ and $0.0015$, respectively.
\end{proof}

\smallskip
\noindent\emph{Estimates for Lemmas~\ref{num:first:mid}
and~\ref{num:second:test}.}
To deduce perimeter bounds from the diameter estimates,
we apply Lemma~\ref{rad:both} at both transitions. We split
the integral at $h=2$ for $n=1$ and at $h=3/2$ for $n=2$.
Beyond $h$ we verify \eqref{mid:surface}. Below $h$ we can
evaluate every term in \eqref{rad:bothbound} exactly except
\[
 \int_0^h Y(F(r),T(r))\,dr,\qquad
 Y(F,T)=-F-\frac{(2|F|-T)_+^2}{4|F|},\quad Y(0,T)=0.
\]
The function $Y$ is nonincreasing in $F$, nondecreasing in $T$
and jointly concave. We use concavity twice, first to estimate
the integral in the radius and then to compare different orders.

\smallskip
\noindent\emph{Convexity of $K_s$.}
We first show that the maximizing radius in \eqref{rad:opt}
decreases with $s$. At the maximum,
\[
 (2+s)\log r=\log(3+s)+(1+s)\log2+\log(1-s)-\log(3\mu).
\]
By \eqref{tr:ratio}, $\log\mu$ is convex and $1<\mu(0)<2$
for $n=1,2$. The right side is thus concave and positive at
zero. Its derivative at zero is at most $\log2-1<0$.
As in \eqref{dir:radii}, the slope of the line from $(-2,0)$
to the graph decreases. This slope equals $\log r$.

It follows that $K_s=3(2+s)\mu/((3+s)r)$ increases. Substitution
at the endpoints gives
\[
 \begin{array}{ll}
 1<\mu<1.7,\quad K_s<9 & (n=1,\ 0\le s\le0.9),\\
 2.28<\mu<2.83,\quad 5.9<K_s<12 & (n=2,\ 0.615\le s\le0.9).
 \end{array}
\]
In both ranges $1/2<r<2$. Thus we may take the maximum in
\eqref{rad:opt} over $[1/2,2]$. For each such $r$ the function
$(1-s)(2/r)^s$ is concave in $s$, since $0\le\log(2/r)<2$.
As $\mu$ is convex, $K_s$ is a maximum of convex functions.

\smallskip
\noindent\emph{The integral near zero.}
Combining \eqref{parallel:sections} with
$|x(1-x)(1-2x)|\le1/(6\sqrt3)$ for $0\le x\le1$, we obtain
\begin{equation}\label{app:weights}
 |W_\ell(r)|\le r+0.18\ell,\qquad |W_\ell'(r)|\le 10r/(\sqrt3\,\ell).
\end{equation}
On $0<r\le1/(10n)$ the choices in the two lemmas give $F\le-0.3/r^2$
and $0\le T\le40r$. Since $T<2|F|$, completing the square gives
\[
 \int_0^{1/(10n)}\big(T(r)-Y(F(r),T(r))\big)\,dr
 =\int_0^{1/(10n)}\frac{T(r)^2}{4|F(r)|}\,dr
 \le \frac{40^2}{6(10n)^5}.
\]
We can therefore use
\[
 \int_0^{1/(10n)}T(r)\,dr=
 \frac{3(2+s)\mu\kappa}{2(10n)^2}+\frac{m}{3(10n)^3}
\]
and subtract $0.003$ for $n=1$ or $0.0001$ for $n=2$.

\smallskip
\noindent\emph{From the radius to six coefficients.}
Between consecutive multiples of $\ell$, the projection
$W_\ell$ is a polynomial of degree at most five. Thus only the
two power terms in $F$ need polynomial bounds.
We subdivide the remaining interval at
\[
 \frac1{10n}+\left(h-\frac1{10n}\right)(j/28)^2,
 \qquad 0\le j\le28.
\]
For $n=1$ and $L_0\ge8.5$ use only the even indices.
We also subdivide at all multiples of the chosen periods in
$(1/(10n),h)$. The quadratic spacing gives finer intervals near zero.

On each interval $[v,w]$ take $a=(v+w)/2$. For a function
with monotone second derivative, \eqref{tangent:rule} gives
\[
 f(r)\le f(a)+f'(a)(r-a)
 +\big(f(b)-f(a)-f'(a)(b-a)\big)
       \left(\frac{r-a}{b-a}\right)^2 ,
\]
where $b$ is the endpoint at which $f''$ is largest.
We take $b=v$ for $E_s(1/r)$ and $r^{-s}$, both of which
have positive coefficients, and $b=w$ for $-(1-s^2)(2/r)^s/r^2$.
The other terms remain unchanged.

Write $F_j,T_j$, $0\le j\le5$, for the degree-five Bernstein
coefficients of the resulting upper bound for $F$ and of $T$.
The coefficients of $T$ are nonnegative because $T$ is a
nonnegative concave quadratic. Each basis polynomial integrates to $(w-v)/6$.
Monotonicity and concavity now give
\begin{equation}\label{mid:sum}
 \int_v^w Y(F(r),T(r))\,dr
 \ge \frac{w-v}{6}\sum_{j=0}^5 Y(F_j,T_j).
\end{equation}

\smallskip
\noindent\emph{The outer interval.}
For finite $L_0$ we compare two polynomials on each piece.
Suppose that $F(h)\ge0$, that $F-R$ is nondecreasing and that
$0\le S\le T$. To prove \eqref{mid:surface} with $c=0$ it suffices
to fit a nondecreasing function between $R-S/2$ and $R+S/2$
that starts at or above $R(h)$. Equivalently, we need
\begin{equation}\label{app:outside}
 R(r)+S(r)/2\ge\max\{R(h),R(t)-S(t)/2\}
 \qquad (h\le t\le r\le L_0).
\end{equation}
To recover the required comparison, add $F(r)-R(r)$ to both
sides and use monotonicity.

We divide $[h,L_0]$ at the multiples of each period and at the
points specified below. On each subinterval we use the degree-five
Bernstein coefficients of $R\pm S/2$, ordered by subinterval from
left to right and then by increasing index. Starting with $R(h)$,
we take the running maximum of the coefficients of $R-S/2$.
It suffices that each coefficient of $R+S/2$ exceed
this maximum at the same index. The running maxima then
define a nondecreasing function between $R-S/2$ and $R+S/2$ by
the monotonicity property following \eqref{app:bern}. Its values are at least
$R(h)$, and any jump at a common endpoint is upwards.
The same proof applies to ratios of coefficients with a common
positive denominator as explained after \eqref{app:bern}.

\smallskip
\noindent\emph{Reducing to the endpoints.}
Grouping the terms on the right of \eqref{rad:bothbound}
by their dependence on the perimeter gives
\begin{equation}\label{mid:J}
 \begin{aligned}
 &\frac{2m}3+\frac{4\pi}{P(E)}\left(2\mu+\int_0^\infty\psi(r)g_0(r)\,dr\right)\\
 &\qquad+\frac{P(E)}{4\pi}
 \left(\frac{S_s(E)}{S_s(B)}+K_s+2(1+s)\mu\frac{D_1(E)}{D_1(B)}\right).
 \end{aligned}
\end{equation}
We evaluate the integral term by term. Section~\ref{sec:radial} gives
\[
 \int_0^\infty g_0(r)\,dr=\int_0^\infty r^3g_0(r)\,dr=\frac43,
 \qquad
 \int_0^\infty r^2g_0(r)\,dr=\frac{16}{15}\frac{D_1(E)}{D_1(B)}.
\]
The remaining moment is affine in the Coulomb energy by
Proposition~\ref{first}. We give the formula at each transition below.

On the left we replace $Y$ by $T$ up to $1/(10n)$ and apply
\eqref{mid:sum} from there to $h$. We subtract the error near
zero at the end. We integrate $W_\ell$ by the formula following
\eqref{parallel:sections}. Before the error is subtracted, the
estimate is concave in the perimeter and the Coulomb energy
because $F$ is fixed and $T$ is affine.
At the first transition we fix the perimeter. Since \eqref{mid:J}
is affine in the Coulomb energy, it suffices to consider its two
extreme values. At the second transition we fix the Coulomb energy.
The left side is then independent of the perimeter, and we show
below that \eqref{mid:J} is largest at the least admissible perimeter.

In both cases the remaining pairs of perimeter and Coulomb energy
lie on line segments. On each segment, concavity bounds the estimate
for the left side from below by its chord. Subtracting \eqref{mid:J}
from the chord and multiplying by $P(E)/(4\pi)$ gives a lower bound
for the scaled difference. This bound is a polynomial of degree
at most three along the segment.

\smallskip
\noindent\emph{One weighted average for the order $s$.}
On $[s_-,s_+]$ put the terms over the common denominator
$(1-s)(3-s)$, using $\mu=5t(s)/(s(3-s))$.
It remains to bound the numerators by polynomials.

Combine exponentials before expanding. For instance,
$2^{-s}t(s)/s$ comes from \eqref{tr:ratio} by shifting
both limits by $-\log2$. For $a\in\mathbb R$ expand to degree
seven at the midpoint of $[s_-,s_+]$. Taylor's theorem gives
\[
 |\text{error}|\le
 \frac{((s_+-s_-)/2)^8}{8!}e^{s_+\max(a,0)}
 \begin{cases}
 |a|^8,& f(s)=e^{sa},\\
 |a|^9/9,& f(s)=\displaystyle\int_0^a e^{st}\,dt .
 \end{cases}
\]
The second bound follows by integrating the first between
$0$ and $a$. We include the error in the constant term.
The other factors raise
the degree to at most twelve. The largest power comes from
$(1-s)(3-s)(1-s^2)(2+s)$ when we differentiate in $r$.

The degree-twelve coefficients of the denominator are positive
since both factors are positive and affine. By the observation
after \eqref{app:bern}, each quotient is a weighted average of
the corresponding coefficient ratios, with the same weights
$w_i$ for all terms. For $f(s)=s$ the ratios $s_i$ lie in
$[s_-,s_+]$ because the numerators for $s-s_-$ and $s_+-s$
are products of nonnegative affine functions. Convexity gives
\begin{equation}\label{app:zbound}
 s=\sum_{i=0}^{12}w_i s_i,\qquad K_s\le\sum_{i=0}^{12}w_i K_{s_i}.
\end{equation}
We use this upper bound in both $F$ and \eqref{mid:J}, as
justified after Lemma~\ref{rad:both}. It preserves constant upper bounds
and every affine lower bound on $K_s$.

For each $0\le j\le5$ in \eqref{mid:sum}, use the upper bound
for $F_j$ and the lower bound for $T_j$. At each index
$0\le i\le12$, evaluate $Y$ on the two corresponding coefficient
ratios. The second ratio is nonnegative in every case below.
These pairs have the same weights as in \eqref{app:zbound}.
Since $Y$ is concave, the weighted average of these thirteen
values is a lower bound for $Y(F_j,T_j)$.

We apply this bound at the endpoints of each segment and
interpolate linearly, using upper bounds for the subtracted terms.
From the scaled difference subtract $0.019\,P(E)/(4\pi)$ at
the first transition and $0.07\,P(E)/(4\pi)$ at the second.
For each $0\le i\le12$ it remains to check that the four cubic
Bernstein coefficients on the segment are nonnegative.
These margins cover the error near zero.

\begin{proof}[\smash{\raisebox{2.5ex}{\hypertarget{proof.num:first:mid}{}}}Proof of Lemma~\ref{num:first:mid}]
By Proposition~\ref{first},
\[
 \frac{S_s(E)}{S_s(B)}=1+t(s)\left(1-\frac{D_1(E)}{D_1(B)}\right).
\]
Subtracting the zeroth moment of $g_0$ from its moment of
order $-s$ and dividing by $s$, we obtain the remaining
integral in \eqref{mid:J},
\[
 \int_0^\infty E_s(1/r)g_0(r)\,dr
 =\frac4{(1-s)(3-s)}
 \left(E_s(1/2)+\frac{4-s}3+2^{-s}\frac{t(s)}s
 \left(1-\frac{D_1(E)}{D_1(B)}\right)\right).
\]
At $s=0$ use \eqref{num:continuous}.
On the left of \eqref{rad:bothbound} use
\[
 \int_0^2 E_s(1/r)\,dr=\frac{2(1+E_s(1/2))}{1-s}.
\]

Since $1<\mu<1.7$, we have $0\le T\le37r$
on $[0,2]$. On $(0,1/10]$ the sum of the polynomial and projection
terms of $F$ is negative by \eqref{app:weights}.
The coefficient of $E_s(1/r)$ is at most
$24.5+22^2/84<30.3$. Since $r^2(1-r^s)/s$ increases here,
\[
 -r^{2+s}F\ge 2^s(1-s^2)-0.303(1-10^{-s})/s>0.3\cdot10^{-s}.
\]
The difference in the last inequality is concave in $s$
since $(2^s(1-s^2))''<0$ and $(1-10^{-s})/s=\int_0^{\log10}e^{-st}\,dt$.
It exceeds $0.002$ at $s=0$ and $0.02$ at $s=0.9$.
This gives $F\le-0.3/r^2$.

\smallskip
\noindent\emph{The interval beyond $2$.}
For $L_0=\infty$ we use the values $W_{6/5}(2)=22/27$ and
$W_{13/12}(2)=-63919/57122$.
Hence $F(2)>-26+56-30\log 2-1-3>0$.
For $r\ge2$ use
$|W'_{6/5}+W'_{13/12}|\le(10/\sqrt3)(5/6+12/13)r<10.2r$.
Consequently
\[
 F'(r)/r\ge28-10.2(1+s)-30\cdot 2^{-2-s}>0 ,
\]
where the right side is concave in $s$ and positive at both
endpoints. This proves \eqref{mid:surface} on the half-line.

For finite $L_0$ divide both $F$ and $T$ by $1+3s/4$.
By \eqref{tr:ratio}, $\mu\ge1.04(1+s/3)$. Testing
\eqref{rad:opt} at $r=7/5$ and using
$(1-s)(10/7)^s\le1-0.6s$ by concavity gives
$K_s\ge1.4(1+3s/4)$. Since $E_s(1/2)\ge-\log2>-0.7$ and
\[
 21.5+17s+15s^2+0.7(24.5+22s-21s^2)\le41(1+3s/4),
\]
the two projection values above give
\[
 \frac{F(2)}{1+3s/4}\ge -41+56-\frac{256}{3L_0}+2.8-\frac14>0 .
\]
Take
\[
 \begin{aligned}
 R(r)&=\left(14+\frac{25}{4L_0}\right)r^2
       -\left(11.1+\frac{25}{L_0}\right)r-\frac{32r^3}{3L_0}
       -W_{6/5}(r)-W_{13/12}(r),\\
 S(r)&=6.24P_*r-\frac{16r^2}{3L_0}.
 \end{aligned}
\]
We have $T/(1+3s/4)\ge S$. The choice of $R$ comes from the
chord of $25/r$ on $[2,L_0]$. To see this, use
$2^s\ge1+s\log2$ to obtain
$24.5+22s-21s^2\le25(1+3s/4)2^s$. Hence
\[
 \left(\frac{F}{1+3s/4}-R\right)'
 \ge 12.5+\frac{25}{L_0}-\frac{12.5r}{L_0}-\frac{25}r
 =12.5\left(1-\frac2r\right)\left(1-\frac r{L_0}\right)\ge0 .
\]
For \eqref{app:outside} insert $10.3$ when $L_0=11$ and
$8$ when $L_0=8.5$. For $L_0=11,8.5,7,6.28$ this gives
$19,14,10,9$ intervals, respectively. On each interval, every
coefficient of $R+S/2$ exceeds the running maximum for $R-S/2$ by more
than $0.4$.

\smallskip
\noindent\emph{The inner integral.}
When $L_0=\infty$ or $11$, test the two values $0.62996$ and $1$
of $D_1(E)/D_1(B)$.
For $L_0\le8.5$ only the least Coulomb energy is needed.
In this range $P(E)/(4\pi)<1.5$ and the left side is independent of
$D_1(E)$. In \eqref{mid:J} take the coefficient of $D_1(E)/D_1(B)$
and multiply it by $(1-s)P(E)/(4\pi\mu)$. Using
$t(s)/\mu=s(3-s)/5$, $\mu>1$ and $2^{-s}\ge1-0.7s$ gives
\begin{align*}
 &(1-s)\left[\frac{224(1+3s/4)}{15\mu}
          +\left(\frac{P(E)}{4\pi}\right)^2
          \left(2+\frac{7s+s^2}{5}\right)\right]\\
 &\qquad-\tfrac45(24.5+22s-21s^2)2^{-s}\\
 &\quad\le (1-s)(19.5+15s)-\tfrac45(24.5+22s-21s^2)(1-0.7s)\\
 &\quad=-0.1-s(8.38-14.12s+11.76s^2)<0 .
\end{align*}
The quadratic has negative discriminant. Thus we take
\[
 \frac{D_1(E)}{D_1(B)}=
 \begin{cases}
 0.62996,&L_0=8.5,\\
 \max\{0.62996,1-(P(E)/(4\pi)-1)/0.830\},&L_0=7,\\
 1-(P(E)/(4\pi)-1)/0.855,&L_0=6.28.
 \end{cases}
\]
The middle expression changes slope at $P(E)/(4\pi)=1+0.830(1-0.62996)$.

Use $[0,0.9]$ for $L_0\ge8.5$ and its two halves otherwise.
The coefficient comparison gives a lower bound of $0.019$
on all these edges. Subtracting the error near zero leaves
$0.019-0.003>0.015$.
\end{proof}

\begin{proof}[\smash{\raisebox{2.5ex}{\hypertarget{proof.num:second:test}{}}}Proof of Lemma~\ref{num:second:test}]
The last moment needed in \eqref{mid:J} is
\[
 \int_0^\infty r^{-s}g_0(r)\,dr
 =\frac{2^{2-s}}{(1-s)(3-s)}\frac{S_s(E)}{S_s(B)} .
\]
The coefficient of $r^{-s}$ is positive. Thus we can use the
same upper bound in both terms of \eqref{mid:J},
\[
 \frac{S_s(E)}{S_s(B)}\le
 2^{s/3}+t(s)\left(0.63-\frac{D_1(E)}{D_1(B)}\right).
\]

\smallskip
\noindent\emph{The part beyond $h$.}
Here $T(r)=3(2+s)\mu\kappa r$. For $L_0=\infty$ we have
$T'>28$, $s(186.025-135s)<65$ and $2^s(1-s^2)<1$.
Since $(17.65+90s)h^2+(186.025-135s)/h$ increases with $s$,
\begin{align*}
 F(h)&>-210+5h+73h^2+103/h-1-20(h+0.162)>-4,\\
 F'(r)+T'(r)/2&>5+17r-65r^{-3/2}+14>0\qquad(r\ge h).
\end{align*}
Thus $F(r)+T(r)/2$ is positive and increasing, which gives
\eqref{mid:surface}.

For $L_0=9$ the same bound $h^{-s}\ge1/h$ gives $F(h)>7$
since $W_{0.88}(h)<0.33$ and $W_{1.03}(h)<1.31$.
We take
\[
 \begin{aligned}
 R(r)&=-78.6r+88r^2-\tfrac{211}{30}r^3
       -12W_{0.88}(r)-6.5W_{1.03}(r),\\
 S(r)&=23.73r .
 \end{aligned}
\]
The required lower bound on the second weight follows from
$T'\ge3\cdot2.28\cdot2.615\cdot1.3269>23.73$.
Since $23.65+90s\ge79$, $s(183.025-135s)\le183.025^2/540<63$
and $s>1/2$,
\[
 (F-R)'\ge 3.5+(9-r)^2-\frac{63}{r^{3/2}}\ge0 .
\]
To see the last inequality, use convexity and then
Cauchy--Schwarz on $3/2\le r\le9$,
\[
 \sqrt7(9/r)^{3/4}\le\sqrt7+9-r,\qquad
 (\sqrt7+9-r)^2\le3\big(3.5+(9-r)^2\big).
\]
The first bound holds at $9$ with equality and at $3/2$
by $6^{3/4}<1+15/(2\sqrt7)$.
For \eqref{app:outside} insert $5.7,6.6,7.53,8.5$.
On each of the resulting $21$ intervals the coefficients of $R+S/2$
exceed the running maximum for $R-S/2$ by more than $0.2$.

\smallskip
\noindent\emph{The part before $h$.}
For $0<r\le1/20$, \eqref{app:weights},
$186.025-135s<112$ and $2^s(1-s^2)>0.35$ give
$F\le-0.07r^{-2-s}<-0.3/r^2$ since $r^{-s}\ge20^{0.615}>5$.
We have $T'<40$.

At fixed Coulomb energy the left side is independent of the
perimeter. To maximize the right side, we first observe that
in both cases the coefficient of $r^{-s}$ divided by $1-s$
is at least
\[
 \frac{183.025-135s}{1-s}=135+\frac{48.025}{1-s}>259 .
\]
Also
\[
 \frac{2^{2-2s/3}}{3-s}\ge\frac{2\log 2}{3}\exp(1)>\frac54
\]
by minimizing $\exp(x)/x$ for $x>0$. Our upper bound for
$S_s(E)/S_s(B)$ is at least $2^{s/3}$. Since $t(s)=\mu s(3-s)/5$,
it is at most
\[
 2^{0.3}+0.15\cdot2.83\cdot0.9\cdot2.1/5<1.4 .
\]
After substituting the upper bound, the coefficient of $4\pi/P(E)$ in
\eqref{mid:J} is at least
\[
 4.56-283.6+\tfrac{16}{15}\cdot73\cdot0.48+\tfrac54\cdot259>82.
\]
The coefficient of $P(E)/(4\pi)$ multiplied by $5\kappa/2$
is at most
\[
 \tfrac52\cdot1.606\big(1.4+12+2\cdot2.83\cdot1.9\cdot0.63\big)<82.
\]
Thus \eqref{mid:J} is largest at $P(E)/(4\pi)=\kappa$.
Subtracting its value there and factoring out $P(E)/(4\pi)-\kappa$
leaves a negative factor.

For $L_0=\infty$ the left side is also independent of the
Coulomb energy. The coefficient of $D_1(E)/D_1(B)$ in
\eqref{mid:J}, multiplied by $\kappa/\mu$, is
\[
 \begin{aligned}
 &\frac{16(17.65+90s)}{15\mu}+1.606^2\left(2+\frac{7s+s^2}{5}\right)
 -\frac45s2^{-s}\frac{186.025-135s}{1-s}\\
 &\qquad <47+1.606^2\cdot3.6-\tfrac45\cdot0.4\cdot259<0.
 \end{aligned}
\]
Here $s2^{-s}$ increases and exceeds $0.4$ at $s=0.615$.
Hence it suffices to take $D_1(E)/D_1(B)=0.48$.

Use the full interval $[0.615,0.9]$ for $s$.
For $L_0=9$ take the entire segment
$0.48\le D_1(E)/D_1(B)\le0.63$ with $P(E)/(4\pi)=\kappa$.
In both cases the coefficient bound is $0.07$. Subtracting
the error near zero leaves $0.07-0.0001>0.06$.
\end{proof}

\medskip
For sets close to a ball at the first transition, we choose
the weights so that equality holds in the comparison of
Lemma~\ref{sl:small} on the unit ball. We check the sign
conditions separately for distances below and above its diameter.

\begin{proof}[\smash{\raisebox{2.5ex}{\hypertarget{proof.num:first:small}{}}}Proof of Lemma~\ref{num:first:small}]
\emph{Choosing the weights.}
We include $s=0$ by continuity using \eqref{num:continuous}.
The two coefficients in the proof of Lemma~\ref{sl:small} are
given for $0<r\le5.65$ by
\begin{align*}
 f(r)&=-\frac{1-s^2}{r^2}(2/r)^s+zr+A_2r^2+A_3r^3+eE_s(2/r)
        -\sum_{\ell\in\{4/5,8/5,11/5\}}y_\ell F_\ell(r),\\
 h(r)&=3(2+s)\mu\frac{P(E)}{4\pi}+mr+
       \sum_{\ell\in\{4/5,8/5,11/5\}}y_\ell H_\ell(r)/r,
 \qquad \mu=\frac{5t(s)}{s(3-s)}.
\end{align*}
The two sums come from the projection in Section~\ref{sec:radial}
that gives equality on the ball. We choose
\begin{align*}
 z&=1.4261+1.47s+0.8923\frac{s^2}{1-0.9s},\\
 A_2&=6.489-0.9996s-0.4961\frac{s^2}{1-0.9s}+0.85\left(\frac{P(E)}{4\pi}-1\right),\\
 A_3&=-0.8328+0.1831s+0.1015\frac{s^2}{1-0.9s}-0.115\left(\frac{P(E)}{4\pi}-1\right),\\
 m&=-1.5258-2.3887s-0.5005\frac{s^2}{1-0.9s}-1.84\left(\frac{P(E)}{4\pi}-1\right),\\
 y_{4/5}&=240+95\frac{s^2}{1-0.9s},\qquad
 y_{8/5}=65+40s,\qquad y_{11/5}=11-12s .
\end{align*}
All three projection weights are positive.
For $2\le r\le5.65$ take
\begin{align*}
 w(r)/r
  &=(0.3803+0.2039s-0.0721\frac{s^2}{1-0.9s})(6-5r/2)_+^2+\frac{s^2}{1-0.9s}(r-2)^2\\
  &\quad +(1.4+2.25s)(r-2.8)_+^2+2(r-4.4)_+^2 .
\end{align*}
The coefficient $w(2)/2$ is concave in $s$ and positive at
both endpoints, so $w\ge0$ here.
For the remaining moment take
\[
 (1-0.9s)e=15.1242-21.1982s+6.4869s^2-0.8853s^3
                       -0.0832s^4+0.6383s^5 .
\]
These formulas determine $w$ for $r\ge2$. Use \eqref{sl:weight}
for $1/5\le r<2$ and set $w(r)=w(1/5)$ for $0<r<1/5$.

\smallskip
\noindent\emph{A polynomial bound for \eqref{sl:R}.}
We first bound $e$ and $\mu$. The polynomial defining $e$ gives
\[
 (13+3s)(1-s)<e<16-7s.
\]
Multiply by $1-0.9s$ and use \eqref{app:bern} in degree five
on $[0,0.9]$. All coefficients of both differences exceed $2/3$.
For $\mu$ we use the series in \eqref{num:continuous} with
$v=2^{1/3}$. Since all terms are nonnegative, the first three
give a lower bound. For the upper bound we use $s^j\le s^2$
for all $j\ge2$. Thus
\[
 \frac{\log2}{3}+s\frac{(\log2)^2}{18}+s^2\frac{(\log2)^3}{162}
 \le E_s(2^{1/3})\le
 \frac{\log2}{3}+s\frac{(\log2)^2}{18}
 +s^2\left(2^{1/3}-1-\frac{\log2}{3}-\frac{(\log2)^2}{18}\right).
\]
Multiply by $5/(1-2^{-2/3})$. Using
$0.693147<\log2<0.693148$ and $1.259921<2^{1/3}<1.259922$ gives
\begin{equation}\label{a6:mu}
 3.1219+0.3606s+0.0277s^2
 \le(3-s)\mu\le 3.122+0.361s+0.03s^2 .
\end{equation}
We will also use $3\mu\le3.122+1.46s+0.31\frac{s^2}{1-0.9s}$.
Using \eqref{a6:mu} and clearing denominators reduces this to
$s(70-311s+434s^2)\ge0$.

We now minimize with respect to the Coulomb deficit. Since $\mu>1$,
$A_2<6.75$ and $P(E)/(4\pi)\le1.21$, we have
\begin{align*}
 &\frac{P(E)^2}{16\pi^2}(2+s)(5+s)+\frac{16A_2}{3\mu}-\frac{4e}{1-s}\\
 &\qquad <1.5(10+8s)+36-4(13+3s)=-1 .
\end{align*}
Multiplying by $\mu/5$ shows that the coefficient of
$1-D_1(E)/D_1(B)$ in \eqref{sl:R} is less than $-1/5$.
The minimum therefore occurs at
\[
 1-\frac{D_1(E)}{D_1(B)}
 =\frac1{0.877}\left(\frac{P(E)}{4\pi}-1\right).
\]
If $P(E)=4\pi$, both deficits are zero. Otherwise substitute
this value and divide by $P(E)/(4\pi)-1$. The result decreases
with $\mu$. Since $c$ contains $3(2+s)\mu\,P(E)/(4\pi)$, the
coefficient of $\mu$ is
\[
 2-2(3+2s)\frac{P(E)}{4\pi}
 +\frac{(2+s)(5+s)P(E)^2/(16\pi^2)-4e/(1-s)}{5\cdot0.877}<0 .
\]
Replace $\mu$ by $(3.122+0.361s+0.03s^2)/(3-s)$.
Subtract $1/14$ and clear denominators by multiplying by
$(1-s)(3-s)(1-0.9s)$.
To evaluate $c$ we need only three projection values.
Integrating the polynomials after \eqref{parallel:sections} gives
\[
 F_\ell(2)-H_\ell(2)/2
 =\frac{197}{156250},\quad \frac{7364}{390625},\quad
   \frac{12849373}{200000000}
 \qquad\text{for }\ell=\frac45,\frac85,\frac{11}5,\ \text{respectively}.
\]
The polynomial has degree seven in $s$ and two in $P(E)/(4\pi)$.
For the whole rectangle use \eqref{app:bern} with
\[
 s=\frac{0.9X}{1+X},\qquad \frac{P(E)}{4\pi}=\frac{1+1.21Y}{1+Y},
 \qquad X,Y\ge0 .
\]
Multiply by $(1+X)^7(1+Y)^2$. Only the coefficients of $Y$,
$X^4Y^2$ and $X^5Y^2$ are negative. To obtain a remainder with
positive coefficients, we subtract
\[
 \frac3{40}(1-Y)^2+
 \frac{X^2Y^2}{200}(2X-5)^2(25+45X+24X^2+3X^3).
\]
All $24$ coefficients of the remainder exceed $1/3000$ by
the binomial theorem. The smallest occurs at $X^7Y^2$.
Both squares have nonnegative multipliers. The bound extends by
continuity to $s=0.9$ and $P(E)/(4\pi)=1.21$, as required.

\smallskip
\noindent\emph{The sign conditions.}
The coefficient of $dZ$ must be nonnegative throughout, as
in \eqref{sl:mass}. The other inequalities change at $1/5$ and
$2$. Below $1/5$ the weight $w$ is constant. By \eqref{sl:primitive}
we need
\begin{equation}\label{proj:zero}
 h(r)\ge0,\qquad
 r^3\frac{d}{dr}\left(f(r)+h(r)+\frac{w(1/5)}{2r^2}\right)\ge0
 \quad(0<r<1/5).
\end{equation}
Between $1/5$ and $2$ we have $F+T/r=c$ by \eqref{sl:weight}.
It remains to prove
\begin{equation}\label{proj:inside}
 w(r)\ge0,\qquad w'(r)+rh(r)\ge0,\qquad w'(1/5+)\ge0 .
\end{equation}
By \eqref{sl:primitive} the jump of $F+T/r$ at $1/5$
equals $99w'(1/5+)/40$.
Beyond $2$ we construct an explicit nondecreasing comparison
function for \eqref{sl:checks}. All these tests reduce to affine inequalities
in $P(E)$, so we need only the two endpoints $P(E)/(4\pi)=1,1.21$.

\smallskip
\noindent\emph{The signs near zero.}
We verify $0<w(1/5)<1$ below when we estimate the jump at $1/5$.
For $0\le r\le1/5$ the formulas in Section~\ref{sec:radial} give
three polynomials,
\[
 (rN_\ell)',\qquad (H_\ell/r)',\qquad (F_\ell-H_\ell/r)' .
\]
The absolute value of each function is at most $1/250$ for
$\ell=4/5$, $1/16$ for $\ell=8/5$ and $1/6$ for $\ell=11/5$.
These bounds follow by estimating the positive and negative
terms separately at $1/5$. Their sum with weights $y_\ell$
is less than $18$.
Since $m>-7$, $A_2>0$, $A_3>-1$ and $3\mu<5.1$,
we obtain $h>6-25r$ and
\[
 r^3(f'+h')-w(1/5)\ge10^s\big((2+s)(1-s^2)-(16-7s)/25\big)-26r^3-w(1/5).
\]
The left side of \eqref{sl:mass} is at least
\[
 2(1-s)10^s-9r^2-(1+r^2/4)w(1/5).
\]
Here we used $(2/r)^s\ge10^s$. The leading terms in the two
bounds are log-concave in $s$ and exceed $1.25$ and $1.5$,
respectively, at both endpoints. This proves \eqref{proj:zero}
and \eqref{sl:mass} near zero.

\smallskip
\noindent\emph{The coefficient of $dZ$ beyond the diameter.}
For $2\le r\le5.65$ the last term in \eqref{sl:mass} is $-2w$.
We separate the dependence on $s$ from that on $r$.
Since $\log(r/2)\le r/2-1$ and $e^{-x}\ge1-x$ for $x\ge0$,
\[
 2(1-s)(2/r)^s\ge 2-sr+s^2(r-2)\ge 2-sr .
\]
Substitution in \eqref{sl:mass} gives the lower bound
\[
 r^2\left[zr-3.122-1.46s-0.31\frac{s^2}{1-0.9s}
 -\sum_{\ell\in\{4/5,8/5,11/5\}} y_\ell rN_\ell\right]+2-sr-2w .
\]
Collect the coefficients of $1-s$, $s$ and $\frac{s^2}{1-0.9s}$. Each is a polynomial
of degree at most eight between successive points $j\ell,j\ell\pm2$
for $j\in\mathbb Z$ and $\ell\in\{4/5,8/5,11/5\}$.
To see this, recall that $(rN_\ell)'=f\star f$ is the correlation
of the periodic test function for the boundary with itself.
It has degree at most five on each interval, and $rN_\ell$
vanishes at zero. The knots of $w$ are among these points.

Apply \eqref{app:bern} in degree eight on the resulting
$13$ intervals in $[2,5.65]$. For the first two polynomials
the least coefficients occur at index zero on $[2,2.2]$ and are
greater than $1/40$ and $1$, respectively. For the third the
least occurs at index eight on $[5.6,5.65]$ and exceeds $0.47$.
Thus the left side of \eqref{sl:mass} is at least
$(1-s)/40+s+0.47\frac{s^2}{1-0.9s}>0$.

\smallskip
\noindent\emph{One power estimate on both sides of $2$.}
With $\mu$ already bounded, the identity $(2/r)^s=1+sE_s(2/r)$
reduces the remaining power estimate to a bound on $E_s(2/r)$.
We use two rational bounds valid for all $r>0$ that agree at
$r=2$, where equality is essential.

For $x>0$ and $-1\le v\le1$ put
\[
 A(v,x)=\sum_{j=0}^6\binom{6+v}{j}\binom{6-v}{6-j}x^j .
\]
All terms are nonnegative and $A(v,x)>0$. For $0<s<1$
and $0<r\le2$ we claim
\begin{equation}\label{a6:power}
 \frac{A(-s,r/2)-A(s,r/2)}{sA(s,r/2)}
 \le E_s(2/r)\le
 \frac{A(1-s,r/2)-(r/2)A(s-1,r/2)}{s(r/2)A(s-1,r/2)} .
\end{equation}
Both inequalities reverse for $r\ge2$. At $s=0$ cancel $s$ in
each quotient first. This is possible since $A(1,x)=xA(-1,x)$.

The two bounds follow from the identity
\[
 \frac{d}{dx}\left(x^v\frac{A(-v,x)}{A(v,x)}\right)
 =v\binom{6+v}{6}\binom{6-v}{6}
   \frac{x^{v-1}(1-x)^{12}}{A(v,x)^2}.
\]
By symmetry the expression in parentheses equals one at $x=1$.
On either side of this point, its derivative has the sign of
$v$ for the two values we need. Taking $v=s$ and $v=s-1$ gives
upper and lower bounds for $x^{-s}$. Evaluating them at $r/2$,
subtracting one and dividing by $s$ gives \eqref{a6:power}.

To prove the identity, expand at $x=1$. For $0\le k\le12$
the coefficient of $(x-1)^k$ in $x^v A(-v,x)$ is
\begin{align*}
 &\sum_{j=0}^6\binom{6-v}{j}\binom{6+v}{6-j}\binom{j+v}{k}\\
 &\qquad=\binom{6+v}{k}\sum_{j=0}^6\binom{6-v}{j}
             \binom{6+v-k}{6-j}
 =\binom{6+v}{k}\binom{12-k}{6}.
\end{align*}
The last equality is Vandermonde's identity. For $k\le6$
this is also the coefficient in $A(v,x)$, by expanding $x^j$
and using $\binom{12-k}{6-k}=\binom{12-k}{6}$. For $7\le k\le12$
the coefficient vanishes. Thus the Taylor polynomial of degree
twelve of the ratio at $x=1$ is the constant one. The derivative
of the ratio therefore vanishes to order at least twelve. By the quotient rule,
multiplying the derivative by $x^{1-v}A(v,x)^2$ gives a polynomial
of degree at most twelve, hence a multiple of $(1-x)^{12}$.
Its constant term is $v A(-v,0)A(v,0)$, as claimed.

\smallskip
\noindent\emph{Inside the diameter.}
The formula for $w$ requires only two nonpolynomial integrals.
Direct integration gives
\begin{align*}
 (1-s^2)\int_r^2(2/t)^s\,dt
   &=(1+s)\big(2-r-srE_s(2/r)\big),\\
 (3-s)\int_r^2t^2E_s(2/t)\,dt
   &=(8-r^3)/3-r^3E_s(2/r).
\end{align*}
The projection terms are polynomials between consecutive points
\[
 1/5,\quad 2/5,\quad 4/5,\quad 6/5,\quad 8/5,\quad 2 .
\]
Integrate them from the right, matching values at each endpoint.
To get $w'$ use
\[
 r(4-r^2)w'=-8r^2(f+h-c)-(4-3r^2)w .
\]
Thus we need no estimate for the derivative of the approximation.

Each test is affine in $E_s(2/r)$, so it suffices to test the
two bounds in \eqref{a6:power}. The terms containing $\mu$ cancel in $f+h-c$.
Thus $w$ and $w'$ are independent of $\mu$.
Use the lower bound in \eqref{a6:mu} for $w'+rh$ and the upper
bound for \eqref{sl:mass}.

After cancelling $s$ in \eqref{a6:power}, we clear the positive
denominator $A(s,r/2)$ or $(r/2)A(s-1,r/2)$. We multiply
\[
 w,\qquad w'+rh,\qquad
 \text{left side of \eqref{sl:mass}}
\]
also by $(3-s)(1-0.9s)r(4-r^2)$, with an extra factor $r(4-r^2)$
for the derivative. At $r=1/5$ include $1-w$ and $w'$ with
the same respective factors.

Use \eqref{app:bern} with degrees $12$ in $s$ and $18$ in $r$.
Start with $[0,0.9]$ and each radial interval above. At $r=2$
omit the zero coefficients forced by $4-r^2$, one column for
a single factor and two for its square. If a remaining coefficient
is at most $1/2000$, bisect both intervals and repeat on the four
rectangles. At a fixed endpoint bisect only the interval for $s$.
No more than three bisections in each variable are needed. The least
remaining coefficient exceeds $0.00099$. It occurs for $w'(1/5+)$
at $s=0.9$ and $P(E)/(4\pi)=1.21$ with the upper bound in
\eqref{a6:power}. The bounds extend to $r=2$ by continuity. This proves
\eqref{proj:inside}, $0<w(1/5)<1$ and \eqref{sl:mass} up to $2$.

\smallskip
\noindent\emph{Beyond the diameter.}
To compare all $2\le t\le r\le5.65$ in \eqref{sl:checks},
we construct a nondecreasing function between $F-T/2$ and
$F+T/2$. Its initial value is $c$ from \eqref{sl:weight}.
The function is quadratic up to the point where it becomes constant. We claim that for $2\le r\le5.65$,
\begin{equation}\label{proj:outside}
 \begin{aligned}
 &f(r)-\frac{w(r)}{r^2}-\frac{rh(r)}2
       -2\left(\frac{w(r)}r\right)'\\
 &\quad\le c+\min\left\{5(r-2)(r-1),\ 17.36+0.45s-\frac{3s^2}{1-0.9s}\right\}\\
 &\quad\le f(r)-\frac{w(r)}{r^2}+\frac{rh(r)}2 .
 \end{aligned}
\end{equation}
The two outer expressions follow by substituting
$F=f-w'/r$ and $T=rh+2(w/r)'$ in \eqref{sl:checks}.
The middle expression is nondecreasing and equals $c$ at $2$.

For the first inequality compare with both entries of the minimum.
For the second use the quadratic up to $3.2$ and the constant
thereafter. In the two differences the coefficients of $\mu$ are
\[
 \frac{3(2+s)P(E)}{8\pi}(r+2)\qquad\text{and}\qquad
 \frac{3(2+s)P(E)}{8\pi}(r-2),
\]
respectively. Since both coefficients are nonnegative,
we use the lower bound in \eqref{a6:mu}.
The coefficient of $E_s(2/r)$ in $f$ is
$e-s(1-s^2)/r^2>0$. Since $r\ge2$, the first quotient in
\eqref{a6:power} gives an upper bound for $f$ and the second
gives a lower bound. Use them in that order in \eqref{proj:outside}.

Clear the same positive denominators in \eqref{a6:power} and
multiply by $(3-s)(1-0.9s)r^2$. Use the preceding coefficient
test on the same $13$ intervals as for \eqref{sl:mass}.
The upper bound agrees with the quadratic at $2$, so one
column of coefficients vanishes. All other coefficients exceed $30$ after at most
two bisections in each variable. This proves \eqref{proj:outside}.
\end{proof}

\section*{Acknowledgment}

We used AI assistance in carrying out
the numerical estimates and in checking some of the
mathematical arguments.

\end{document}